\documentclass[11pt,a4paper]{article}
\usepackage[T1]{fontenc}
\usepackage{amsmath,amsthm,amssymb,mathtools}
\usepackage{newtxtext,newtxmath}
\usepackage[english]{babel}
\usepackage[final]{microtype}
\usepackage[a4paper,top=26mm,bottom=26mm,left=25mm,right=25mm,headheight=15pt,headsep=8mm]{geometry}
\usepackage{needspace,fancyhdr}
\usepackage[dvipsnames]{xcolor}
\usepackage[font=small,labelfont=bf,labelsep=period,skip=4pt]{caption}
\usepackage{tikz}
\usetikzlibrary{arrows.meta,decorations.pathmorphing}
\definecolor{pen}{RGB}{43,58,68}
\definecolor{oxide}{RGB}{162,69,35}
\definecolor{wash}{RGB}{251,225,204}
\definecolor{sea}{RGB}{0,99,101}
\definecolor{ink}{RGB}{23,63,94}
\newcommand{\ArticleTitle}{Sharp Nekhoroshev stability estimates for Hamiltonians with an indefinite integrable part}
\usepackage[colorlinks=true,linkcolor=ink,citecolor=ink,urlcolor=ink,bookmarksnumbered=true,
  pdftitle={\ArticleTitle},
  pdfauthor={Bingqi Yu and Yong Li},
  pdfsubject={Sharp stability times for analytic integrable Hamiltonians with prescribed Fourier directions},
  pdfkeywords={Nekhoroshev stability, indefinite Hessians, Fourier support, resonances, lattice points}]{hyperref}
\usepackage{bookmark}
\ifdefined\pdfglyphtounicode
  \pdfglyphtounicode{parenleftbig}{0028}
  \pdfglyphtounicode{parenrightbig}{0029}
  \pdfglyphtounicode{parenleftBig}{0028}
  \pdfglyphtounicode{parenrightBig}{0029}
  \pdfglyphtounicode{parenleftbigg}{0028}
  \pdfglyphtounicode{parenrightbigg}{0029}
  \pdfglyphtounicode{parenleftBigg}{0028}
  \pdfglyphtounicode{parenrightBigg}{0029}
  \pdfglyphtounicode{braceleftBig}{007B}
  \pdfglyphtounicode{bracerightBig}{007D}
  \pdfglyphtounicode{braceleftbigg}{007B}
  \pdfglyphtounicode{bracerightbigg}{007D}
  \pdfglyphtounicode{ceilingleftbigg}{2308}
  \pdfglyphtounicode{ceilingrightbigg}{2309}
  \pdfglyphtounicode{floorleftbigg}{230A}
  \pdfglyphtounicode{floorrightbigg}{230B}
  \pdfglyphtounicode{barex}{007C}
  \pdfglyphtounicode{braceleftBigg}{007B}
  \pdfglyphtounicode{bracerightBigg}{007D}
  \pdfglyphtounicode{hatwide}{0302}
  \pdfglyphtounicode{tildewide}{0303}
  \pdfglyphtounicode{logicalanddisplay}{22C0}
  \pdfglyphtounicode{logicalandtext}{22C0}
  \pdfglyphtounicode{productdisplay}{220F}
  \pdfglyphtounicode{producttext}{220F}
  \pdfglyphtounicode{summationtext}{2211}
  \pdfglyphtounicode{summationdisplay}{2211}
  \pdfglyphtounicode{dotacc}{0307}
\fi
\allowdisplaybreaks[2]
\numberwithin{equation}{section}
\newtheorem{theorem}{Theorem}
\newtheorem{prop}{Proposition}[section]
\newtheorem{lemma}[prop]{Lemma}
\newtheorem{cor}[prop]{Corollary}
\theoremstyle{remark}
\newtheorem{remark}[prop]{Remark}
\theoremstyle{definition}
\newtheorem{definition}[prop]{Definition}
\newcommand{\EE}{\mathbb E}
\newcommand{\PP}{\mathbb P}
\newcommand{\Gr}{\mathrm{Gr}}
\newcommand{\R}{\mathbb R}
\newcommand{\T}{\mathbb T}
\newcommand{\Z}{\mathbb Z}
\newcommand{\eps}{\varepsilon}
\newcommand{\ii}{\mathrm i}
\newcommand{\dd}{\mathrm d}
\newcommand{\Id}{\mathrm{Id}}
\newcommand{\tr}{\mathsf T}
\newcommand{\ind}{\mathbf 1}
\newcommand{\LL}{\mathcal L}
\newcommand{\HH}{\mathcal H}
\newcommand{\av}[1]{\langle #1\rangle}
\newcommand{\htg}{\mathfrak h}
\newcommand{\smin}{s_{\min}}
\newcommand{\ls}{\lesssim}
\newcommand{\dif}{\mathop{}\!\dd}
\DeclareMathOperator{\dist}{dist}
\DeclareMathOperator{\spn}{span}
\DeclareMathOperator{\covol}{covol}
\DeclareMathOperator{\diag}{diag}
\DeclareMathOperator{\Lip}{Lip}
\newcommand{\doi}[1]{\href{https://doi.org/#1}{\nolinkurl{#1}}}
\newcommand{\FrequencySketch}{%
\begin{tikzpicture}[x=1cm,y=1cm,line cap=round,line join=round,
    font=\small,draw=pen,text=pen,
    pencil/.style={decorate,decoration={random steps,segment length=2.8pt,amplitude=.27pt}},
    soft/.style={decorate,decoration={random steps,segment length=3.6pt,amplitude=.48pt}},
    axis/.style={pen,line width=.73pt},edge/.style={oxide,line width=.7pt},
    guide/.style={pen!70,line width=.55pt,dash pattern=on 2.3pt off 2.1pt},
    tip/.style={-{Stealth[length=5.2pt,width=4.3pt]}},
    dot/.style={circle,inner sep=0pt,minimum size=4.6pt}]
  \pgfmathsetseed{2517}
  \path[use as bounding box] (0,-2.26) rectangle (15.5,1.98);
  \begin{scope}[shift={(1.94,-.62)}]
    \path[fill=wash,draw=none,soft] (-1.64,-.45) rectangle (5.28,.45);
    \begin{scope}
      \clip (-1.64,-.44) rectangle (5.28,.44);
      \foreach \x in {-1.85,-1.64,...,5.25}{
        \draw[oxide!26,line width=.41pt,soft] (\x,-.52) -- ++(.55,1.04);
      }
    \end{scope}
    \foreach \b in {-.45,.45}{
      \draw[edge,pencil] (-1.64,\b) -- (5.28,\b);
      \draw[oxide!45,thin,soft] (-1.54,\b+.018) -- (5.15,\b+.018);
    }
    \draw[axis,pencil] (-1.75,0) -- (5.36,0);
    \node[below,fill=wash,inner sep=1.1pt] at (4.89,-.045) {$k^\perp$};
    \draw[axis,pencil] (0,-.88) -- (0,2.11);
    \draw[axis,tip] (0,1.98) -- (0,2.29) node[above] {$k$};
    \draw[pen,line width=.54pt] (-.17,0) -- (-.17,.17) -- (0,.17);
    \draw[oxide,line width=.68pt] (-1.12,.02) -- (-1.12,.43)
       (-1.20,.02) -- (-1.04,.02) (-1.20,.43) -- (-1.04,.43);
    \node[left,oxide,fill=wash,inner sep=.5pt] at (-1.22,.22) {$\delta$};
    \draw[guide,pen!56] (4.1,1.83) arc[start angle=24.05319,end angle=-3.62658,radius=4.48987];
    \draw[guide] (4.1,1.83) -- (4.1,0);
    \draw[pen!80,line width=.5pt] (3.94,0) -- (3.94,.16) -- (4.1,.16);
    \node[left,inner sep=1pt] at (4.04,.855) {$\rho\sin\alpha$};
    \draw[sea,line width=1.03pt,pencil] (0,0) -- (4.04,1.803);
    \draw[sea,tip,line width=.96pt] (3.79,1.6916) -- (4.1,1.83);
    \node[above,sea] at (3.90,1.82) {$y=\rho\nu$};
    \draw[pen,line width=.7pt] (1.53,0) arc[start angle=0,end angle=24.05,radius=1.53];
    \node[fill=wash,inner sep=.55pt] at (1.15,.225) {$\alpha$};
    \fill[pen] (0,0) circle[radius=1.3pt];
    \node[below left,inner sep=2pt] at (0,0) {$0$};
    \draw[oxide,line width=.81pt,pencil] (.12,-.0076) -- (4.4809,-.284);
    \node[dot,fill=oxide,draw=white,line width=.5pt] at (4.4809,-.284) {};
    \draw[oxide!85,line width=.6pt] (4.4809,-.369) .. controls (4.33,-.74) and (4.02,-.83) .. (3.68,-.83);
    \node[left,oxide,inner sep=1pt] at (3.65,-.83) {\footnotesize excluded};
  \end{scope}
  \begin{scope}[shift={(11.7,0)},scale=1.61]
    \path[fill=sea!2,draw=none] (0,0) circle[radius=1];
    \begin{scope}
      \clip (0,0) circle[radius=1];
      \foreach \a in {0,90,180,270}{
        \begin{scope}[rotate=\a]
          \path[fill=wash,draw=none] (0,0) -- (1.03,0)
             -- plot[domain=1.03:.089,samples=75] (\x,{.091/\x})
             -- (0,1.03) -- cycle;
          \draw[edge,pencil] plot[domain=.089:1.01,samples=72] (\x,{.091/\x});
          \draw[thin,oxide!45,soft] plot[domain=.09:1.01,samples=66] (\x,{.094/\x});
        \end{scope}
      }
      \begin{scope}
        \clip (0,0) circle[radius=1];
        \foreach \x in {-.85,-.755,...,.85}{
          \draw[oxide!30,soft,line width=.37pt] (\x,-.083) -- ++(.077,.166);
          \draw[oxide!30,soft,line width=.37pt] (-.083,\x) -- ++(.166,.09);
        }
      \end{scope}
    \end{scope}
    \draw[axis,pencil] (0,0) circle[radius=1];
    \draw[pen!50,line width=.39pt,soft] (0,0) circle[radius=1.008];
    \draw[pen!80,line width=.55pt,pencil] (-1.07,0) -- (1.08,0);
    \draw[pen!80,line width=.55pt,pencil] (0,-1.07) -- (0,1.08);
    \draw[pen,line width=.55pt,tip] (1.03,0) -- (1.18,0) node[right,inner sep=2pt] {$s_i$};
    \draw[pen,line width=.55pt,tip] (0,1.03) -- (0,1.17) node[right,inner sep=2pt] {$s_k$};
    \draw[sea,line width=.62pt] (.545,.58) .. controls (.82,.8) and (.98,.79) .. (1.07,.79);
    \node[right,sea,inner sep=1pt] at (1.07,.79) {\footnotesize kept};
    \node[dot,fill=sea] at (.545,.58) {};
    \draw[oxide,line width=.6pt] (-.24,-.18) .. controls (-.61,-.4) and (-.83,-.71) .. (-1.08,-.71);
    \node[left,oxide,inner sep=1pt] at (-1.08,-.71) {\footnotesize excluded};
    \node[dot,fill=oxide,draw=white,line width=.5pt] at (-.24,-.18) {};
  \end{scope}
  \node[font=\small\itshape] at (3.77,-2.04) {(a) One resonance, fixed width};
  \node[font=\small\itshape] at (11.7,-2.04) {(b) Two resonances, variable width};
\end{tikzpicture}}
\begin{document}
\thispagestyle{plain}
\pdfbookmark[1]{\ArticleTitle}{title}
\begin{center}
{\LARGE\bfseries Sharp Nekhoroshev stability estimates\\[2pt]for Hamiltonians with an indefinite integrable part\par}
\vspace{10pt}
{\large Bingqi Yu\textsuperscript{1} \quad and \quad Yong Li\textsuperscript{1,2,*}\par}
\vspace{6pt}
{\small
\textsuperscript{1}School of Mathematics, Jilin University, Changchun 130012, People's Republic of China\par
\textsuperscript{2}Center for Mathematics and Interdisciplinary Sciences, Northeast Normal University,\\
Changchun 130024, People's Republic of China\par
\href{mailto:yubq23@mails.jlu.edu.cn}{\texttt{yubq23@mails.jlu.edu.cn}}\qquad
\href{mailto:liyong@jlu.edu.cn}{\texttt{liyong@jlu.edu.cn}}\quad
\textsuperscript{*}Corresponding author\par}
\end{center}

\begin{abstract}
For analytic Hamiltonians $h(I)+\eps P(\theta,I)$ we study stability on entire action fibres. On a compact set where $h''$ is nonsingular, possibly indefinite, we exclude actions of total volume $O(\sqrt\eps)$ independently of $P$ in the analytic unit ball. On the remaining fibres the actions vary by $O(\sqrt\eps)$ for $|t|\le\exp(c\eps^{-a})$. The sharp range is $0<a<1/(2(n-2))$ for $n\ge5$ and $0<a<1/(2(n-1))$ for $n=3,4$. We also determine the sharp time scale when $P_\theta$ lies in a rational subspace of dimension $d\ge3$ on which $h''$ is injective. We characterize pointwise exponential stability outside a fixed set of Hausdorff dimension at most $n-1$.
\end{abstract}

\setlength{\abovedisplayskip}{6pt plus 2pt minus 2pt}
\setlength{\belowdisplayskip}{6pt plus 2pt minus 2pt}
\setlength{\abovedisplayshortskip}{1pt plus 2pt}
\setlength{\belowdisplayshortskip}{4pt plus 2pt minus 1pt}
\setlength{\jot}{2pt}

\noindent\textbf{Keywords}\quad Nekhoroshev stability, indefinite Hessians, Fourier support, resonances, lattice points.

\smallskip
\noindent\textbf{Mathematics Subject Classification (2020)}\quad 37J40, 70H08, 11J83.

\section{Introduction}

In a quasi-convex Hamiltonian system the curvature of the energy surface acts like a natural embankment against resonant drift. The surface bends away from every resonant tangent line. With an indefinite Hessian it may contain such a line, leaving a breach through which the actions can escape.

In Nekhoroshev's example \cite{Nek} (see also \cite[Section~1.1.7]{BK}), let $h(I)=I^\tr AI/2$ with $A$ symmetric, nonsingular and indefinite. Take $0\ne k\in\Z^n$ with $k^\tr Ak=0$. For $H=h-c\eps\sin(k\cdot\theta)$, $c>0$, the orbit from $(0,x)$ satisfies
\begin{equation}\label{introline}
 k\cdot Ax=0\quad\Longrightarrow\quad
 k\cdot\theta(t)=0,\qquad I(t)=x+c\eps tk .
\end{equation}
The force never reverses. In time $O(\eps^{-1})$ the actions travel a fixed distance while $h$ stays constant.

Excluding a strip of initial frequencies around the resonance is like building a dam across this breach. The higher the dam, the more water it holds back and the more land it floods upstream. In Figure~\ref{fig:direction}(a) the height is the minimum distance $\delta$ of the initial frequency $y=Ax$ from resonance. This limits the drift to $O(\eps/\delta)$. The flooded land represents the initial actions we exclude, a set of volume of order $\delta$.
\par\medskip
\noindent\begin{minipage}{\linewidth}
\captionsetup{type=figure}
\centering
\FrequencySketch
\caption{(a) At fixed $|y|=\rho$, we exclude $\rho\sin\alpha\le\delta$, where $\alpha=\angle(y,k^\perp)$. (b) The shaded region is $|s_i s_k|\le\beta$, where $s_i,s_k$ are the components of $\nu=y/\rho$ along two orthogonal unit normals.}
\label{fig:direction}
\end{minipage}
\par\smallskip

Flow can find its way around a dam through a side channel. Likewise, the drift due to one Fourier mode may carry the frequency onto a second resonance. The strip in Figure~\ref{fig:direction}(b) widens at the junction to guard against this detour.

\newgeometry{top=23mm,bottom=23mm,left=23mm,right=23mm,headheight=15pt,headsep=7mm,footskip=23pt}
\setlength{\headwidth}{\textwidth}
\setlength{\abovedisplayskip}{4pt plus 2pt minus 1pt}
\setlength{\belowdisplayskip}{4pt plus 2pt minus 1pt}
\setlength{\belowdisplayshortskip}{2.5pt plus 2pt minus 1pt}
\setlength{\jot}{1.75pt}

We place these dams before the perturbation is known. For $H=h(I)+\eps P(\theta,I)$ with $h$ analytic and $h''$ nonsingular on a compact set $K$, we select entire fibres $\T^n\times\{x\}$ uniformly for $P$ in the analytic unit ball. For $n\ge5$ we find $E_\eps\subset K$ such that, for every $I(0)=x\in K\setminus E_\eps$,
\[
 |E_\eps|\le C\sqrt\eps,\qquad |I(t)-x|\le C\sqrt\eps,\qquad
 |t|\le\exp(c\eps^{-a}),\qquad 0<a<\frac1{2(n-2)} .
\]
The time range is sharp over this class. The radius is sharp for each $h$ if $K$ has nonempty interior.

For steep $h$, Nekhoroshev \cite{Nek} proved exponential stability for all interior actions. The exponents depend on the steepness indices \cite[Theorem~1]{GCB}. For steep analytic $h$ and $C^r$ perturbations with $r\ge n+1$, Barbieri, Marco and Massetti \cite[Theorem~1.1]{BMM} obtained polynomial times with a logarithmic correction.

In the analytic quasi-convex case, Lochak and Neishtadt \cite{LN} and P\"oschel \cite[Theorem~1]{Pos} obtained time exponent $1/(2n)$ at radius $O(\eps^{1/(2n)})$. The sharp exponent at this radius is $(n-1)/(2n(n-2))$ \cite[Theorems~1.1 and~1.2]{YL}. At radii $O(\eps^\delta)$ with $\delta\downarrow0$, Bounemoura and Marco \cite[Theorem~2.1]{BM} and Zhang and Zhang \cite[Theorem~2.1]{ZZ} approached $1/(2(n-1))$ and $1/(2(n-2))$, respectively. The latter occurs in K.~Zhang's diffusion examples \cite{KZ} for $n\ge5$.

Beyond quasi-convexity, the simultaneous Diophantine Morse condition \cite[Definition~2.1 and Theorem~2.4]{BN} covers almost every quadratic form at high Diophantine order \cite[Theorem~A.8]{BS}. It requires quantitative nondegeneracy on rational subspaces where the projected gradient is small. In \eqref{introline} the curvature $k^\tr Ak$ vanishes along the channel, yet the transverse derivative $Ak\ne0$ controls the volume we lose.

In phase space, primary KAM tori leave a volume $O(\sqrt\eps)$ uncovered under Kolmogorov nondegeneracy \cite[Theorem~1]{BC}. For $|I|^2/2+\eps f(\theta)$ with generic analytic $f$, Biasco and Chierchia analysed simple and double resonances \cite[Lemma~2.5 and Theorem~2.1]{BCJ}. With secondary tori the bound over the unit ball falls to $O(\eps|\log\eps|^{11n+4})$ \cite[Corollary~2.2]{BCA}. Delshams and Guti\'errez \cite[Theorem~F]{DG} proved effective stability on nearly invariant tori. Under stable steepness of Taylor polynomials, Bounemoura, Fayad and Niederman \cite[Theorem~B]{BFN} obtained doubly exponential stability near KAM tori. KAM stability can coexist with Lyapunov instability \cite[Theorem~B]{FF}.

These tori depend on $P$. Even a set of arbitrarily small phase volume can meet every original fibre. Cong, Hong and Li \cite[Definition~3 and Theorem~A]{CHL} proved stability on entire fibres under R\"ussmann nondegeneracy. For $\tau>n(n-1)$ their choice on pp.~78--79 yields time exponent $\kappa=1/(2(\tau+4))$, radius $O(\eps^{1/2+\kappa})$ and excluded action volume $O(\eps^{\kappa/n})$.

For $n\ge3$ a nonsingular Hessian implies their rank condition. The balance in Figure~\ref{fig:direction}(a) persists for general analytic perturbations. By Remark~\ref{volumechange}, for $\sqrt\eps\le\gamma\le1$,
\[
 |E_\eps|\le C\gamma,\qquad |I(t)-x|\le C\eps/\gamma,\qquad
 |t|\le\exp\bigl(c(\gamma/\eps)^{1/n}\bigr).
\]
At $\gamma=\eps^{\kappa/n}$ both powers improve, since $1-\kappa/n>1/2+\kappa$ and $(1-\kappa/n)/n>\kappa$. At $\gamma=\sqrt\eps$ we obtain the sharp time scale of Remark~\ref{precise}.

Restricting the directions of the perturbation is like closing sluice gates upstream. If $P_\theta$ lies in a rational $d$-plane $W$, the actions stay in $x+W$. The gates stay shut under averaging, since sums and differences of allowed modes lie in $W\cap\Z^n$. We need only $\ker h''(x)\cap W=\{0\}$ on $K$.

For $h(u,v)=u\cdot v$, with $u,v\in\R^d$, let only $u$ vary. The frequency $(v,u)$ changes precisely in the components to which the allowed modes are insensitive. They see only the fixed vector $v$. The channels can still cross on the map, but the gate between them is shut.

With fewer channels to dam, we can close off smaller tributaries without flooding more land. These correspond to high Fourier modes. Up to a cutoff $M$ the number of modes drops from order $M^n$ to $M^d$, and averaging allows times $\exp(cM)$. For $3\le d\le n/2$ the sharp range increases from $0<a<1/(2(n-2))$ to $0<a\le1/(2d)$ at the same radius and excluded volume $O(\sqrt\eps)$. One open channel already sets the limit on the radius. The gain lies in how long the dam holds.

If $\nabla h$ projects to a nonzero vector in $W$ on $K$, the test in Figure~\ref{fig:direction}(b) is sharp in time for exclusions by direction (Proposition~\ref{rays}). Bounemoura \cite[Theorems~1.1 and~1.3]{Bou} linked stability for linear Hamiltonians to small divisors. For analytic $h$, Theorem~\ref{fixed} characterizes stability outside a fixed exceptional set by how closely allowed integer vectors approach directions along which $h$ is constant.

Averaging can shift frequencies by $O(\sqrt\eps)$. Enlarging all strips by this amount would exceed the allowed volume. We track the shift normal to each resonance in Section~\ref{sec:orbit} and sum the volumes in Section~\ref{sec:vol}. Sections~\ref{sec:upper} and~\ref{sec:initial} prove sharpness and the fixed-action criterion.

\section{Main results}

Let $U\subset\R^n$ be open and $h$ real analytic on $U$. Write $\omega=\nabla h$ and consider
\begin{equation}\label{H}
 H(\theta,I)=h(I)+\eps P(\theta,I),\qquad
 (\theta,I)\in\T^n\times U,\qquad \T=\R/(2\pi\Z).
\end{equation}
Fix $s>0$ and a bounded complex neighbourhood $\mathcal D$ of $U$. Let $W\subset\R^n$ be a nonzero rational subspace, that is, a subspace spanned by integer vectors. Put $d=\dim W$ and $\Gamma=W\cap\Z^n$. A perturbation $P$ is \emph{admissible} if it is real on $\T^n\times U$, holomorphic with $|P|\le1$ on $\{|\Im\theta|_\infty<s\}\times\mathcal D$, and satisfies the equivalent conditions
\begin{equation}\label{support}
  P_\theta(\theta,I)\in W\quad\text{for all real }(\theta,I)
   \qquad\Longleftrightarrow\qquad
 P_k(I)=0\quad(k\notin\Gamma,\ I\in U).
\end{equation}
Here $P_k$ denotes the $k$th Fourier coefficient in $\theta$. Since $(P_\theta)_k=\ii kP_k$, even for a real subspace $W_0$ the allowed modes span only $\spn(W_0\cap\Z^n)$. Hamilton's equation implies $I(t)-I(0)\in W$.

We use Euclidean norms and Lebesgue measure, and write $|k|_1=\sum_j|k_j|$. Let $\Pi_S$ denote orthogonal projection onto $S$. All stability estimates include existence on the stated interval, uniformly in the initial angle and in admissible $P$. The perturbation may vary with $\eps$.

\subsection{Uniform stability}

For a compact set $K\Subset U$ the only nondegeneracy assumption is
\begin{equation}\label{inj}
              \ker h''(x)\cap W=\{0\}\qquad(x\in K).
\end{equation}
By compactness, \eqref{inj} is equivalent to $|h''(x)v|\ge c_0|v|$ for $x\in K$, $v\in W$, with $c_0>0$. This is a condition on $h''$ as a map from $W$ into $\R^n$. The restricted quadratic form may vanish identically. For $2d\le n$, extend the example in the introduction to $h(u,v,z)=u\cdot v$ with $z\in\R^{n-2d}$. If $W$ consists of the $u$ directions, then $h''(x)(\xi,0,0)=(0,\xi,0)$, while $h''(x)$ annihilates the $z$ directions.

For $x=I(0)$ write $y=\Pi_W\omega(x)$, $\rho=|y|$ and, if $\rho>0$, $\nu=y/\rho\in\mathbb S(W)$, the unit sphere of $W$. If $\rho>0$, the resonance $k\cdot\omega(x)=0$ for $0\ne k\in\Gamma$ is equivalent to $\nu\in k^\perp$.

\Needspace{15\baselineskip}
The time exponent is determined by
\begin{equation}\label{q}
 \ell=1+\lfloor n/2\rfloor,\qquad
 q=\begin{cases}
 d,&d\le\ell,\\
 \max\{\ell,d-2\},&d>\ell .
 \end{cases}
\end{equation}

\begin{theorem}\label{volumeT}
Suppose $3\le d\le n$ and \eqref{inj} holds. Fix $0<a<1/(2q)$, allowing $a=1/(2q)$ also if $d\le\ell$. Let $E_\eps\subset K$ consist of the actions with $y=0$ or with $\nu$ in the bands of Definition~\ref{selection}. There are $c,C,\eps_0>0$ such that for every $0<\eps<\eps_0$, every admissible $P$ and every solution with $I(0)=x\in K\setminus E_\eps$,
\begin{equation}\label{uniform}
 |E_\eps|\le C\sqrt\eps,\qquad
 |I(t)-x|\le C\sqrt\eps\qquad (|t|\le\exp(c\eps^{-a})).
\end{equation}
For fixed $n,d,W$ the range of $a$ is sharp over the class of $h$ satisfying \eqref{inj}. The action radius is sharp for each such $h$ whenever $K$ has nonempty interior.
\end{theorem}

The constants depend only on $n,h,U,K,W,s,\mathcal D$ and $a$. Only the behaviour of $h$ near $K$ enters the estimate.

The full frequency admits a separate estimate. For small $v\in W$ and $x\in K$, Taylor's formula yields $|\omega(x+v)-\omega(x)-h''(x)v|\le C_h|v|^2$. By \eqref{inj}, with $v=I(t)-x$ on the interval in \eqref{uniform},
\begin{equation}\label{freqbound}
 \tfrac12 c_0 |I(t)-x|\le |\omega(I(t))-\omega(x)|
 \le C_h |I(t)-x|\le C'\sqrt\eps .
\end{equation}
For the angular velocity, Cauchy's inequality also yields $|\dot\theta(t)-\dot\theta(0)|\le C'\sqrt\eps+2\eps\sup|P_I|$.

\Needspace{8\baselineskip}
\begin{cor}\label{full}
Let $n\ge3$ and $W=\R^n$. Then $y=\omega(x)$, and $\det h''(x)\ne0$ on $K$ suffices for \eqref{uniform}. The sharp range for unrestricted perturbations is
\[
  0<a<\frac{1}{2(n-2)}\quad(n\ge5),\qquad
  0<a<\frac{1}{2(n-1)}\quad(n=3,4).
\]
\end{cor}
Indeed, \eqref{inj} reduces to nonsingularity and $q=\max\{n-2,1+\lfloor n/2\rfloor\}$ by \eqref{q}.

\Needspace{13\baselineskip}
\begin{remark}\label{precise}
Write $\LL=1+\log(1/\eps)$ and let $\ind$ denote an indicator. Define $M_\eps$ by
\begin{equation}\label{rootM}
 M_\eps^q=\eps^{-1/2}\LL^{-b},\qquad
 b=\ind_{\{d>\ell\}}+\ind_{\{d=\ell+2\}}.
\end{equation}
The same $E_\eps$ works up to time $\exp(cM_\eps)$ with constants independent of $a$. Conversely, for each $n,d,W$ as in Theorem~\ref{volumeT} there are fixed analytic data and a compact box $K$ in linear coordinates with the following property. For each $B>0$ there exist $c_B,C_B,\eps_B>0$ such that for all $0<\eps<\eps_B$ and measurable $E\subset K$ with $|E|\le B\sqrt\eps$, some $x\in K\setminus E$, initial angle and admissible $P$ satisfy
\begin{equation}\label{timedrift}
 |I(t)-x|\ge c_B>0\qquad\text{at some }0<t\le\exp(C_B M_\eps).
\end{equation}
Here $P$ may depend on $x,\eps$. For the radius, fix any $h,K$ as in Theorem~\ref{volumeT} with $\operatorname{int} K\ne\varnothing$. One admissible $P$ works for every $B>0$ and all sufficiently small $\eps$ depending on $B$. For each such $E$, some orbit from $K\setminus E$ travels at least $c_B\sqrt\eps$ by time $C_B/\sqrt\eps$.
\end{remark}

\Needspace{9\baselineskip}
\subsection{Excluded directions}

For each $W$, fix once and for all a lattice basis of $\Gamma$ and let $B_1$ be its column matrix. Take $B_1=\Id$ for $W=\R^n$. For $0\ne k\in\Z^d$ define
\begin{equation}\label{angles}
 e_k=\frac{B_1 k}{|B_1 k|},\qquad
 s_k=e_k\cdot\nu,\qquad r_k=|e_k\cdot\omega(x)|=\rho |s_k| .
\end{equation}
Thus $|s_k|=\sin\angle(\nu,e_k^\perp)$, where the angle lies in $[0,\pi/2]$. For $V\subset W$ let $h''(x)[V]$ denote the matrix of the restricted form in an orthonormal basis of $V$.

For the two strips in Figure~\ref{fig:direction}, return to \eqref{introline} with $W=\R^n$. Set $I(0)=x$, $\theta(0)=\theta_0$, $\phi=k\cdot\theta$ and $\lambda=k\cdot Ax$. Hamilton's equations yield
\begin{equation}\label{oneorbit}
 \dot\phi=k\cdot AI,\qquad
 \ddot\phi=c\eps k^\tr Ak\cos\phi=0,\qquad
 I(t)-x=c\eps k\int_0^t\cos(\phi(0)+\lambda\tau)\dif\tau .
\end{equation}
At $\theta_0=0$ and $\lambda=0$ this proves \eqref{introline}. For $r_k=|\lambda|/|k|>0$ we have
\[
 |I(t)-x|=\frac{c\eps}{r_k}|\sin\phi(t)-\sin\phi(0)|\le\frac{2c\eps}{r_k}.
\]
For $\theta_0=0$ the maximal drift is $c\eps/r_k$. Excluding $r_k\le\delta$ in (a) costs a volume of order $\delta$ in any fixed box whose interior meets the resonance, since $\nabla_x(e_k\cdot Ax)=Ae_k\ne0$.

For $\theta_0=0$, $r_k>0$ and $i$ independent of $k$,
\[
 e_i\cdot AI(t)=e_i\cdot Ax+
  c\eps(e_i^\tr Ae_k)\frac{|k|\sin(\lambda t)}{\lambda}.
\]
Hence the frequency reaches $i^\perp$ if and only if $r_i r_k\le c\eps|e_i^\tr Ae_k|$. This is (b) with $\beta=c\eps|e_i^\tr Ae_k|/\rho^2$. The coefficient $e_i^\tr Ae_k$ measures the shift normal to $i^\perp$ per unit displacement along $e_k$. The same coefficient with $A$ replaced by $h''(x)$ enters \eqref{width}.

\begin{definition}\label{selection}
Take $\sigma>0$ sufficiently small and $C_0,D_1,D_2$ sufficiently large as specified in Section~\ref{sec:vol}. These constants are independent of $P$ and $\eps$. Put $L=\lceil C_0\LL\rceil$, $M=\lfloor M_\eps\rfloor$ with $M_\eps$ from \eqref{rootM}. A low mode is an $i\in\Z^d$ with $0<|i|\le L$.

\smallskip
\noindent\emph{Low modes.} Exclude $x$ if, for some linearly independent family $S$ of $j$ low modes,
\begin{equation}\label{lowdir}
 \prod_{i\in S}\sin\angle(\nu,e_i^\perp)
      \le \frac{D_1\sqrt\eps}{\rho^j\LL^{j-1}\prod_{i\in S}|i|^{d+2}} .
\end{equation}
For $j=1$ this is the strip in Figure~\ref{fig:direction}(a) with $\delta=D_1\sqrt\eps/|i|^{d+2}$.

\smallskip
\noindent\emph{Remaining resonances.} For the surviving points put $u=\min(1,\min_i r_i)$ and
\begin{equation}\label{width}
 b_x(v)=\frac{D_2\eps}{\rho}\left(1+\sum_i
       \frac{e^{-\sigma|i|}|v^\tr h''(x)e_i|}{r_i}\right),
                \qquad v\in\mathbb S(W),
\end{equation}
where $i$ runs over the low modes. Let $V$ range over the proper nonzero subspaces of $W$ spanned by vectors $e_k$ with $0<|k|\le M$. Write $r=\dim V$. Exclude $x$ if one such $V$ satisfies both inequalities
\begin{equation}\label{highdir}
 \begin{aligned}
      |v\cdot\nu|&\le b_x(v) \quad\text{for every unit }v\in V,\\
      |\det h''(x)[V]|&\le D_2
       \begin{cases}
          \sqrt\eps,&r=1,\\
          (\eps/u)^{3/5},&r\ge2 .
       \end{cases}
 \end{aligned}
\end{equation}
\end{definition}

For a single resonance $V=\R e_k$ the two inequalities read
\[
    \sin\angle(\nu,e_k^\perp)\le b_x(e_k),\qquad
    |e_k^\tr h''(x)e_k|\le D_2\sqrt\eps .
\]
For several resonances the first inequality describes a neighbourhood of the intersection of their hyperplanes. Section~\ref{sec:vol} identifies this neighbourhood using a ball and a sum of segments. The exponent $3/5$ is a sufficient choice in the determinant test.

\Needspace{12\baselineskip}
\subsection{Excluding whole rays}

The widths in \eqref{lowdir} and \eqref{width} depend on the initial action. We now require $E_\eps=\{x\in K:\nu(x)\in\mathcal B_\eps\}$ for a set $\mathcal B_\eps\subset\mathbb S(W)$. Write $|\cdot|_{\mathbb S}$ for surface measure.

\begin{prop}\label{rays}
Suppose $3\le d\le n$, \eqref{inj} holds and $\rho\ge\rho_0>0$ on $K$. The sharp uniform time scale for exclusions by direction alone is $\exp(cN_\eps)$, where
\begin{equation}\label{rayN}
              N_\eps^d=\frac{\eps^{-1/2}}{\LL}.
\end{equation}
For a sufficiently large fixed $D$ let $\mathcal B_\eps$ consist of the directions satisfying
\begin{equation}\label{raycut}
        |s_i s_k|\le\frac{D\eps}{|i|^{2d+2}}
       \qquad\text{for some }i,k\in\Z^d,\quad 0<|i|\le |k|\le N_\eps .
\end{equation}
For all sufficiently small $\eps$, $|\mathcal B_\eps|_{\mathbb S}+|E_\eps|\le C\sqrt\eps$ and \eqref{uniform} holds up to $\exp(cN_\eps)$ on $K\setminus E_\eps$. The constants may also depend on $\rho_0$. For each $n,d,W$ there are fixed analytic data for which \eqref{timedrift} holds with $N_\eps$ in place of $M_\eps$ for every exclusion by direction, with the same quantifiers as in Remark~\ref{precise}.
\end{prop}

Taking $i=k$ in \eqref{raycut} removes the belt $|s_k|\le\sqrt{D\eps}/|k|^{d+1}$. Pairs of independent vectors remove the regions illustrated in Figure~\ref{fig:direction}(b). The sharp range of time powers is $0<a<1/(2d)$.

For arbitrary $K$ one can apply the product test at each radius. Discard $y=0$ and replace $|s_i s_k|$ in \eqref{raycut} by $r_i r_k=\rho^2|s_i s_k|$. The volume and stability bounds at time $\exp(cN_\eps)$ still hold. The bands now widen as $\rho$ decreases.

To see why $\rho_0>0$ matters, take $W=\R^n$, $A,k$ as in \eqref{introline}, $0<c\le e^{-s|k|_1}$ and $K$ a ball about zero. For $x=rA^{-1}\nu$, $|\nu|=1$, $\theta_0=0$ and $0<r\le\eps$, choose a fixed $T>0$ with $T|k|\le\pi/3$. By \eqref{oneorbit},
\[
 |\phi(t)|=rt|k\cdot\nu|\le\pi/3\quad(0\le t\le T/\eps),\qquad
 |I(T/\eps)-x|\ge cT|k|/2 .
\]
Thus a selection by direction alone would have to discard the whole ball.

\Needspace{13\baselineskip}
\subsection{Stability at a fixed action}

Now assume that $U$ is connected. We allow $1\le d\le n$ and arbitrary real analytic $h$. Define
\begin{equation}\label{flat}
 F=\{v\in\R^n:v\cdot\omega(I)=0\ \text{for every }I\in U\}.
\end{equation}
Thus $v\in F$ precisely when $h$ is constant on every segment in $U$ parallel to $v$.

\begin{theorem}\label{fixed}
There is a set $E=E(h,U)\subset U$ with $\dim_{\mathrm H}E\le n-1$ such that for each $x\in U\setminus E$ the estimate
\begin{equation}\label{point}
 |I(t)-x|\le C\eps\qquad
 \bigl(I(0)=x,\quad |t|\le\exp(c\eps^{-a})\bigr)
\end{equation}
holds for some $a,c,C,\eps_0>0$, every $0<\eps<\eps_0$, every admissible $P$ and every initial angle if and only if there exist $c_0,B>0$ such that
\begin{equation}\label{arithmetic}
 \dist(k,F)\ge c_0|k|^{-B}\qquad(0\ne k\in\Gamma).
\end{equation}
The constants in \eqref{point} and $\eps_0$ may depend on $x$ and the fixed analytic data. If \eqref{arithmetic} fails, then for every $x\in U$ there exist $\delta_x>0$, $\eps_j\downarrow0$, admissible $P_j$ and solutions starting at $(0,x)$ with
\[
 |I_j(t_j)-x|\ge\delta_x,\qquad
 \log t_j=o(\eps_j^{-a})\quad\text{for every }a>0 .
\]
\end{theorem}

Here $\dim_{\mathrm H}$ denotes Hausdorff dimension. If $F=\R^n$, take $E=\varnothing$. Otherwise $E$ consists of the zeros of $\omega$ and the points where no $c_1,p>0$ satisfy
\begin{equation}\label{fixedangles}
 \left|\frac{\omega(x)}{|\omega(x)|}\cdot
 \frac{\Pi_{F^\perp} k}{|\Pi_{F^\perp} k|}\right|
       \ge c_1|k|^{-p}\qquad(k\in\Z^n\setminus F).
\end{equation}
If \eqref{fixedangles} and \eqref{arithmetic} hold with $p$ a positive integer, any $0<a<(2p+2n+3+B)^{-1}$ suffices in \eqref{point}.

Condition \eqref{inj} at a single point $x_0$ suffices for \eqref{arithmetic}. Indeed, $h''(x_0)v=\nabla(v\cdot\omega)(x_0)=0$ for $v\in F$. Thus
\[
 F\cap W\subset\ker h''(x_0)\cap W=\{0\},\qquad
 \dist(k,F)\ge |k|\min_{w\in\mathbb S(W)}\dist(w,F)>0
 \quad(0\ne k\in\Gamma).
\]

The dimension bound is attained for $W=\R^n$, $n\ge2$. Take $A=\diag(1,\ldots,1,-(n-1))$, $k=(1,\ldots,1)$, $h(I)=I^\tr AI/2$ and $0<c\le e^{-s|k|_1}$. At every $x$ in the section $k^\tr Ax=0$, \eqref{introline} implies $|I(\delta/(c\eps|k|))-x|=\delta$ for small fixed $\delta>0$, contradicting \eqref{point}. Hence $E\supset U\cap\{x:k^\tr Ax=0\}$ and $\dim_{\mathrm H} E=n-1$ whenever the section is nonempty.

\section{From an orbit to a resonance}\label{sec:orbit}

The normalizing map can move an initial action by $C\sqrt\eps$. Enlarging every resonance by this radius would lose the volume bound in Theorem~\ref{volumeT}. We keep the direction and size of each mode's contribution to the frequency shift. Write $A_1\ls A_2$ if $A_1\le C A_2$ with $C$ depending only on the fixed data, and $A_1\asymp A_2$ if both inequalities hold. We measure the covolume of a lattice in its span.

\subsection{Reduced coordinates}

Complete $B_1$ in \eqref{angles} to a unimodular matrix $B=(B_1,B_2)$. Indeed, $\Gamma$ is saturated, that is, $mk\in\Gamma$ with $0\ne m\in\Z$, $k\in\Z^n$ implies $k\in\Gamma$ (see Appendix~\ref{app:graph} for the extension). Set
\[
 I=B(X,f),\qquad (\alpha,\beta)=B^\tr\theta,\qquad
 g(X,f)=h(B(X,f)).
\]
This is a canonical transformation, and \eqref{support} makes the last $n-d$ actions constant, since
\begin{align*}
 I\cdot\dd\theta&=X\cdot\dd\alpha+f\cdot\dd\beta,\\
 k=B_1 j&\ \Longrightarrow\ k\cdot\theta=j\cdot\alpha,\qquad
 \dot f=-\eps\partial_\beta P=0 .
\end{align*}
For fixed $f$, the frequency and Hessian in the first $d$ actions are
\begin{equation}\label{chart}
 y=g_X(X,f)=B_1^\tr\omega(I),\qquad A=g_{XX}(X,f)=B_1^\tr h''(I)B_1 .
\end{equation}
By \eqref{inj},
\[
 D_{(X,f)}y=(A,g_{Xf})=B_1^\tr h''(I)B,\qquad
 (D_{(X,f)}y)^\tr v=0\ \Longrightarrow\ h''(I)B_1v=0\
 \Longrightarrow\ v=0 .
\]
Thus the derivative of $y$ has rank $d$. Adjoin $n-d$ linear coordinates $\zeta$ to $y$ and apply the inverse function theorem. By compactness, finitely many such charts cover $K$, with bounded Jacobians and inverse Jacobians on slightly larger boxes. We fix $\zeta$ when estimating volumes and write $A(y)$, whereas we fix $f$ along an orbit.

To distinguish the frequency in \eqref{chart} from the one in Section~2, put $T=B_1$, $y^\circ=\Pi_W\omega(I)$, $e_i^\circ=Ti/|Ti|$ and $r_i^\circ=|e_i^\circ\cdot y^\circ|$. In reduced coordinates set $e_i=i/|i|$ and $r_i=|e_i\cdot y|$. For $w\in\R^d$ we have
\begin{align}
 y&=T^\tr y^\circ,\qquad |y|\asymp |y^\circ|,\qquad
 r_i=\frac{|Ti|}{|i|}r_i^\circ\asymp r_i^\circ,\nonumber\\
 w\cdot y&=Tw\cdot y^\circ,\qquad
 \frac{w^\tr Ae_i}{r_i}
   =\frac{(Tw)^\tr h''(I)e_i^\circ}{r_i^\circ} ,\label{metric}
\end{align}
where the quotients are used only for $r_i\ne0$. If $U_1,U_2$ are orthonormal frames of $V\subset\R^d$ and $TV\subset W$, put $TU_1=U_2R_1$. Then
\[
 |\det A[V]|=|\det R_1|^2\,|\det h''(I)[TV]|,\qquad
 \|R_1\|+\|R_1^{-1}\|\ls1 .
\]
Multiply the first test in \eqref{highdir} by $|y^\circ|$ and extend it by homogeneity to $TV$. These identities transfer \eqref{highdir}, \eqref{lowdir} and \eqref{raycut} in both directions up to fixed factors.

Put $k_0=2d-n$. If $k_0>0$, then $A$ has at least $k_0$ singular values bounded below uniformly. In fact
\[
 \dim\ker g_{Xf}^\tr\ge d-(n-d)=k_0,\qquad
 |Av|=|(D_{(X,f)}y)^\tr v|\gtrsim |v|
       \quad (v\in\ker g_{Xf}^\tr).
\]
Each compression of the form to a space $S$ of codimension $j$ retains at least $k_0-2j$ such singular values. Indeed, for $L=\ker g_{Xf}^\tr\cap S\cap A^{-1}S$ we have
\[
 \dim L\ge k_0-2j,\qquad |\Pi_S Av|=|Av|\gtrsim|v|\quad(v\in L).
\]
We use this for $j=1,2$ in the count of single resonances. Since $d-\ell=\lceil k_0/2\rceil-1$, \eqref{q} and \eqref{rootM} imply
\begin{equation}\label{qranks}
 (q,b)=
 \begin{cases}
 (d,0),&k_0\le2,\\
 (d-1,1),&3\le k_0\le4,\\
 (d-2,2),&5\le k_0\le6,\\
 (d-2,1),&k_0\ge7 .
 \end{cases}
\end{equation}

In Sections~\ref{sec:orbit} and~\ref{sec:vol}, $x$ denotes the initial value of $X$, and $I,\theta,h,P$ denote the reduced variables and functions unless stated otherwise. Thus $y=\nabla h(x)$ and $A(y)=h''(x)$. Choose $\sigma$ in \eqref{width} so that $2\sigma\|(B^{-1})^\tr\|_{\infty\to\infty}<s$. By the angle transformation above, the reduced perturbation is bounded by one on the strip of width $2\sigma$. We denote this reduced width by $s$.

\subsection{Low modes}\label{sec:low}

By \eqref{metric}, the left side of \eqref{lowdir} multiplied by $\rho^j$ is comparable to $\prod_{i\in S}r_i$. We replace $\sqrt\eps$ on the right by $\sqrt\eps\le\gamma\le1$ for use in Remark~\ref{volumechange}. For $0<b<1$ and $C\ge1$, set $t_a=C e^{-w_a}$ in the positive orthant of $[-C,C]^j$. Integration over $\sum w_a=w$ yields
\begin{equation}\label{productint}
 \left|\left\{t\in[-C,C]^j:\prod_{a=1}^j|t_a|\le b\right\}\right|
 =\frac{(2C)^j}{(j-1)!}\int_{\log(C^j/b)}^\infty e^{-w}w^{j-1}\dif w
 \ls b(1+|\log b|)^{j-1}.
\end{equation}
For $b\ge1$ use the box volume. For $S=\{i_1,\dots,i_j\}$ independent the Jacobian of $t_a=e_{i_a}\cdot y$, completed by orthogonal coordinates, satisfies
\[
 |e_{i_1}\wedge\cdots\wedge e_{i_j}|
 =\frac{|i_1\wedge\cdots\wedge i_j|}{\prod_a |i_a|}
 \ge \prod_a |i_a|^{-1},
\]
since a nonzero integer minor has modulus at least one. With $b_S=D_1\gamma\LL^{1-j}\prod_{i\in S}|i|^{-d-2}$ we have $1+|\log b_S|\ls\LL$. Hence by \eqref{metric} and \eqref{productint} the volume in each frequency box is at most
\begin{align}
 \sum_S C b_S \LL^{|S|-1}\prod_{i\in S}|i|
 &\ls\gamma\sum_{j=1}^d
          \left(\sum_{0\ne i\in\Z^d}|i|^{-d-1}\right)^j
 \ls\gamma .\label{lowvol}
\end{align}

Unless stated otherwise, the indices $i,j$ in sums over low modes satisfy $0<|i|,|j|\le L$. Set
\[
 \tau=\min(1,\min_i e^{s|i|/4}r_i(y)),\qquad R=\eps/\tau .
\]
Choose a primitive minimizer $l$ of $r_i$, that is, one with relatively prime coordinates. Set $u=\min(1,r_l)$, $v=\min(1,\min_{i\nparallel l}r_i)$ and $\eta=\min(10^{-6},1/(8d))$. For each large $D_0$, we can choose $D_1$ so that outside \eqref{lowdir},
\begin{equation}\label{good}
 \tau\ge\gamma,\qquad u\ge D_0 R,\qquad
 \prod_{i\in S}r_i(y)\ge P_*:=\gamma\eps^\eta
 \quad\text{for every independent family }S\text{ of low modes}.
\end{equation}
Indeed, $\inf_{t\ge1}e^{s t/4}t^{-d-2}>0$, and
\[
 \prod_{i\in S}r_i\gtrsim D_1\gamma\LL^{1-d} L^{-d(d+2)}
       \ge \gamma\eps^\eta
\]
for sufficiently small $\eps$. If $\tau=1$, then $u\tau\ge P_*>D_0\eps$ for small $\eps$. Otherwise let $i$ attain $\tau$. Now $u=r_l$ and
\[
 u\tau=e^{s|i|/4}r_l r_i\ge
 \begin{cases}
    P_*,&i\nparallel l,\\
    cD_1^2\gamma^2 e^{s|i|/4}|i|^{-2d-4},&i\parallel l.
 \end{cases}
\]
The second bound exceeds $D_0\eps$ once $D_1$ is large. Since $u\le\tau$, we obtain
\begin{equation}\label{uru}
 R\le\eps/\gamma\le\sqrt\eps,\qquad uR\ls\eps,\qquad
 u,\ uv\gtrsim P_* .
\end{equation}
For independent $i,j$, the two-mode inequality in \eqref{lowdir} also implies
\begin{equation}\label{weighted}
 r_i r_j\ge b_{ij}:=\gamma\LL^{-1}e^{-\chi(|i|+|j|)},\qquad \chi=s/16 .
\end{equation}
Indeed $e^{\chi t} t^{-d-2}$ has a positive lower bound for $t\ge1$. We use \eqref{weighted} in Appendix~\ref{app:middle}.

\subsection{Fourier estimates}\label{sec:fourier}

On a complex action domain $D$ use the Fourier coefficients and norm
\[
 f_k(J)=(2\pi)^{-d}\int_{\T^d} f(\theta,J)e^{-\ii k\cdot\theta}\dif\theta,
 \qquad \|f\|_{w,D}=\sum_k e^{w|k|_1}\sup_D |f_k|.
\]
We write $\av{f}_\theta=f_0$ for the angle average and sum the component norms for vectors. The inequality $|k+l|_1\le |k|_1+|l|_1$ implies $\|fg\|_{w,D}\le\|f\|_{w,D}\|g\|_{w,D}$. Shift contour $j$ by $-\ii s'\operatorname{sgn} k_j$ and let $s'\uparrow s$. Applying Cauchy's formula in a polydisc of fixed radius $r_0$ about $x$ yields
\begin{equation}\label{norm}
 |P_k|\le e^{-s|k|_1},\qquad
 |[\zeta^\mu]P_k(x+\zeta)|\le r_0^{-|\mu|_1}e^{-s|k|_1}.
\end{equation}
Write $\|\cdot\|_w=\|\cdot\|_{w,D}$. For $\|Y\|_w,\|\widetilde Y\|_w\le r_0/2$ and $0<w<s$, the Taylor series and the identity for the difference of two products imply
\begin{align}
 \|P(\theta,x+Y)\|_w
  &\le S(w)\sum_{\mu\in\mathbb N_0^d}2^{-|\mu|_1}=2^d S(w),\nonumber\\
 \|P(\theta,x+Y)-P(\theta,x+\widetilde Y)\|_w
  &\le C S(w)\|Y-\widetilde Y\|_w,\qquad
 S(w)=\left(\frac{1+e^{w-s}}{1-e^{w-s}}\right)^d .\label{composition}
\end{align}
Indeed $S(w)=\sum_k e^{-(s-w)|k|_1}$. In each monomial of degree $j\ge1$ we replace the factors one at a time, so that
\[
 \|Y^\mu-\widetilde Y^\mu\|_w
 \le j(r_0/2)^{j-1}\|Y-\widetilde Y\|_w,\qquad
 \sum_{\mu\in\mathbb N_0^d}|\mu|_1 2^{-|\mu|_1}<\infty .
\]

\subsection{Frequency shifts}

\begin{lemma}\label{shifts}
Given $B_0\ge3$, choose $C_0,D_0$ sufficiently large. If $\tau\ge\sqrt\eps$ and $u\ge D_0R$, a canonical map
\[
    I=x+J+Y(\theta,J),\qquad \psi=\theta+S_J(\theta,J),\qquad Y=S_\theta
\]
transforms \eqref{H} on a fixed angle strip and $|J|\le c u$ into $h_1(J)+F_1(\psi,J)$, where
\begin{align}
 \|F_1\|_\infty&\le\eps^{B_0},\qquad
 |J_0|+\|Y\|_\infty\ls R,\qquad
 \|D^m h_1\|_\infty\ls_m u^{2-m}\quad (m\ge2),\label{sizes}\\
 y_*:=\nabla h_1(J_0)
 &=y+\sum_i c_i Ae_i+O(\eps),\qquad
 |c_i|\ls\eps e^{-c_1|i|}/r_i(y),\quad \sum_i |c_i|\ls R .\label{shift}
\end{align}
Here $c_1=s/2$, $J_0$ corresponds to $I(0)=x$, and all estimates are uniform in the initial angle.
\end{lemma}
\begin{proof}
For a scalar function $g$ define the Fourier multiplier $\mathcal D_L$ by
\[
 (\mathcal D_Lg)_i=-\frac{i\,g_i}{i\cdot y}\quad(0<|i|\le L),\qquad
 (\mathcal D_Lg)_i=0\quad\text{otherwise}.
\]
Here $i$ is a wave vector. On $|J|\le4cu$ use the norm of Section~\ref{sec:fourier} at width $s/2$ and solve
\begin{align}
 Y&=\mathcal D_L \mathcal F(Y),\nonumber\\
 \mathcal F(Y)&=h(x+J+Y)-h(x+J)-y\cdot Y+\eps P(\theta,x+J+Y).\label{hj2}
\end{align}
Write $T(Y)=\mathcal D_L\mathcal F(Y)$. For $Y_t=\widetilde Y+t(Y-\widetilde Y)$ the integrable terms satisfy
\begin{align*}
 &h(x+J+Y)-h(x+J+\widetilde Y)-y\cdot(Y-\widetilde Y)\\
 &\qquad=\int_0^1\int_0^1
  (Y-\widetilde Y)^\tr h''(x+r(J+Y_t))(J+Y_t)\dif r\dif t .
\end{align*}
The norm of the Hessian in this identity is bounded by the convergent Taylor series on a fixed complex ball.
Since $r_i\ge \tau e^{-s|i|/4}$ and $r_i\ge u$, \eqref{norm} and \eqref{composition} imply, on $\|Y\|,\|\widetilde Y\|\le C_2R$,
\begin{align*}
 \|T(0)\|&\ls \eps\sum_i e^{-s|i|/2}/r_i
       \le R\sum_i e^{-s|i|/4}\ls R,\\
 \|T(Y)-T(\widetilde Y)\|&\le
       \frac{C(4cu+C_2R+\eps)}{u}\|Y-\widetilde Y\|.
\end{align*}
Fix $C_2$ so that $\|T(0)\|\le C_2 R/2$. Since $\eps\le R\le u/D_0$, first taking $c$ small and then $D_0$ large makes the Lipschitz constant less than $1/2$. Iteration from zero converges, and the fixed point is $Y=S_\theta$ with $S_i=\ii\mathcal F(Y)_i/(i\cdot y)$ on nonzero low modes and zero otherwise. Since $u\le\tau$, $uR\le\eps$ and $R^2\le\eps$. Thus
\begin{equation}\label{field}
 \|\mathcal F(Y)\|\ls\eps+cuR+R^2\ls\eps,\qquad
 |Y_i|\ls\eps e^{-s|i|/2}/r_i .
\end{equation}
The generating function $(x+J)\cdot\theta+S(\theta,J)$ has differential $I\cdot\dd\theta+\psi\cdot\dd J$. On $|J|\le2cu$ and a smaller angle strip, Cauchy's bounds imply
\[
 \|S_J\|+\|Y_J\|\ls R/u,\qquad
 \|S_{JJ}\|\ls R/u^2,\qquad R/u\le D_0^{-1}.
\]
Fixing $D_0$ large, both $C R/u$ and $\|S_J\|$ are smaller than the available angle margin. The equations $\theta=\psi-S_J(\theta,J)$ and $J_0=-Y(\theta_0,J_0)$ are contractions on a smaller strip and on $|J_0|\le cu$, respectively. Write $\theta=\psi+W_1(\psi,J)$. Implicit differentiation yields
\[
 \Id+(W_1)_\psi=(\Id+S_{J\theta})^{-1},\qquad
 (W_1)_J=-(\Id+S_{J\theta})^{-1}S_{JJ}.
\]
Thus $\|(W_1)_\psi\|\ls1$ and $\|(W_1)_J\|\ls1/u$. As $y\cdot Y_i=-\mathcal F(Y)_i$ on the retained modes,
\[
 h_1=h(x+J)+\av{\mathcal F(Y)}_\theta,\qquad
 F_1=\mathcal F(Y)_{>L}(\psi+W_1,J).
\]
On a smaller fixed strip $|\Im(\psi+W_1)|_\infty\le s/2-c'$ for a constant $c'>0$. Thus $\|F_1\|_\infty\le e^{-c'L}\|\mathcal F(Y)\|\le\eps^{B_0}$ once $C_0$ is large. Since $\av{Y}_\theta=0$,
\begin{align*}
 h_1-h(x+J)-\eps P_0(x+J)
  &=\int_0^1(1-t)\av{Y^\tr h''(x+J+tY)Y}_\theta\dif t\\
  &\quad+\eps\av{P(\theta,x+J+Y)-P(\theta,x+J)}_\theta .
\end{align*}
By \eqref{composition},
\begin{equation}\label{average}
 \|h_1-h(x+J)-\eps P_0(x+J)\|_\infty\ls R^2+\eps R\ls R^2.
\end{equation}
For $j\ge2$ the last error contributes $C_jR^2u^{-j}\ls_j u^{2-j}$ by Cauchy's formula. This proves \eqref{sizes}.

A direct derivative of \eqref{average} costs $O(R^2/u)$, which can exceed the $O(\eps)$ error in \eqref{shift}. To preserve the directions of the correction we differentiate the inverse angle transformation along the flow. At fixed $J_0$ the resulting identity of vector fields is
\begin{align*}
 h_I(x+J_0+Y)+\eps P_I
   &=(\Id+(W_1)_\psi)(y_*+(F_1)_J)-(W_1)_J(F_1)_\psi .
\end{align*}
Taylor's formula and Cauchy's estimates on a smaller domain imply
\[
 h_I(x+J_0+Y)=y+A(J_0+Y)+O(R^2),\quad
  |(F_1)_J|\ls\eps^{B_0}/u,\quad |(F_1)_\psi|\ls\eps^{B_0}.
\]
Averaging in $\psi$ and using $\av{(W_1)_\psi}_\psi=0$, we obtain
\[
 y_*=y+A\bigl(J_0+\av{Y(\psi+W_1,J_0)}_\psi\bigr)
            +O(\eps+R^2+\eps^{B_0}/u).
\]
The error is $O(\eps)$ by $R^2\le\eps$, $u\ge D_0\eps$ and $B_0\ge3$. Insert $J_0=-Y(\theta_0,J_0)$ and write $Y_i=e_i v_i$ for $0<|i|\le L$. The coefficient of $Ae_i$ before pairing opposite modes is
\[
 v_i(J_0)\left(\av{\exp(\ii i\cdot(\psi+W_1))}_\psi
                     -\exp(\ii i\cdot\theta_0)\right).
\]
Its modulus on the real torus is at most $2|v_i(J_0)|$. After pairing conjugate modes the coefficients are real and, by \eqref{field}, satisfy $\sum_i|c_i|\ls\eps\sum_i e^{-s|i|/2}/r_i\ls R$. This proves \eqref{shift}.
\end{proof}

\subsection{Transverse displacement}

We call $V\subset\R^d$ a resonance space of order $M$ if it is spanned by integer vectors of length at most $M$. We include $\{0\}$. To allow up to $d$ successive reductions of the dimension, set
\[
 p_0=20,\qquad p_{j+1}=4p_j+d+20,\qquad
 p_*=p_d,\qquad B_*=30p_*+100 .
\]
Apply Lemma~\ref{shifts} with $B_0=B_*$. In the next two lemmas assume $\tau\ge\sqrt\eps$, $u\ge D_0R$ and $1\le M\le\eps^{-1}$, with $M$ an integer.

\Needspace{8\baselineskip}
\begin{lemma}\label{transverse}
There exists $c_*>0$ with the following property. Let $V$ be a resonance space of order $M$. Suppose an orbit segment of duration at most $\exp(c_*M)$ lies in $|J-J_0|\le\eps^{20}$ and satisfies
\[
 |k\cdot\nabla h_1(J)|\ge 2\delta=\eps^{p_*}
 \qquad(0<|k|\le M,\ k\notin V).
\]
Then for any two times on the segment,
\begin{equation}\label{trans}
 |\Pi_{V^\perp}(J(t)-J(t'))|\le\eps^{10p_*}. \qedhere
\end{equation}
\end{lemma}
\begin{proof}
By \eqref{sizes}, for $J$ on the arc and $|J'-J|\le c\delta/M$,
\[
 |k\cdot(\nabla h_1(J')-\nabla h_1(J))|
       \le CM |J'-J|\le\delta
\]
for small fixed $c$. We use this complex neighbourhood of the entire arc at every step.

Write the current Hamiltonian as $h_1+Z+F$, with the modes of $Z$ in $V$. Split $F=F_V+F_-+F_+$ into its modes in $V$ and its remaining modes of lengths $\le M$ and $>M$, respectively. Set $Z'=Z+F_V$. With $\{U,G\}=U_\psi\cdot G_J-U_J\cdot G_\psi$, take
\[
 G_k=\frac{(F_-)_k}{\ii k\cdot\nabla h_1}
 \quad (0<|k|\le M,\ k\notin V),\qquad G_k=0\ \text{otherwise}.
\]
Then $\{h_1,G\}=-F_-$ and $\|G\|\le\|F\|/\delta$. Let $\delta_J=c_2\delta/M^2$, $\delta_\psi=c_3/M$ be the losses of action radius and angle width. For a fixed $j\ge1$, write $\|\cdot\|_i$ for the norm after losses $(\frac12+\frac{i}{2j})(\delta_J,\delta_\psi)$, $0\le i\le j$, and $\|\cdot\|'=\|\cdot\|_j$. By Cauchy's inequality and $\sup_{t\ge0}te^{-bt}\le1/b$,
\begin{align*}
 \delta_J\|G_J\|_0+\delta_\psi\|G_\psi\|_0&\ls\|G\|,\\
 \delta_J\|U_J\|_i+\delta_\psi\|U_\psi\|_i&\ls j\|U\|_{i-1},\qquad 1\le i\le j,\\
 \|\{U,G\}\|_i&\le \frac{Cj\|G\|}{\delta_J\delta_\psi}\|U\|_{i-1}.
\end{align*}
Iterating and using $j!\ge(j/e)^j$ yields
\[
 \frac{\|\operatorname{ad}_G^j U\|'}{j!}
 \le\frac1{j!}\left(\frac{Cj\|G\|}{\delta_J\delta_\psi}\right)^j\|U\|
 \le\left(\frac{C e\|G\|}{\delta_J\delta_\psi}\right)^j\|U\|,
 \qquad \operatorname{ad}_G U=\{U,G\}.
\]
If $C e\|G\|/(\delta_J\delta_\psi)<1/2$ with $C$ large, the first derivative bound keeps the flow $\Phi_G^t$ in the larger domain for $|t|\le3/2$. Since $\partial_t(U\circ\Phi_G^t)=\{U,G\}\circ\Phi_G^t$, the series converges to $U\circ\Phi_G^1$. Using the homological equation and $\|F_+\|'\le e^{-\delta_\psi M}\|F\|$, the pullback $h_1+Z'+F'$ satisfies
\begin{align*}
 F'&=F_++\sum_{j\ge1}\frac{\operatorname{ad}_G^j}{j!}
         \left(Z'+F_-+F_+-\frac{F_-}{j+1}\right),\\
 \|F'\|'&\le\bigl(e^{-c_3}+CM^3\delta^{-2}(\|Z\|+\|F\|)\bigr)\|F\|.
\end{align*}
Choose $c_2,c_3$ so that the $M$ steps use less than half the available widths. Let $F^{(j)},Z^{(j)}$ be the remainders and resonant parts after $j$ steps, with $F^{(0)}=F_1$ and $Z^{(0)}=0$. On a strip narrowed by $\Delta>0$, \eqref{sizes} yields $\|F^{(0)}\|\le\eps^{B_*}\sum_k e^{-\Delta |k|_1}=C_4\eps^{B_*}$. Set $\xi_0=(1+e^{-c_3})/2$. Since $M^3\delta^{-2}\eps^{B_*}\le4\eps^{B_*-3-2p_*}=o(1)$, we obtain by induction
\[
 \|F^{(j)}\|\le C_4\eps^{B_*}\xi_0^j,\qquad
 \|Z^{(j)}\|\le\sum_{i<j}\|F^{(i)}\|
      \le C_4\eps^{B_*}/(1-\xi_0).
\]
In particular $C e\|G\|/(\delta_J\delta_\psi)<1/2$ at each step. In either direction the coordinate changes satisfy
\begin{align*}
 \sum_{j<M}\|\Delta J^{(j)}\|&\ls
     (\delta_\psi\delta)^{-1}\sum_{j<M}\|F^{(j)}\|\ls M\eps^{B_*}/\delta=o(\delta/M),\\
 \sum_{j<M}\|\Delta\psi^{(j)}\|&\ls
     (\delta_J\delta)^{-1}\sum_{j<M}\|F^{(j)}\|\ls M^2\eps^{B_*}/\delta^2=o(1).
\end{align*}
The unused margins therefore contain the transformed arc. In the final variables $\Pi_{V^\perp}\partial_\psi Z^{(M)}=0$, and the derivative of $F^{(M)}$ on the real torus is $O(\eps^{B_*}\xi_0^M)$. Integrating Hamilton's equation for $0<c_*<-\log\xi_0$ and including both endpoint errors, we obtain
\[
 |\Pi_{V^\perp}(J(t)-J(t'))|\le C\eps^{B_*}\bigl(M/\delta+\exp(c_*M)\xi_0^M\bigr)\le\eps^{10p_*}.
\]
\end{proof}

\subsection{Necessary conditions for drift}

For symmetric $A$ write $A[V]=\Pi_V A|_V$ in an orthonormal frame of $V$. Let $\smin$ denote the least singular value. To apply Lemma~\ref{transverse}, we first find a subarc on which a fixed set of divisors stays small.

\begin{lemma}\label{escape}
If $|J-J_0|$ first reaches $\eps^{20}$ by time $\exp(c_*M)$ in either time direction, there is a resonance space $V$ of order $M$, $1\le r=\dim V<d$, such that
\begin{equation}\label{force}
 |\Pi_V y_*|\ls\eps^{20},\qquad \smin(H_V)\ls\eps^{10},
 \qquad H_V=h_1''(J_0)[V].
\end{equation}
Let $e$ be a unit eigenvector of $H_V$ for an eigenvalue of smallest modulus. For $r\ge2$ let $\lambda$ be the second smallest modulus, counted with multiplicity. At $J_0$ we have
\begin{equation}\label{higher}
 \begin{aligned}
 |D_e^4 h_1|&\ls\eps^{10} &&(r=1),\\
 |D_e^3 h_1|&\ls\eps^{10} &&(r\ge2,\ \lambda>\eps^2).
 \end{aligned}
\end{equation}
\end{lemma}
\begin{proof}
Starting with $V=\R^d$ and the full arc, we reduce $\dim V$ whenever the projected gradient is large somewhere. At step $j$ the diameter lies between $a=\eps^{p_j}$ and $2a$. Let $J'$ be a point of this arc with $|\Pi_V\nabla h_1(J')|\ge\eps^{4p_j+10}$, if one exists. Set
\[
 b=\eps^{4p_j+d+13},\qquad
 V'=\spn\{k\in V\cap\Z^d:0<|k|\le M,\ |k\cdot\nabla h_1(J')|\le b\}.
\]
If $V'=V$, form a matrix $K$ from $r=\dim V$ independent columns of this set. Since $\det(K^\tr K)$ is a positive integer,
\[
 1\le\prod_{i=1}^r s_i(K)\le(CM)^{r-1}\smin(K),\qquad
 |\Pi_V\nabla h_1(J')|\le\frac{\sqrt r\, b}{\smin(K)}
 \ls M^{d-1}b\le\eps^{4p_j+14}=o(\eps^{4p_j+10}),
\]
where $s_i(K)$ are the singular values. This contradiction proves $\dim V'<\dim V$. From $J'$ follow the arc towards an endpoint of a diameter at distance at least $a/2$. Stop at the first distance $\eps^{p_{j+1}}$. On this shorter arc, for $k\in(V\setminus V')\cap\Z^d$, $|k|\le M$,
\[
 |k\cdot\nabla h_1(J)|\ge b-CM\eps^{p_{j+1}}
 \ge b(1-C\eps^6)\ge b/2\ge2\delta.
\]
The previous bound persists for $k\notin V$, so Lemma~\ref{transverse} applies to $V'$. If $V'=\{0\}$, then \eqref{trans} implies $\eps^{p_{j+1}}\le\eps^{10p_*}$, a contradiction. Hence after at most $d-1$ reductions,
\begin{equation}\label{flatgrad}
         |\Pi_V\nabla h_1|\le\eps^{4p_j+10}\quad\text{along the subarc}.
\end{equation}
By \eqref{sizes}, $|\Pi_V y_*|\le\eps^{4p_j+10}+C\eps^{20}$. At full rank this contradicts $|y_*|\ge|y|-CR\ge u/2$ by \eqref{shift} and $u\ge D_0R$. Choose two points $J_a,J_b$ on the subarc with $|J_b-J_a|\ge a$ and put $v=J_b-J_a$. By \eqref{trans}, $|\Pi_Vv|\ge a-\eps^{10p_*}\ge a/2$. Integrating the Hessian on the segment and using $\|D^3h_1\|\ls u^{-1}$, we obtain
\begin{align*}
 |H_V\Pi_Vv|&\le2\eps^{4p_j+10}+C|\Pi_{V^\perp}v|+C(\eps^{20}/u)|v|,\\
 \smin(H_V)&\le |H_V\Pi_Vv|/|\Pi_Vv|
        \ls (\eps^{4p_j+10}+\eps^{10p_*})/a+\eps^{20}/u\ls\eps^{10}.
\end{align*}

To prove \eqref{higher}, set $m=3$ for $r=1$ and $m=2$ for $r\ge2$. In the latter case suppose $\lambda>\eps^2$. We recover the leading coefficient of the degree-$m$ Taylor polynomial of a component of the gradient by finite differences.

Write $H_a=h_1''(J_a)[V]$ and choose a unit eigenvector $e_a$ of $H_a$ for an eigenvalue $\mu_a$ of smallest modulus, with $e_a\cdot e\ge0$. If $r=1$, then $e_a=e$. Otherwise, by \eqref{sizes}, \eqref{force} and $u\ge D_0R\ge\eps$,
\[
 \|H_a-H_V\|\ls\eps^{20}/u,\qquad
 |\mu_a|\le |H_a e|\ls\eps^{10}+\eps^{20}/u<\lambda/2 .
\]
The space $D=V\cap e^\perp$ is invariant under $H_V$. Projecting $H_a e_a=\mu_a e_a$ onto $D$, we obtain
\[
 (\lambda-|\mu_a|)|\Pi_D e_a|\le\|H_V-H_a\|,\qquad
 |e_a-e|\le\sqrt2|\Pi_D e_a|\ls\eps^{20}/(u\lambda)\ls\eps^{17}.
\]

For $J$ on the subarc write $J-J_a=t e_a+w+w_0$, where $w\in D_a=V\cap e_a^\perp$ and $w_0\in V^\perp$. By \eqref{trans}, $|w_0|\le\eps^{10p_*}$. For $r=1$ we have $w=0$. For $r\ge2$ the second smallest singular value of $H_a$ is at least
\[
 \min_{\substack{v\in D\\ |v|=1}}|H_a v|
 \ge\lambda-\|H_a-H_V\|\ge\lambda/2,
\]
since $D$ intersects the span of the two smallest singular directions of $H_a$. Projecting Taylor's formula onto $D_a$ and using \eqref{flatgrad}, we obtain
\begin{align*}
 \tfrac12\lambda |w|
 &\le |H_a w|\le |\Pi_{D_a}(\nabla h_1(J)-\nabla h_1(J_a))|
                  +C(|w_0|+a^2/u)\\
 &\ls \eps^{4p_j+10}+\eps^{10p_*}+a^2/u,\qquad
 |w|\ls\eps^{-3}a^2 .
\end{align*}

Since $e_a^\tr H_a w=0$, the error from $w$ is bounded by
\[
 \int_0^1 |e_a^\tr(h_1''(J_a+t e_a+\xi w)-h_1''(J_a))w|\dif\xi
 \ls a|w|/u .
\]
Set
\[
 Q(t)=\sum_{l=1}^m \frac{t^l}{l!}D_{e_a}^{l+1}h_1(J_a).
\]
Taylor's formula and \eqref{sizes} yield
\begin{align*}
 |D_{e_a}h_1(J)-D_{e_a}h_1(J_a)-Q(t)|
 &\ls |w_0|+a|w|/u+a^{m+1}/u^m\\
 &\ls \eps^{-4}a^{m+1}.
\end{align*}
At $J_b$ we have $|t|\ge a-|w|-|w_0|\ge a/2$. Choose $\rho=\pm a/8$ with the sign of this $t$. By continuity all values $l\rho$, $0\le l\le m$, occur on the subarc. By \eqref{flatgrad} and the $m$th finite difference,
\begin{align*}
 \max_{0\le l\le m}|Q(l\rho)|
    &\ls\eps^{4p_j+10}+\eps^{-4}a^{m+1}\ls\eps^{-4}a^{m+1},\\
 |\rho|^m |D_{e_a}^{m+1}h_1(J_a)|
    &=\left|\sum_{l=0}^m(-1)^{m-l}\binom ml Q(l\rho)\right|
        \ls\eps^{-4}a^{m+1}.
\end{align*}
Returning to $J_0$ and $e$ by \eqref{sizes}, we conclude that
\[
 |D_e^{m+1}h_1(J_0)|\ls\eps^{-4}a+\eps^{20}u^{-m}
                           +\eps^{17}u^{1-m}\ls\eps^{10}. \qedhere
\]
\end{proof}

\subsection{Whole rays}\label{sec:raylower}

For Proposition~\ref{rays}, \eqref{raycut} controls the shift in every short direction. Put $a_k=|e_k\cdot y|/|y|$, $p=2d+2$ and $N=\lfloor N_\eps\rfloor$ in reduced coordinates. The map $\nu\mapsto T^\tr\nu/|T^\tr\nu|$ is a diffeomorphism between unit spheres with inverse $\xi\mapsto(T^\tr|_W)^{-1}\xi/|(T^\tr|_W)^{-1}\xi|$. Its surface Jacobian is bounded above and below, and $a_k\asymp|s_k|$ by \eqref{metric}.

We estimate both versions of the test at once. For directions use polar integration on $1\le|y|\le2$ and for $r_i r_k$ work on the bounded frequency boxes in \eqref{chart}. In either case it suffices to estimate $r_i r_k\le CD\eps |i|^{-p}$. For parallel $i,k$ this is a strip of width $O(\sqrt\eps |i|^{-p/2})$. Otherwise the two linear forms have Jacobian $\sigma_i(k)=|e_i\wedge e_k|$, so \eqref{productint} bounds the volume by $C\eps\LL |i|^{-p}/\sigma_i(k)$ since $\log |i|\ls\LL$.

For $|k|\le N$, $\sigma_i(k)\le t$, the unit cubes centred at $k$ lie in a cylinder of length $O(N)$ and radius $O(1+Nt)$. Nonparallel vectors satisfy $\sigma_i(k)\ge1/(N|i|)$. Separating $\sigma_i(k)<1/N$ and summing dyadically above $1/N$, we obtain for $d\ge3$
\begin{equation}\label{cylinders}
 \sum_{\substack{0<|k|\le N\\ k\nparallel i}}\sigma_i(k)^{-1}
 \ls N^2 |i|+\sum_{1/N\le t\le1}t^{-1}N(Nt)^{d-1}
 \ls (1+|i|)N^d .
\end{equation}
Thus \eqref{rayN} bounds both the surface measure and the excluded volume by
\[
 C\sqrt\eps\sum_{i\ne0}|i|^{-p/2}
 +C\eps\LL N^d\sum_{i\ne0}(1+|i|)|i|^{-p}\ls\sqrt\eps .
\]

For the dynamics, multiply \eqref{raycut} by $\rho^2\ge\rho_0^2$ on the annulus. In either version the retained points satisfy, by symmetry and \eqref{metric},
\begin{equation}\label{raybounds}
 r_i r_k\ge cD\eps |i|^{-p},\qquad r_k\ge c'D\eps
 \qquad(0<|i|,|k|\le N).
\end{equation}
For the second inequality take $|i|=1$ and use $r_i\ls1$. Since $L<N$, the choices $k=i$ and $k=l$ in \eqref{raybounds} imply
\[
 \tau^2\gtrsim D\eps\inf_{t\ge1} e^{st/2}t^{-p},
 \qquad
 u\tau\gtrsim D\eps\inf_{t\ge1} e^{st/4}t^{-p}.
\]
If a minimum is capped at one, use the second inequality of \eqref{raybounds} or $u=\tau=1$. Choose $D$ sufficiently large to apply Lemma~\ref{shifts} with $B_0=B_*$ from Lemma~\ref{escape}. By \eqref{shift}, for every $0<|k|\le N$,
\begin{align*}
 |e_k\cdot(y_*-y)|
 &\le C\eps\left(1+\sum_i e^{-c_1|i|}/r_i\right)\\
 &\le \frac{C' r_k}{D}
        \left(1+\sum_{i\ne0}e^{-c_1|i|}|i|^p\right)
 \le \tfrac12 r_k .
\end{align*}
A first displacement of size $\eps^{20}$ by time $\exp(c_*N)$ would produce a nonzero space $V$ in Lemma~\ref{escape}. For a generator $k$ of $V$ with $0<|k|\le N$, \eqref{raybounds} and \eqref{force} would imply
\[
 c'D\eps/2\le r_k/2\le |e_k\cdot y_*|\le|\Pi_Vy_*|\ls\eps^{20},
\]
a contradiction. The action estimate \eqref{trueR} below, applied with $R\le\sqrt\eps$, proves the stability assertion of Proposition~\ref{rays} in both time directions.

\section{Volume in the original variables}\label{sec:vol}

A displacement in Lemma~\ref{escape} constrains the transformed frequency $y_*$. Our exclusions must be made in $y$, before the perturbation is known. We use \eqref{shift} to estimate the width in each direction of a resonance space, then sum the resulting volumes over integer generators.

\subsection{The angular inequalities}

For a resonance space $V$ put $Z=V^\perp$ and $z=\Pi_Z y$. When $z$ is in the enlarged chart we write $C_V=A(z)[V]$, keeping $\zeta$ fixed. Let $B_V$ denote a closed ball in $V$. By \eqref{metric}, up to fixed factors the first test in \eqref{highdir} is equivalent to
\begin{equation}\label{angbody}
 \Pi_V y\in C\eps\left(B_V(0,1)+
    \sum_i \frac{e^{-c_1|i|}}{r_i(y)}[-1,1]\,\Pi_V A(y)e_i\right),
 \qquad c_1=s/2=\sigma .
\end{equation}
Indeed, the support function of the set on the right at $v\in V$ is
\[
 C\eps\left(|v|+\sum_i e^{-c_1|i|}
                 \frac{|v^\tr A(y)e_i|}{r_i(y)}\right).
\]
If $p=\Pi_V y$ lies outside the set, take a nearest point $w_0$ and $v=p-w_0$. For every $w$ in the set,
\[
 0\le\left.\frac{\dd}{\dd t}|v-t(w-w_0)|^2\right|_{t=0^+}
 =-2v\cdot(w-w_0),\qquad v\cdot p=v\cdot w_0+|v|^2>v\cdot w .
\]
This contradicts the support inequality at $v$.

By \eqref{shift} and \eqref{force}, an orbit as in Lemma~\ref{escape} satisfies \eqref{angbody} for the resulting $V$. For every point satisfying \eqref{angbody}, whether or not its orbit drifts, \eqref{good} implies
\begin{align}
 |y-z|&\ls \eps+\eps\sum_i e^{-s|i|/2}/r_i(y)
       \ls \eps+R\sum_i e^{-s|i|/4}\ls R,\nonumber\\
 |r_i(y)-r_i(z)|&\le |y-z|\le C r_i(y)/D_0 .\label{comp}
\end{align}
In particular $z$ is in the enlarged chart and $r_i(z)\asymp r_i(y)$ for every low mode.

\begin{lemma}\label{curv}
Assume \eqref{good} with $\gamma\ge\sqrt\eps$. For the resonance space of Lemma~\ref{escape}, with $r=\dim V$, we have
\begin{align}
 |e^\tr A(y)e|&\ls\sqrt\eps &&(r=1,\ V=\R e,\ |e|=1),\label{onegen}\\
 |\det C_V|&\ls\eps^{-3\eta}(\eps/u)^{2/3} &&(r\ge2).\label{det}
\end{align}
\end{lemma}

To see why \eqref{higher} enters the proof, write $E(J)=h_1(J)-h(x+J)-\eps P_0(x+J)$. By \eqref{average}, Cauchy's inequality and \eqref{comp},
\begin{align}
 \|h_1''(J_0)-A(z)\|
 &\ls |J_0|+|y-z|+\eps+u^{-2}\|E\|_\infty\nonumber\\
 &\ls R+\eps+R^2/u^2\ls\eps/u+\eps^2/u^4 .\label{sig}
\end{align}
For $u\asymp\sqrt\eps$ the last term can be of order one. Appendix~\ref{app:analytic} isolates the smallest divisor and uses \eqref{higher} to prove Lemma~\ref{curv}.

We transfer the determinant estimate to the initial action. Put $t=\eps/u$. For $r\ge2$, by \eqref{uru} and \eqref{comp},
\begin{align*}
 |\det A(y)[V]-\det C_V|&\ls |y-z|\ls R\le t,\\
 \eps^{-3\eta}t^{2/3}&\ls t^{3/5}
        \eps^{1/30-(3+1/15)\eta}=o(t^{3/5}),
\end{align*}
since $t\ls\eps^{1/2-\eta}$. Thus \eqref{onegen} and \eqref{det} imply the second test in \eqref{highdir}. For the volume estimate, every point excluded by \eqref{highdir} satisfies \eqref{onegen} at rank one and
\begin{equation}\label{detband}
                    |\det C_V|\ls (\eps/u)^{3/5}\qquad(r\ge2)
\end{equation}
at higher rank. To fix the constants, choose $\sigma$ as in Section~\ref{sec:orbit} and $C_0$ for $B_0=B_*$. The bounds in Lemmas~\ref{shifts}--\ref{curv} for an escaping orbit are uniform once $D_0$ is sufficiently large. Choose $D_2$ to include those bounds after \eqref{metric}, then increase $D_0$ to ensure \eqref{comp} throughout the bands, and finally choose $D_1$ as in Section~\ref{sec:low}.

For fixed $z$, every $y-z$ in \eqref{angbody} belongs to
\begin{equation}\label{zonotope}
 B_V(0,C\eps)+\sum_i[-a_i,a_i]\Pi_V A(z)e_i,\qquad
 a_i=C\eps e^{-c_1|i|}/r_i(z).
\end{equation}
In fact, writing $y-z=w+\sum_i c_i\Pi_V A(y)e_i$ as in \eqref{angbody}, we have
\begin{align*}
 |w|&\ls\eps,\qquad |c_i|\ls\eps e^{-c_1|i|}/r_i(z),\qquad \sum_i|c_i|\ls R,\\
 \left|\sum_i c_i\Pi_V(A(y)-A(z))e_i\right|
 &\ls |y-z|\sum_i|c_i|\ls R^2\le\eps .
\end{align*}
If $V'\subset V$ and $z'=\Pi_{(V')^\perp}y$, then
\[
 |z'-z|\ls R,\qquad r_i(z')\asymp r_i(z),\qquad
 \sum_i a_i\|A(z')-A(z)\|\ls R^2\ls\eps .
\]
Thus \eqref{zonotope} also holds for $V',z'$ with enlarged constants. We use the curvature tests only for the original $V$.

\subsection{Volumes of sections}

Enclose the ball in \eqref{zonotope} in the projection of $[-C\eps,C\eps]^d$ onto $V$. To estimate the resulting volume, we first compute the volume of a sum of segments.

Write $|\cdot|_j$ for $j$-dimensional volume. For convex $D\subset V$ and $0\ne b\in V$, integrate on lines parallel to $b$ and factor $b$ out of the exterior product to obtain
\begin{align*}
 |D+[-b,b]|_r&=|D|_r+2|b|\,|\Pi_{V\cap b^\perp}D|_{r-1},\\
 |b\wedge w_1\wedge\cdots\wedge w_{r-1}|
 &=|b|\,|\Pi_{b^\perp}w_1\wedge\cdots\wedge\Pi_{b^\perp}w_{r-1}|.
\end{align*}
Induction on the number of segments and on $r$ now proves
\[
 \left|\sum_i[-b_i,b_i]\right|_r
    =2^r\sum_{i_1<\cdots<i_r}|b_{i_1}\wedge\cdots\wedge b_{i_r}|.
\]
Consider a nonzero minor with $m$ columns from the sum in \eqref{zonotope} and $r-m$ from the cube. The inputs $i_1,\ldots,i_m$ of the first $m$ columns are independent. Complete them to an independent family $\mathbf i=(i_1,\ldots,i_r)$ using coordinate vectors. Since $r_i(z)\ls1$ for each added vector and $\|A(z)\|\ls1$, the minor is bounded by
\[
 C\eps^{r-m}\prod_{j=1}^m a_{i_j}
 \ls\eps^r e^{-c_1\sum_j|i_j|}\prod_{j=1}^r r_{i_j}(z)^{-1}.
\]
Each completion accounts for a bounded number of minors.

Let $\mathcal V_r$ denote the volume in $y$ of the union of the rank-$r$ bands in a chart at fixed $\zeta$, and $\mathcal V_{\ge r}$ the volume for ranks at least $r$. Integrating in $z$, we obtain
\begin{equation}\label{wedge}
 \mathcal V_r\ls\eps^r\sum_{\mathbf i} e^{-c_1\sum_j|i_j|}
       \sum_V\int_Z\frac{\dif z}{\prod_{j=1}^r r_{i_j}(z)} ,
\end{equation}
where $\mathbf i$ ranges over independent low modes and $V$ over the relevant $r$-planes. In this and subsequent integrals over $Z=V^\perp$ we integrate only over projections of the indicated bands in the bounded chart. By \eqref{comp}, \eqref{good} and \eqref{weighted},
\begin{equation}\label{prodcut}
 r_{i_j}(z)\gtrsim P_*,\qquad
 \prod_j r_{i_j}(z)\gtrsim P_*,\qquad
 r_i(z)r_j(z)\gtrsim b_{ij}\quad(i,j\text{ independent}).
\end{equation}

For $r=1$ write $V=\R k$ with $k$ primitive, $e=k/|k|$ and $\sigma_i=|\Pi_{e_i^\perp}e|$. No low mode is parallel to $k$, by \eqref{comp}. For the general estimates below $M\ls\eps^{-1/d}$, so that
\[
 \sigma_i=\frac{|k\wedge i|}{|k||i|}\ge\frac1{ML},\qquad
 |e^\tr A(y)e_i|\le |e^\tr A(y)e|+\|A(y)\|\sigma_i\ls\sigma_i
\]
by \eqref{onegen}. Among the coordinate axes some $\sigma_i$ is at least $\sqrt{1-1/d}$. With $c_2=c_1/2$, \eqref{angbody} therefore implies
\begin{align}
 |e\cdot y|&\ls\eps\left(1+\sum_i e^{-c_1|i|}\sigma_i/r_i(y)\right)
 \ls\eps\max_i e^{-c_2|i|}\sigma_i/r_i(y).\label{twostrips}
\end{align}
For each maximizing $i$, the Jacobian of the two linear coordinates $e\cdot y,e_i\cdot y$ is $\sigma_i$. Since $r_i(y)\ge\gamma e^{-s|i|/4}$, the volume per direction is bounded by
\begin{equation}\label{bandcost}
 C\sum_i\int_{\gamma e^{-s|i|/4}}^{C}
  \frac{\eps e^{-c_2|i|}\sigma_i}{t}\,\frac{\dif t}{\sigma_i}
 \ls\eps(1+\log(1/\gamma)).
\end{equation}

\subsection{A rank-independent bound}

The logarithm in \eqref{bandcost} matters when $q=d$. We remove it by separating frequencies according to the size of the Hessian on their orthogonal complement. This argument also allows a prescribed excluded volume.

\begin{lemma}\label{basic}
For $\sqrt\eps\le\gamma\le1$ put $M=\lfloor(\gamma/\eps)^{1/d}\rfloor$. On the set \eqref{good} the union of the bands \eqref{highdir} over all ranks has volume $O(\gamma)$, uniformly in $\gamma$.
\end{lemma}
\begin{proof}
Write $\Lambda=1+\log(1/\gamma)$. We use dyadic intervals, that is, intervals $[t,2t)$ with $t$ a power of two. Discard $|y|\le C\gamma^{1/d}$ at cost $O(\gamma)$. Since $|z-y|\ls R\ls\gamma$ in \eqref{comp}, the remaining $z$ have $|z|\gtrsim\gamma^{1/d}$.

For ranks at least two, project \eqref{zonotope} onto the span of two generators of length at most $M$. Write $V$ for this plane and $Z=V^\perp$. Fix independent low modes $i,j$ in \eqref{wedge} and group terms by $|z|\asymp p$, $r_i(z)\asymp t$, $r_j(z)\asymp w$. With $D=1+|i|+|j|$ we claim that
\begin{equation}\label{smearshell}
 \sum_{\dim V=2}\int_{\substack{z\in Z,\ |z|\asymp p\\
                 r_i(z)\le2t,\ r_j(z)\le2w}}\dif z
 \ls D^C M^{2d}p^{d-2}\bigl(tw/p^2+M^{-1}\bigr).
\end{equation}
To count the planes, let $K$ be the matrix of the two generators. For an orthonormal frame $U$ of $V$ choose $S$ with $KS=20MU$. Round the entries of $S$ to the nearest integers to obtain $S_0$. Then
\[
 \|KS_0-20MU\|\le\|K\|\|S_0-S\|\le2M,\qquad
 18M\le\smin(KS_0)\le\|KS_0\|\le22M .
\]
Use the Euclidean norm on matrix entries for the balls below. For any matrix in the ball of radius $1/4$ about $KS_0$, its column space $V'$ satisfies
\[
 \|\Pi_{(V')^\perp}U\|\le \tfrac1{18M}\|\Pi_{(V')^\perp}KS_0\|
 \le(72M)^{-1}.
\]
Indeed $KS_0=U R_1$ with $\|R_1^{-1}\|\le1/(18M)$. Orthonormalizing the projections of frames for $V,V^\perp$ onto $V',(V')^\perp$ yields a rotation $O$ with $OV=V'$ and $\|O-\Id\|\ls1/M$. Thus $r_i(Oz)\le2t+Cp/M$, and likewise for $j$.

Choose one integer centre $KS_0$ per plane. The balls are disjoint and rescaling by $1/M$ multiplies their volumes by $M^{-2d}$. In the rescaled bounded region Lebesgue measure is dominated by a constant times standard Gaussian measure. The distribution of the column space is rotation invariant. Write $\Gr(r,d)$ for the space of $r$-planes with this invariant probability. For $f\ge0$, polar integration on each $V^\perp$ and rotation invariance yield
\begin{align}
 \int_{\Gr(r,d)}\int_{V^\perp}f(z)\dif z\dif V
 &= C_{d,r}\int_0^\infty t^{d-r-1}
       \int_{\mathbb S^{d-1}}f(t\nu)\dif\nu\dif t\nonumber\\
 &= C_{d,r}\int_{\R^d} f(z)|z|^{-r}\dif z .\label{radial}
\end{align}
With $r=2$, scale $z=p\nu$ and use $|e_i\wedge e_j|\ge D^{-2}$. The fraction of the rescaled annulus satisfying the enlarged inequalities is at most
\[
 CD^2(t/p+1/M)(w/p+1/M)\ls D^2(tw/p^2+1/M)
\]
since $t,w\ls p$. This proves \eqref{smearshell}.

There are $O(\Lambda+|i|)$ choices of $t$ since $r_i(z)\gtrsim\gamma e^{-s|i|/4}$, and likewise for $w$. With $tw\gtrsim P_*$, $\eps M^d\le\gamma$ and $\sum_{p\gtrsim \gamma^{1/d}}p^{d-4}\ls\gamma^{-1/d}\Lambda$ on the bounded range, \eqref{wedge} yields
\begin{align*}
 \mathcal V_{\ge2}
 &\ls \eps^2M^{2d}\sum_{i,j} e^{-c_1(|i|+|j|)}
 D^C\sum_{p,t,w}\left(p^{d-4}+\frac{p^{d-2}}{M P_*}\right)\\
 &\ls\gamma^{2-1/d}\Lambda^3+\gamma\LL^C M^{-1}\eps^{-\eta}
 \ls\gamma ,
\end{align*}
as $M\gtrsim\eps^{-1/(2d)}$.

At rank one first remove, for each short $k$, the band $|y|\,|e\cdot y|\le C'\eps$ with $C'$ fixed large. Its volume is at most
\[
 C\eps\int_{y'\in e^\perp,\ |y'|\le C}|y'|^{-1}\dif y'\ls\eps ,
\]
so the total cost is $O(\eps M^d)$. Set $T_y=y^\perp$, $\delta=M^{-1/8}$. If $\|A(y)[T_y]\|\le\delta$, use $|e\cdot y|\ls R\le C r_i(y)/D_0$ and split both vectors along $T_y$ and its normal. Then
\begin{align*}
 |e^\tr A(y)e_i|&\ls\delta+(|e\cdot y|+r_i(y))/|y|
                 \ls\delta+r_i(y)/|y|,\\
 |e\cdot y|&\ls\eps\left(|y|^{-1}+\delta\max_i e^{-c_2|i|}/r_i(y)\right)
\end{align*}
by \eqref{angbody}. Outside the removed band the first term is at most $|e\cdot y|/2$ for large $C'$. The Jacobian for a maximizing $i$ costs $\sigma_i(k)^{-1}$. By \eqref{cylinders} with $N=M$, integration as in \eqref{bandcost} costs at most
\[
 C\eps\delta\Lambda\sum_i e^{-c_2|i|}(1+|i|)M^d
 \ls\eps M^d\delta\Lambda\ls\gamma .
\]

Suppose now $\|A(y)[T_y]\|>\delta$. For a maximizing $i$ in \eqref{twostrips}, the cases $|k|<M^{3/4}$ or $\sigma_i<M^{-1/4}$ cost at most
\[
 C\eps\Lambda(M^{3d/4}+M^{1+3(d-1)/4})\ls\gamma
\]
by the same cylinder count and the individual terms of \eqref{bandcost}. For every other $k$ replace it by a real vector $k'$ in the ball of radius $1/4$ about it. Set $e'=k'/|k'|$ and
\[
 y'=y+\frac{\Pi_{e_i^\perp}e'}{|\Pi_{e_i^\perp}e'|^2}((e-e')\cdot y).
\]
Then
\[
 e'\cdot y'=e\cdot y,\qquad e_i\cdot y'=e_i\cdot y,\qquad
 \|D_y y'-\Id\|\ls M^{-3/4}M^{1/4}=M^{-1/2}.
\]
The projections onto $T_y$ and $T_{y'}$ differ by $O(M^{-1/2})$. By \eqref{onegen} and \eqref{comp},
\begin{align*}
 \|A(y')[T_{y'}]\|&\ge\delta-O(M^{-1/2})\ge\delta/2,\\
 |(e')^\tr A(y')e'|&\ls\sqrt\eps+M^{-1/2}\ls M^{-1/2},\\
 |e'\cdot y'|/|y'|&\ls\sqrt\eps\,\gamma^{-1/d}\ls M^{-1/2}.
\end{align*}
Here $\sqrt\eps\,\gamma^{-1/d}\le\eps^{1/2-1/(2d)}\le M^{-1/2}$. For fixed $y'$ the unit vector $v'=\Pi_{T_{y'}}e'/|\Pi_{T_{y'}}e'|$ therefore satisfies $|(v')^\tr A(y')v'|\ls M^{-1/2}$. Integrate over $1\le|v|\le2$ in $T_{y'}$, first along a unit eigenvector with eigenvalue of modulus at least $\delta/2$. For $b_+=\max(b,0)$, the estimate
\[
 |\{t:|t^2-b|\le a\}|
 =2\big(\sqrt{(b+a)_+}-\sqrt{(b-a)_+}\big)\le2\sqrt{2a}
\]
shows that the tangential fraction is $O((M^{-1/2}/\delta)^{1/2})=O(M^{-3/16})$. On $r_i(y')\asymp t$ the normal width on the unit sphere is $O(\eps e^{-c_2|i|}/(t|y'|))$ by \eqref{twostrips}. Finally
\[
 \int_{\substack{r_i(y')\le2t\\ |y'|\le C}}|y'|^{-1}\dif y'
 \ls t\int_{e_i^\perp\cap B(0,C)}|z|^{-1}\dif z\ls t .
\]
Integration over the disjoint balls in $k'$, followed by the sum in $i,t$, yields
\[
 C M^d M^{-3/16}\eps\sum_i e^{-c_2|i|}(\Lambda+|i|)
 \ls\eps M^d M^{-3/16}\Lambda\ls\gamma . \qedhere
\]
\end{proof}

\subsection{The sharp cutoff}

Set $\gamma=\sqrt\eps$ and $M=\lfloor M_\eps\rfloor$. Lemma~\ref{basic} covers $k_0\le2$. For $k_0>2$, the gain at rank one comes from the constraint $|e^\tr A(y)e|\ls\sqrt\eps$. Appendix~\ref{app:single} proves the following estimate using the lattice count in Appendix~\ref{app:graph}.

\begin{lemma}\label{singlect}
Let $k_0>2$ and $M=\lfloor M_\eps\rfloor$. Among the points satisfying \eqref{good}, the volume of the rank-one set defined by \eqref{onegen} and \eqref{twostrips} is at most
\begin{equation}\label{singlevol}
 C\eps\LL
 \begin{cases}
 M^{d-1},& k_0=3,4,\\
 M^{d-2}(1+\log M)^{\ind_{\{5\le k_0\le6\}}},& k_0\ge5 .
 \end{cases}
\end{equation}
\end{lemma}

By \eqref{qranks} and \eqref{rootM}, both bounds imply $\mathcal V_1\ls\eps M^q\LL^b\le\sqrt\eps$.

In the rank-two estimate the Jacobian is the area of a projected parallelogram. We first bound the sum of inverse areas. Appendix~\ref{app:middle} also uses the bound with an area cutoff.

\begin{lemma}\label{areas}
Let $m\ge2$ and $H\ge1$. Then
\[
 \sum_{\substack{a,b\in\Z^m,\ |a|,|b|\le H\\ a\wedge b\ne0}}
 |a\wedge b|^{-1}
 \ls H^{2m-2}(1+\log H)^{\ind_{\{m=2\}}}.
\]
For $m=3$ and $1\le K\le H^2$ we have
\begin{equation}\label{invarea}
 \sum_{\substack{a,b\in\Z^3,\ |a|,|b|\le H\\0<|a\wedge b|\le K}}
          |a\wedge b|^{-1}
 \ls H^3\log(2H)+H^2 K .
\end{equation}
\end{lemma}
\begin{proof}
For $a\ne0$ write $a=g a_0$ with $a_0$ primitive and $g>0$. For $m=3$, extend $a_0$ to a lattice basis. Projecting the other columns onto $a^\perp$ shows that $\Pi_{a^\perp}\Z^3$ has covolume $1/|a_0|$. Its shortest nonzero length is at least $1/|a_0|$, since $|a_0\wedge b|\ge1$ off the line. If $s_1,s_2$ are the lengths of the basis vectors in Lemma~\ref{basis}, the number of nonzero projections of length at most $T$ is
\[
 \ls T/s_1+T/s_2+T^2/(s_1s_2)\ls |a_0|(T+T^2).
\]
Each has $O(H/|a_0|)$ preimages in the ball. Summing over dyadic areas $1\le B\le K$, with $T=2B/|a|$, implies
\[
 \sum_{0<|a|\le H}\sum_B\frac{CH}B
       \left(\frac{B}{|a|}+\frac{B^2}{|a|^2}\right)
 \ls H^3\log(2H)+H^2K .
\]
At $K=H^2$ this is $O(H^4)$. For $m>3$, fix $a$ first. There are $O(H)$ integer points within distance one of its line and $O(Ht^{m-1})$ at dyadic distances $t\ge1$, by the cylinder count. Using area at least one in the first group leads to
\[
 \sum_{\substack{|a|,|b|\le H\\a\wedge b\ne0}}\frac1{|a\wedge b|}
 \ls H^{m+1}+\sum_{0<|a|\le H}\sum_{1\le t\le 2H}
                       \frac{Ht^{m-1}}{t|a|}
 \ls H^{2m-2}.
\]
For $m=2$, each nonzero value $j'=\det(a_0,b)$ occurs along a line of step $|a_0|$. Thus
\[
 \sum_{\substack{|b|\le H\\a\wedge b\ne0}}
 \frac1{|a\wedge b|}\ls
 \frac{H}{g|a_0|}\sum_{1\le j'\le H|a_0|}\frac1{j'}
 \ls H\log(2H)/|a|.
\]
Summing in $a$ and using $\sum_{0<|a|\le H}|a|^{-1}\ls H$ in dimension two completes the proof.
\end{proof}

\begin{lemma}\label{pairbound}
For $d\ge4$ impose only the bounds from \eqref{good} transferred to $z$. Then the right-hand side of \eqref{wedge} at rank two is at most
\begin{equation}\label{pairs}
 C\eps^2 M^{2d}\LL^{2+\ind_{\{d=4\}}}
       +C\LL^C\eps^2 P_*^{-1/2}M^{d+2}.
\end{equation}
The second term bounds the part with dependent projections of the two low modes on $Z$.
\end{lemma}
\begin{proof}
Fix independent $i,j$, put $D=1+|i|+|j|$ and $\Delta_V=|\Pi_Z e_i\wedge\Pi_Z e_j|$. For $\Delta_V>0$, integration in the two linear forms costs at most $C\LL^2/\Delta_V$ by \eqref{prodcut}. Choose two coordinate rows on which $i,j$ have a nonzero minor. Form $w(k)\in\Z^{d-2}$ from the three-row minors of $i,j,k$ containing both rows. This map vanishes on $\spn(i,j)$ and is injective with the two selected coordinates of $k$ fixed. Hence, writing $m=d-2$,
\[
 |w(k)|\le H=CD^2M,\quad
 \#\{k:|k|\le M,\ w(k)=a\}\ls M^2\qquad(a\in\Z^m).
\]
Let $k_1,k_2$ be short generators of $V$ and $S=\spn(i,j)$. By the exterior product formula,
\begin{equation}\label{projectpair}
 \Delta_V=
 \frac{|i\wedge j|\,|\Pi_{S^\perp}k_1\wedge\Pi_{S^\perp}k_2|}
 {|i||j||k_1\wedge k_2|}
 \gtrsim\frac{|w(k_1)\wedge w(k_2)|}{D^6M^2}.
\end{equation}
The two sides vanish together, since $w$ has kernel $S$.

Each pair $w(k_1),w(k_2)$ has at most $CM^4$ preimages. By \eqref{projectpair} and Lemma~\ref{areas} with $m=d-2$, we obtain
\[
 \sum_{V:\Delta_V>0}\Delta_V^{-1}
 \ls D^6 M^6 H^{2m-2}(1+\log H)^{\ind_{\{m=2\}}}
 \ls D^C M^{2d}\LL^{\ind_{\{d=4\}}}.
\]
Summing the exponential weights proves the first term of \eqref{pairs}.

If $\Delta_V=0$, neither projection vanishes by \eqref{comp}. With $\tau_1=|\Pi_Z e_i|$, $\tau_2=|\Pi_Z e_j|$ and $t$ the coordinate on their common line,
\[
 \int_Z\frac{\dif z}{r_i r_j}
 \ls \int_{\tau_1\tau_2t^2\gtrsim P_*}
       \frac{\dif t}{\tau_1\tau_2 t^2}
 \ls(P_*\tau_1\tau_2)^{-1/2}.
\]
Complete $i,j$ by coordinate vectors to an invertible integer matrix and apply its adjugate. It sends the two lines to the first coordinate axes and distorts distances to subspaces by factors between $C^{-1}D^{-C}$ and $CD^C$. Put $H'=CD^C M$. Since $\Delta_V=0$ and both projections are nonzero, the last $m$ coordinates of the transformed generators have rank one. Write the generators as $(p_a,q_a,r_a w)$, $a=1,2$, with a common primitive $w\in\Z^m$, $|w|\asymp T$. Then
\[
 |p_a|,|q_a|\le H',\qquad |r_a|\ls H'/T,\qquad
 (X,Y,U)=(p_1,q_1,r_1)\times(p_2,q_2,r_2).
\]
In the orthonormal frame consisting of the first two axes and $w/|w|$, a normal is $(X,Y,U/|w|)$. Denote its norm by $\mathcal N$. Taking distances from the first two unit vectors to the plane yields
\begin{align*}
 0<|X|,|Y|&\ls(H')^2/T,\qquad |U|\ls(H')^2,\qquad \mathcal N\ls(H')^2/T,\\
 \tau_1&\gtrsim D^{-C}|X|/\mathcal N,\qquad
 \tau_2\gtrsim D^{-C}|Y|/\mathcal N,\qquad
 (\tau_1\tau_2)^{-1/2}\ls\frac{D^C(H')^2}{T\sqrt{|XY|}} .
\end{align*}
The data $w,X,Y,U$ determine the plane. Summing first in $X,Y$ using $\sum_{j\le X_0}j^{-1/2}\le2\sqrt{X_0}$, we obtain
\begin{align*}
 \sum_{V:\Delta_V=0}(\tau_1\tau_2)^{-1/2}
 &\ls D^C\sum_{T\le H'}T^m (H')^2\frac{(H')^2}{T}
                    \frac{(H')^2}{T}\\
 &\ls D^C(H')^{m+4}\log(2H')\ls D^C M^{d+2}\LL .
\end{align*}
The sum in $T$ is dyadic. Inserting the estimate in \eqref{wedge} proves the second term.
\end{proof}

For a space of rank at least two choose any two independent short generators and project onto their span. By \eqref{zonotope} and \eqref{comp}, the projected band satisfies the hypotheses of Lemma~\ref{pairbound} without a determinant test on the new plane. If $k_0>2$, $d\ge4$ and $q\ge2d/3$, it follows from \eqref{pairs} and \eqref{rootM} that
\begin{align}
 \frac{\mathcal V_{\ge2}}{\sqrt\eps}
 &\ls\eps^{3/2-d/q}\LL^{2+\ind_{\{d=4\}}-2db/q}
     +\LL^C\eps^{5/4-(d+2)/(2q)-\eta/2}\ls1 .\label{pairpowers}
\end{align}
Indeed $5/4-(d+2)/(2q)\ge1/2-3/(2d)\ge1/8$. Equality $q=2d/3$ in this range requires $d=6$, and then $2-2db/q\le-1$. By \eqref{qranks}, the cases left by this argument have $d=n\in\{3,5\}$, so $A(y)$ is nonsingular.

\begin{lemma}\label{middle}
If $d=n\in\{3,5\}$, $\gamma=\sqrt\eps$ and $M=\lfloor M_\eps\rfloor$, the total volume from ranks $2\le r<d$ is $O(\sqrt\eps)$.
\end{lemma}
The proof in Appendix~\ref{app:middle} uses the determinant bound \eqref{detband}. It keeps the dependence on the low modes in the error of replacing a discrete sum by an integral.

\begin{proof}[Proof of the lower bound in Theorem~\ref{volumeT}]
Exclude $y^\circ=0$ and the points of Definition~\ref{selection}. The set $E_\eps$ is Borel. Indeed, the tests involve finitely many modes and spaces, and off the low resonances the maximum of $|v\cdot\nu|-b_x(v)$ over the unit sphere of $V$ is continuous in $x$. By \eqref{chart} the set $y^\circ=0$ is null. Write $\mathcal V_r(\zeta)$ for the volume in each chart $\mathcal Q$. Integrating in $\zeta$ with bounded inverse Jacobian and using \eqref{lowvol}, we obtain
\[
 |E_\eps|\ls\sqrt\eps+\sum_{\mathcal Q}\int\bigl(\mathcal V_1(\zeta)+\mathcal V_{\ge2}(\zeta)\bigr)\dif\zeta\ls\sqrt\eps .
\]
For $q=d$ the last bound is Lemma~\ref{basic}. For $q<d$ we used \eqref{singlevol} at rank one and either \eqref{pairpowers} or Lemma~\ref{middle} at higher ranks.

On the complement, Lemmas~\ref{escape} and~\ref{curv} would force both tests in \eqref{highdir} at a first displacement of size $\eps^{20}$ in $J$ by time $\exp(c_*M)$. Hence no such displacement occurs. Returning to the original variables, with $x=I(0)$ and $f$ constant, we obtain
\begin{equation}\label{trueR}
 |I(t)-x|\le\|B_1\|\bigl(|J_0|+\eps^{20}+\|Y\|_\infty\bigr)
        \ls R+\eps^{20}\ls\sqrt\eps .
\end{equation}
This bound keeps $I(t)$ in a fixed compact neighbourhood of $K$ in $U$, ensuring continuation. Since $\eps^aM_\eps=\eps^{a-1/(2q)}\LL^{-b/q}$, \eqref{uniform} follows for the stated powers, including the endpoint when $b=0$.
\end{proof}

\begin{remark}\label{volumechange}
For $\sqrt\eps\le\gamma\le1$ take $\widehat M=\max\{M_\eps,(\gamma/\eps)^{1/d}\}$. In Definition~\ref{selection} set $M=\lfloor\widehat M\rfloor$ and replace $\sqrt\eps$ by $\gamma$ only in \eqref{lowdir}. Then
\[
 |E_\eps|\le C\gamma,\qquad
 |I(t)-x|\le C\eps/\gamma
 \quad (|t|\le\exp(c\widehat M)).
\]
Indeed, \eqref{lowvol} costs $O(\gamma)$. If $\widehat M=M_\eps$, the remaining bands are contained in those for $\gamma=\sqrt\eps$. Otherwise apply Lemma~\ref{basic}. The radius follows from \eqref{trueR} with $R\le\eps/\gamma$ and is sharp as $\gamma\to0$ on compact sets with interior by Section~\ref{sec:upper}. The same upper bound for $|\omega(I(t))-\omega(x)|$ follows from \eqref{freqbound}.
\end{remark}

\section{Sharpness}\label{sec:upper}

The order of quantifiers in Remark~\ref{precise} determines the construction. For the radius, we fix one perturbation and vary the initial action. To bound the time, we first find a set of actions larger than the allowed exceptional set, then choose a perturbation for each of its points. For Proposition~\ref{rays} the selection must also be constant along each frequency ray.

\subsection{The radius}

Let $K$ have nonempty interior. Choose a product box in $(y,\zeta)$ from \eqref{chart} whose inverse image is in $K$. Take a rational $y_0$ in the frequency box and $0\ne j\in\Z^d$ with $j\cdot y_0=0$. Put $k=B_1j$. Since $k\cdot\omega(x)=j\cdot y$, writing $y=y_0+t j/|j|+z$ with $z\perp j$ yields, for some $r>0$ and $0<w<r|j|$,
\[
 |\{x\in K:|k\cdot\omega(x)|\le w\}|
 \ge c\int_{|z|\le r}\int_{-w/|j|}^{w/|j|}\dif t\dif z=:b_*w .
\]
Here $c$ includes the measure of a fixed auxiliary box and a lower Jacobian bound. Take $P=-c_1\sin(k\cdot\theta)/|k|$ with $0<c_1\le|k|e^{-s|k|_1}$. Fix $B>0$, choose $D>B/b_*$ and put $w=D\gamma$. The band has measure greater than $B\gamma$ when $\gamma\ge\sqrt\eps$ is sufficiently small.

Start at zero angle. Put $\phi=k\cdot\theta$ and let $C_0$ bound $\|h''\|$ near $K$. Hamilton's equations yield
\[
 \dot I=c_1\eps(k/|k|)\cos\phi,\qquad
 \dot\phi=k\cdot\omega(I),\qquad
 |\ddot\phi|=|k^\tr h''(I)\dot I|\le |k|C_0c_1\eps .
\]
For $0\le t\le\tau_0/\gamma$, the bound $|I(t)-x|\le c_1\tau_0\sqrt\eps$ ensures continuation. Since $\eps\le\gamma^2$,
\begin{align*}
 |\phi(t)|&\le D\gamma t+|k|C_0 c_1\eps t^2/2
       \le D\tau_0+|k|C_0 c_1\tau_0^2/2\le\pi/3,\\
 |I(\tau_0/\gamma)-x|
   &=c_1\eps\int_0^{\tau_0/\gamma}\cos\phi(t)\dif t
     \ge c_1\tau_0\eps/(2\gamma)
\end{align*}
for fixed $\tau_0>0$ small enough. Since the band has volume greater than $B\gamma$, an exclusion of volume at most $B\gamma$ leaves such an initial action. This proves sharpness for the actions alone, including at $\gamma=\sqrt\eps$. The lower comparison in \eqref{freqbound} applies to every small displacement in $W$ and transfers the same lower bound to the full frequency.

\subsection{Drift along a line}

For both time estimates use the coordinates of \eqref{chart}. The map $B$ sends $(k,0)$ to $B_1 k\in\Gamma$, preserves volume and changes lengths by fixed factors. In these coordinates $s$ denotes a fixed width large enough to contain the image of the original strip, since $|\Im(B^\tr\theta)|_\infty\ls_B|\Im\theta|_\infty$. Fix a compact box $K$ inside a larger open box with a bounded complex neighbourhood.

A low Fourier mode will shift an initial action onto a resonant line. It also changes the phase of the much smaller mode responsible for the drift. The next lemma estimates the phase along the whole segment. Here we differentiate only in the active variables.

\begin{lemma}\label{follow}
Let $\rho$ be real analytic on the box, holomorphic and bounded on its complex neighbourhood, and affine along an active coordinate vector $l$. Write $u=D_l\rho$. For $0\ne k\in\Z^d$, $|k|\asymp M$, put $e=k/|k|$. Suppose $D_e u\ge c_2>0$ throughout the box, and that $D_e\rho(J)=0$ implies $\rho(J+ve)=\rho(J)$ while the segment stays in the box. Let $I^0\in K$ satisfy
\[
 u_0=u(I^0)>0,\qquad |D_e\rho(I^0)|\le c_1\eps/u_0,\qquad
 M\ge\eps^{-c_3},\qquad \eps M/u_0^4=o(1)
\]
for some fixed $c_3>0$. For each $\sigma>0$, if $c_1$ is small enough, there are a Hamiltonian $\HH$ depending only on the active angles and the actions, and an angle $\theta^0$, such that
\[
 \|\HH-\rho\|_\infty\le\sigma\eps,\qquad
 |I(t)-I^0|\ge c\quad\text{for some }0<t\le\exp(CM)
\]
along the orbit from $(\theta^0,I^0)$. The constants are uniform for fixed boxes, analytic bounds, $\sigma,c_2,c_3$ and comparison constants in $|k|\asymp M$.
\end{lemma}
\begin{proof}
Let $a=-u_0 D_e\rho(I^0)/(\eps D_e u(I^0))$ and $J^0=I^0+\eps a l/u_0$. Since $D_lu=0$ and $D_lD_e\rho=D_e u$,
\[
 u(J^0)=u_0,\qquad D_e\rho(J^0)=D_e\rho(I^0)+(\eps a/u_0)D_e u(I^0)=0 .
\]
Choose $l\cdot\theta^0=\pi/2$, set $\delta=\eps e^{-C_0M}$ and consider
\begin{equation}\label{two}
 \HH=\rho+\eps a\sin(l\cdot\theta)-\delta\sin(k\cdot(\theta-\theta^0)).
\end{equation}
The low and high modes in \eqref{two} satisfy
\[
 \eps^{-1}\|\HH-\rho\|_\infty
 \le |a|e^s+e^{-C_0M+s|k|_1}
 \le (c_1/c_2)e^s+e^{-(C_0-C s)M}\le\sigma
\]
for small $c_1$ and large $C_0$. On $u>0$ use the generating function $J\cdot\theta+\eps a\cos(l\cdot\theta)/u(J)$. The associated change of variables satisfies
\[
 I=J-\eps a l\sin(l\cdot\theta)/u(J),\quad
 \psi=\theta+\eps a\nabla(1/u)(J)\cos(l\cdot\theta),\quad
 \phi=l\cdot\psi=l\cdot\theta .
\]
Since $l\cdot\nabla u=0$, one recovers $\theta$ by subtracting the correction with $\phi=l\cdot\psi$. The unperturbed part is affine in the $l$ direction, so
\[
 \rho(I)+\eps a\sin\phi
   =\rho(J)-(\eps a/u(J))\sin\phi\,D_l\rho(J)+\eps a\sin\phi=\rho(J).
\]
The only angles left are $k\cdot\psi$ and $\phi$, so $\dot J\in\spn(e,l)$. As $D_eu>0=D_lu$, these vectors are independent. Write $J=J^0+ve+wl$, $u(v)=u(J^0+ve)$ and
\[
 \zeta=k\cdot(\psi-\theta^0),\quad g(v)=\eps a|k|(1/u(v))',
 \quad \xi=\zeta-g(v)\cos\phi .
\]
Then $k\cdot(\theta-\theta^0)=\xi$, $\rho(J)=\rho(J^0+ve)+wu(v)=\rho(J^0)+wu(v)$, and $\zeta(0)=\xi(0)=0$ since $\cos\phi(0)=0$. The new Hamiltonian $\widetilde H=\rho(J^0)+wu(v)-\delta\sin\xi$ satisfies
\[
 \dot J=\delta\cos\xi\,\bigl(k+g(v)\sin\phi\,l\bigr),\qquad
 \dot\zeta=|k|\partial_v\widetilde H .
\]
In the basis $(e,l)$, Hamilton's equations and energy conservation imply
\begin{align}
 wu&=\delta\sin\xi,\qquad \dot v=\delta|k|\cos\xi,\nonumber\\
 \dot\zeta&=|k|(wu'+\delta\cos\xi\,g'\cos\phi),\qquad
 \frac{\dd\zeta}{\dd v}=\frac{u'}u\tan\xi+g'\cos\phi .\label{phase}
\end{align}
While $|\xi|\le1/4$, $\dot v\ge\delta|k|/2$. Since $c_2\le u'\le C$ and $|u''|\le C$,
\[
 |g|=\eps |a||k|u'/u^2\ls\eps M/u^2,\qquad
 |g'|=\eps |a||k|\left|\frac{2(u')^2}{u^3}-\frac{u''}{u^2}\right|\ls\eps M/u^3.
\]
Substituting $|\tan\xi|\le2(|\zeta|+|g|)$ in \eqref{phase}, we obtain almost everywhere
\begin{align*}
 \frac{\dd}{\dd v}\frac{|\zeta|}{u^2}
 &\le \frac{2u'}{u^3}(|\zeta|+|g|)+\frac{|g'|}{u^2}
              -\frac{2u'}{u^3}|\zeta|\ls\eps M/u^5,\\
 \frac{|\zeta(v)|}{u(v)^2}
 &\ls\eps M\int_0^v u(t)^{-5}\dif t
 \le\frac{\eps M}{4c_2}\left(u_0^{-4}-u(v)^{-4}\right)=o(1).
\end{align*}
Choose $v_*>0$ smaller than a quarter of the distance from $K$ to the boundary. For $0\le v\le v_*$, the bounds
\[
 |\xi|\le|\zeta|+|g|=o(1),\qquad
 |w|+|I-J|+|J^0-I^0|\le(\delta+2\eps |a|)/u_0=o(1)
\]
exclude a first exit through $|\xi|=1/4$ or the boundary. At the first time $t_*$ with $v=v_*$,
\begin{align*}
 |I(t_*)-I^0|&\ge v_*-|w|-2\eps |a|/u_0
 \ge v_*-(\delta+2\eps |a|)/u_0\ge v_*/2,\\
 t_*&\le\frac{2v_*}{\delta|k|}\le e^{CM},
\end{align*}
since $\log(1/\eps)=o(M)$.
\end{proof}

We next choose enough distinct integer directions to make the total overlap of the corresponding bands negligible.

\begin{lemma}\label{boxrays}
Let $\mathcal Q$ be a bounded open box in $\R^d$, $d\ge3$, with one coordinate bounded away from zero. For all large $M$ there is a set $\mathcal K_M\subset M\mathcal Q\cap\Z^d$ on distinct rays such that
\begin{equation}\label{raysum}
 \#\mathcal K_M\asymp M^d,\qquad
 \sup_{k\in\mathcal K_M}\sum_{\substack{k'\in\mathcal K_M\\k'\ne k}}
       |\sin\angle(k,k')|^{-1}\ls M^d .
\end{equation}
\end{lemma}
\begin{proof}
Use the first coordinate as denominator after permuting coordinates. There are $\asymp M^d$ lattice points. The number with common divisor greater than $J$ is bounded by
\[
 \sum_{J<g\le CM}\#\bigl((M/g)\mathcal Q\cap\Z^d\bigr)
      \ls M^d\sum_{g>J}g^{-d}.
\]
Fix $J$ large. At least $c M^d$ points remain and each ray contains at most $J$ of them. Keep one per ray. On this box the sine is comparable to the distance between the ratio vectors $(k_2,\ldots,k_d)/k_1$, which is at least $c/M^2$ for distinct rays. For each first coordinate there are $O((1+Mt)^{d-1})$ points within ratio distance $t$. Summing below $1/M$ and then over dyadic $t\ge1/M$ implies
\[
 \sum_{k'\ne k}|\sin\angle(k,k')|^{-1}
 \ls M^3+M^d\sum_{1/M\le t\le C}t^{d-2}\ls M^d . \qedhere
\]
\end{proof}

\subsection{The uniform time bound}

For $k_0=2d-n$, the number of pairs of active coordinates in the example is $p$ below. We use $j$ more pairs, each containing a conserved action. Set
\[
 p=\max(0,\lfloor(k_0-1)/2\rfloor),\qquad
 f=\begin{cases}k_0-2p,&p>0,\\2,&p=0,\end{cases}
 \qquad j=d-2p-f .
\]
Then $f\in\{1,2\}$ and $0\le j\le n-d$. Use active coordinates $x,u,v,w$ with $u,v\in\R^p$, $w\in\R^j$ and an additional coordinate $T$ when $f=2$. When $f=1$ put $T=1$. Let $z\in\R^j$ consist of conserved actions. Define
\begin{equation}\label{paired}
 \rho=\frac{x+u\cdot v+w\cdot z}{T},\qquad
 h=\frac{\rho^{3-f}}{3-f}.
\end{equation}
Any unused coordinates are conserved. At the point $x=2-f$, $T=1$, $u=v=w=z=0$ the active frequency is the first coordinate vector. Indeed, writing $X$ for the active actions, we have
\[
  \nabla_X h=\frac{\rho^{2-f}}{T}(1,v,u,z,-\rho),\qquad
  h''=\rho^{2-f}\rho''+(2-f)\nabla\rho\,\nabla\rho^\tr ,
\]
where the last frequency component is omitted for $f=1$. In the order $x$ (or $x,T$), $(u,v)$, $(w,z)$, the Hessian there is block diagonal, with blocks
\[
 C_f,\quad
 \begin{pmatrix}0&\Id_p\\\Id_p&0\end{pmatrix},\quad
 \begin{pmatrix}0&\Id_j\\\Id_j&0\end{pmatrix},\qquad
 C_1=(1),\quad C_2=\begin{pmatrix}0&-1\\-1&0\end{pmatrix}.
\]
Omit empty blocks and append a zero block for unused coordinates. Thus \eqref{inj} holds near the centre. Write $Z_0$ for the unused coordinates and $y=\nabla_X h$. The displayed blocks imply
\[
 \left|\det\frac{\partial(y,w,Z_0)}{\partial(X,z,Z_0)}\right|=1
\]
at the centre. The volume distortion is therefore bounded on a smaller box.

Suppose first $p\ge1$. Take $l$ along $v_1$, so $U=D_l\rho=u_1/T$. Consider vectors
\begin{equation}\label{family}
 k=(k_x,a,b',k_w,k_T),\qquad
 a\cdot b'=0,\qquad M\le A:=a_1<2M,\qquad
 |k_x|,|k_T|\le c_4 M ,
\end{equation}
where $k_T$ is omitted if $f=1$ and all other components are $O(M)$. Along $e=k/|k|$ the numerator of $\rho$ has second derivative $2a\cdot b'/|k|^2=0$ and the denominator is affine. In particular
\[
 \rho(I+te)-\rho(I)=\frac{tT D_e\rho(I)}{T+t k_T/|k|},\qquad
 D_eU=\frac{a_1-k_T U}{|k|T}\gtrsim1 .
\]
Here and below $k_T=0$ when $T$ is constant. These are the line and transversality hypotheses of Lemma~\ref{follow}.

\begin{lemma}\label{many}
For $p\ge1$ one can choose $D_M\asymp M^q(1+\log M)^{b-1}$ vectors in \eqref{family} whose directions remain distinct after deleting the $v_1$ component. The projected vectors $\bar k$ satisfy
\[
          \sum_{k'\ne k}|\sin\angle(\bar k,\bar k')|^{-1}
                     \ls D_M\log(2M).
\]
\end{lemma}
\begin{proof}
Write $\varphi$ for Euler's totient function. Among the pairs $H\le r<2H$, $1\le b\le H$ with $H$ an integer, the number with a common factor greater than one is at most
\[
 \sum_{2\le j\le H}(H/j+1)H/j
 \le H^2\sum_{j\ge2}j^{-2}+O(H\log(2H)).
\]
Since $\sum_{j\ge2}j^{-2}<1$, this proves $\sum_{H\le r<2H}\varphi(r)\asymp H^2$.

Write $a=(A,a')$ and $b'=(b_1,b'')$. For each $A$ choose $a',b''$ modulo $A$ in $[0,A)$, with $a'\cdot b''=0\bmod A$, and put $b_1=-a'\cdot b''/A$. The image of the dot product with $a'$ in $\Z/A\Z$ has size $A/\gcd(A,a')$. Since $\sum_{j'\mid g}\varphi(j')=g$ by counting residues of each order,
\begin{align*}
 \#\{a',b'':a'\cdot b''=0\bmod A\}
 &= A^{p-2}\sum_{a'}\gcd(A,a')\\
 &= A^{p-2}\sum_{j'\mid A}\varphi(j')(A/j')^{p-1}
 = A^{2p-3}\sum_{j'\mid A}\varphi(j')(j')^{1-p}.
\end{align*}
For $p=1$ the empty pair contributes one. Choose the other $f+j$ coordinates in boxes of side comparable to $M$ as in \eqref{family}. Let $N_M$ be the number of vectors before removing repetitions of a direction. We obtain
\begin{align*}
 N_M&\asymp M^{2p+f+j-3}\sum_{j'<2M}
    \frac{\varphi(j')}{(j')^{p-1}}\,\#\{A\in[M,2M)\cap\Z:j'\mid A\},\\
 M^{2p+f+j-2}\sum_{j'\le M/2}\frac{\varphi(j')}{(j')^p}
    &\ls N_M\ls M^{2p+f+j-2}\sum_{j'<2M}\frac{\varphi(j')}{(j')^p}.
\end{align*}
In fact the multiplicity is at most $1+M/j'$ and at least $M/(2j')$ for $j'\le M/2$. The sum of $\varphi(j')/(j')^p$ on a dyadic block of size $H$ is comparable to $H^{2-p}$. Hence, by \eqref{qranks},
\[
 N_M\asymp M^{f+j+\max(p,2p-2)}(1+\log M)^{\ind_{\{p=2\}}}
      =M^q(1+\log M)^{b-1}.
\]
If $g$ divides all components, the scaled vectors still satisfy $(a'/g)\cdot(b''/g)=-(A/g)(b_1/g)$. Hence the number with a common divisor greater than $J$ is at most
\[
 C\sum_{J<g\le2M}(M/g)^q(1+\log(2M/g))^{b-1}
 \ls M^q(1+\log M)^{b-1}\sum_{g>J}g^{-q}.
\]
Since $q\ge2$, fix $J$ large enough to remove less than half. Each remaining ray has at most $J$ representatives. The formula $b_1/A=-(a'/A)\cdot(b''/A)$ recovers the omitted ratio, so deletion preserves distinct directions.

Normalize $\bar k$ by $A$. By the exterior product formula, sine distance is comparable to Euclidean distance in this bounded chart of ratios. Distinct ratios are separated by $1/(4M^2)$. Let $N(t)$ count the other ratios within $t$ of a fixed one. For $t\ge1/M$ we have $N(t)\ls D_M t$, as only $O(Mt)$ of the $\asymp M$ choices for $k_x$ remain. For $t<1/M$ there are $O(M)$ choices by fixing the denominator first. Packing in $d-2$ coordinates supplies the other bound in
\[
 N(t)\ls\min\{M,(M^2t)^{d-2}\}
 \ls M^{\min(3,d-1)}t\le M^q t
 \qquad(1/(4M^2)\le t<1/M).
\]
For $d=3$ use the second bound, and for $d\ge4$ use the first. Summing $N(2t)/t$ over dyadic layers proves the assertion.
\end{proof}

We now prove \eqref{timedrift}. Fix $B>0$ and take $M=\lceil C_B' M_\eps\rceil$ for a large constant $C_B'$. For $p\ge1$ use a fixed small frequency box about the unit vector on the $x$-axis and take $t=y_{v_1}\in[\eps^\lambda,c_5]$, with $0<\lambda<1/8$. Write $\widehat y$ for the remaining active frequencies. For $e=k/|k|$ in Lemma~\ref{many}, consider $S_k(t)=\{\widehat y:|e\cdot y|\le c_6\eps/t\}$. Since $e_{u_1}\gtrsim1$ and $|e_x|\ls c_4$, the interval for $y_{u_1}$ has length $2c_6\eps/(t e_{u_1})$ and lies inside the box for small $c_4,c_5$ and small ranges of the other coordinates. The two linear forms on the slice have Jacobian $|\bar k\wedge\bar k'|/(|k||k'|)$. Since $|\bar k|\asymp|k|$,
\begin{align*}
 |S_k(t)|&\asymp\eps/t,\qquad
 |S_k(t)\cap S_{k'}(t)|\ls\frac{(\eps/t)^2}{|\sin\angle(\bar k,\bar k')|},\\
 \frac{\sum_{k\ne k'}|S_k(t)\cap S_{k'}(t)|}{\sum_k |S_k(t)|}
 &\ls \frac{\eps}{t}\max_k\sum_{k'\ne k}\frac1{|\sin\angle(\bar k,\bar k')|}.
\end{align*}
By Lemma~\ref{many} and \eqref{rootM}, the last bound is $O(D_M\log(2M)\eps^{1-\lambda})=O_{C_B'}(\eps^{1/2-\lambda})=o(1)$. By inclusion--exclusion and the inverse Jacobian bound, the corresponding set of initial actions has volume at least
\[
 c\int_{\eps^\lambda}^{c_5}D_M\eps\,\frac{\dif t}{t}
 \gtrsim\eps M^q\LL^b>B\sqrt\eps
\]
by \eqref{rootM}, for $C_B'$ large. On this set use $y=\rho^{2-f}\nabla_{\!X}\rho$ in the active variables. Since $\rho^{2-f}\asymp1$ on the box,
\[
 U\asymp t,\qquad |D_e\rho|\ls c_6\eps/U,\qquad
 \eps M/U^4\ls_{C_B'}\eps^{3/4-4\lambda}=o(1).
\]
As $M\ge\eps^{-1/(4q)}$ for small $\eps$, all hypotheses of Lemma~\ref{follow} hold when $c_6$ is small enough. Choose $\sigma>0$ small in that lemma and put $H=\HH^{3-f}/(3-f)$. For a Hamiltonian $G$ write $X_G$ for its vector field. Then
\[
 \|H-h\|_\infty\le(\|\rho\|_\infty+2)\sigma\eps\le\eps,\qquad
 X_H=\HH^{2-f}X_\HH .
\]
The multiplier $\HH^{2-f}$ equals one for $f=2$. For $f=1$ it is constant along the trajectory and comparable to one since $\rho$ is close to one. Products preserve the Fourier support condition by $\Gamma+\Gamma=\Gamma$. Thus $P=(H-h)/\eps$ is admissible, and \eqref{timedrift} follows for $p\ge1$.

If $p=0$, then $q=d$, $b=0$ and $h=(x+w\cdot z)/T$. Take $M\le k_T<2M, |k_x|\le c_4 M, |k_w|_\infty\le M$. Apply Lemma~\ref{boxrays} to the interior of this box after scaling by $1/M$. We obtain $\asymp M^d$ directions satisfying \eqref{raysum}.
For $S_k=\{y:|e\cdot y|\le c_6\eps\}$ in the frequency box, solve for $y_T$ using $e_T\gtrsim1$. By \eqref{raysum},
\[
 \sum_k |S_k|\gtrsim M^d\eps,\qquad
 \sum_{k\ne k'}|S_k\cap S_{k'}|
 \ls \eps^2\sum_k\sum_{k'\ne k}|\sin\angle(k,k')|^{-1}
 \ls (M^d\eps)^2 .
\]
With $M=\lceil C_B'\eps^{-1/(2d)}\rceil$, inclusion--exclusion and the Jacobian bound yield a set of actions of measure greater than $B\sqrt\eps$ for $C_B'$ large. At such a point $I^0$ write $T_0$ for its $T$ coordinate and put
\[
 a=\frac{T_0^2 k\cdot y}{\eps k_T},\qquad
 H=h+\eps a/T-\eps e^{-C_0M}\sin(k\cdot\theta).
\]
Since $|a|\ls c_6$, the norm constraint holds for small $c_6$ and large $C_0$. The quotient $\widetilde h=(x+w\cdot z+\eps a)/T$ has
\[
 D_e\widetilde h(I^0)=e\cdot y-\eps a e_T/T_0^2=0,\qquad
 \widetilde h(I^0+ve)=\widetilde h(I^0).
\]
With zero initial angle, $k\cdot\theta(t)=0$ and $I(t)=I^0+\eps e^{-C_0M}tk$ until a fixed displacement. Its hitting time is $O(e^{C_0M}/(\eps M))\le\exp(CM)$.

In both cases
\[
 M_\eps\eps^a=\eps^{a-1/(2q)}\LL^{-b/q}\longrightarrow0
 \quad\text{if }a>1/(2q),\ \text{or if }a=1/(2q)\text{ and }b>0 .
\]
Thus \eqref{timedrift} rules out all powers outside Theorem~\ref{volumeT}. For $d=n$ the Hessian in \eqref{paired} is nonsingular and indefinite. The sharpness in Corollary~\ref{full} therefore already holds within that subclass.

\subsection{The time bound for rays}

For the upper bound in Proposition~\ref{rays} we use the same frequency direction at different energies. We choose a level $E_k$ for each integer vector $k$ so that every point of that level resonant with $k$ lies on a line parallel to $k$ in the level set.

Use active variables $X=(X_1,X_2,z)$, $z\in\R^{d-2}$, and set
\begin{equation}\label{raymodel}
 D(X)=1+X_1^2/2,\qquad h(X)=\frac{X_1X_2+z\cdot z/2}{D(X)} .
\end{equation}
The remaining actions are passive. At $X^*=(0,\ldots,0,1)$,
\[
 h(X^*)=\tfrac12,\quad y=\nabla h(X^*)=(0,\ldots,0,1),\quad
 h''(X^*)=\begin{pmatrix}-1/2&1\\1&0\end{pmatrix}\oplus\Id_{d-2}.
\]
Near $X^*$ take $E=h(X)$ and $p=(y_1,\dots,y_{d-1})/y_d$ as coordinates. Indeed at $X^*$ the rows of $D_X(p,E)$ are the first $d-1$ rows of $h''(X^*)$ followed by the last coordinate row. The determinant is $-1$. On a small product $J\times\mathcal P$ about $(1/2,0)$ the inverse $X(E,p)$ therefore satisfies
\begin{equation}\label{raychart}
 \dif X\asymp\dif E\,\dif p,\qquad y_d\asymp1,\qquad
 \frac{y}{|y|}=\nu(p):=\frac{(p,1)}{|(p,1)|},\qquad
 \dif S(\nu(p))\asymp\dif p .
\end{equation}
Here $\dif S$ denotes surface measure. Choose a compact box containing the inverse image, with $\det h_{XX}\ne0$ and $y_d$ bounded below, and a fixed box of passive actions. Use a complex neighbourhood on which $D^{-1}$ is bounded. Formula \eqref{metric} identifies the original active direction with the same function of $p$ at every energy, up to a fixed change of coordinates on the sphere.

For $k=(k_1,k_2,k_z)$ with $k_1\ne0$ put
\[
 E_k=\frac{2k_2}{k_1}+\frac{|k_z|^2}{k_1^2},\qquad
 F_k=D(h-E_k),\qquad e=k/|k|.
\]
Take $\mathcal Q$ in Lemma~\ref{boxrays} sufficiently small about $(1,1/4,0,\dots,0)$. For $k\in\mathcal K_M$, $E_k\in J$ and $k_1\asymp M$. Let $l$ be the second coordinate vector. Direct differentiation yields
\begin{align}
 D_l F_k&=X_1=:u,\qquad D_l^2 F_k=0,\qquad D_e u=k_1/|k|\gtrsim1,\nonumber\\
 D_e^2 F_k&=\frac{2k_1k_2+|k_z|^2-E_k k_1^2}{|k|^2}=0 .
 \label{rulings}
\end{align}
At $X^0=X(E_k,p)$ we have $F_k(X^0)=0$, $\nabla F_k(X^0)=D(X^0)y$ and $u_0=X_1^0=D(X^0)y_d p_2$.

Fix $B>0$ and take $0<\lambda<1/8$. Choose $\sigma$ with $2\sigma\|D^{-1}\|_\infty\le1$. All bounds for $F_k$ in Lemma~\ref{follow} are uniform for $E_k\in J$. We take $c'>0$ sufficiently small for that lemma, then put $M=\lceil A_B N_\eps\rceil$ for a large fixed $A_B$. For dyadic $t$ with $\eps^\lambda\le t\le t_0$, consider the sets
\[
 \mathcal P_k(t)=
 \{p\in\mathcal P:t\le p_2<2t,\quad |e\cdot\nu(p)|\le c'\eps/t\}.
\]
For small fixed $t_0$ and small $\mathcal Q$, the root $p_1=-\frac{k_d+\sum_{j=2}^{d-1}k_jp_j}{k_1}$ lies in the middle half of the first interval when the other coordinates range in a smaller fixed box and $p_2\in[t,2t)$. Writing $p_1^*$ for the root, we have
\[
 |e\cdot\nu(p)|=\frac{k_1|p_1-p_1^*|}{|k|\,|(p,1)|}\asymp |p_1-p_1^*|,
 \qquad |\mathcal P_k(t)|\asymp\int_t^{2t}\frac{\eps}{t}\dif p_2=\eps .
\]
For two distinct directions enlarge to the shell $1\le |y|\le2$ as in Section~\ref{sec:raylower}. By the Jacobian of the two linear forms and \eqref{raysum},
\begin{align*}
 |\mathcal P_k(t)\cap\mathcal P_{k'}(t)|
   &\ls(\eps/t)^2|\sin\angle(k,k')|^{-1},\\
 \frac{\sum_{k\ne k'}|\mathcal P_k(t)\cap\mathcal P_{k'}(t)|}
      {\sum_k|\mathcal P_k(t)|}
   &\ls\eps M^d/t^2\ls_{A_B}\eps^{1/2-2\lambda}=o(1).
\end{align*}
The $p_2$ intervals are disjoint and their number is comparable to $\LL$. By inclusion--exclusion and \eqref{rayN},
\[
 \left|\bigcup_{k,t}\mathcal P_k(t)\right|
       \gtrsim\eps M^d\LL\ge A_B^d\sqrt\eps .
\]
An exclusion $\mathcal E$ by direction covering this union removes the entire energy interval $J$ over each such $p$. Integrating also over the fixed box of passive actions, we obtain by \eqref{raychart}
\[
 |\mathcal E|\ge c\int_{\bigcup_{k,t}\mathcal P_k(t)}
          \int_J \dif E\,\dif p
   \gtrsim |J|A_B^d\sqrt\eps>B\sqrt\eps
\]
for $A_B$ sufficiently large. Thus some $p\in\mathcal P_k(t)$ survives at every energy, in particular at $E=E_k$.

At this action, $u_0\asymp t$ and
\[
 |D_eF_k(X^0)|=D(X^0)|y|\,|e\cdot\nu(p)|
      \ls c'\eps/u_0,\qquad
 \eps M/u_0^4\ls_{A_B}\eps^{1-1/(2d)-4\lambda}=o(1).
\]
Since $M\ge\eps^{-1/(4d)}$ for small $\eps$, \eqref{rulings} verifies the remaining hypotheses of Lemma~\ref{follow} with $\rho=F_k$. The lemma supplies $\HH=F_k+Q$ with $\|Q\|_\infty\le\sigma\eps$ and an orbit from $(\theta^0,X^0)$ making a fixed displacement by time $\exp(CM)$.

To transfer this orbit to the fixed integrable Hamiltonian \eqref{raymodel}, put $Q_0=Q(\theta^0,X^0)$ and set
\begin{align*}
 H&=h+\frac{Q-Q_0}{D},&
 \|H-h\|_\infty&\le2\sigma\eps\|D^{-1}\|_\infty\le\eps,\\
 H-E_k&=\frac{\HH-Q_0}{D},&
 X_H\big|_{\{\HH=Q_0\}}&=D^{-1}X_{\HH}\big|_{\{\HH=Q_0\}} .
\end{align*}
The initial point lies on $\{\HH=Q_0\}$. The Fourier support condition persists because $D$ depends only on the actions. If $X(\tau)$ denotes the action on the $\HH$-orbit, the time for $H$ satisfies
\[
 t=\int_0^\tau D(X(v))\dif v\le C\tau
 \le C\exp(CM)\le\exp(C_B N_\eps).
\]
This proves the upper bound. Since $N_\eps\eps^{1/(2d)}=\LL^{-1/d}\to0$, it also excludes the endpoint power.

\section{Stability at a fixed action}\label{sec:initial}

For Theorem~\ref{fixed} we return to the original $n$ actions and strip width $s$, with $U$ connected. We construct the exceptional set using the full lattice and then restrict the dynamics to $\Gamma$. Put
\[
 G=F^\perp,\qquad N_k=|k|_1,\qquad d_k=\dist(k,F)=|\Pi_G k|
       \quad (0\ne k\in\Z^n).
\]
The small divisor $k\cdot\omega(x)$ depends on the initial action and on the proximity of $k$ to $F$. Dividing by $d_k$ separates these two effects. We use the same estimates for the shorter times in Remark~\ref{shorter}.

\subsection{The exceptional set}

\begin{lemma}\label{finite}
There is a set $E=E(h,U)\subset U$ with $\dim_{\mathrm H}E\le n-1$ such that for each $x\in U\setminus E$ there exist $\nu>0$ and an integer $p\ge1$ with
\begin{equation}\label{div}
       |k\cdot\omega(x)|\ge \nu N_k^{-p}d_k\qquad(0\ne k\in\Z^n).
\end{equation}
\end{lemma}
\begin{proof}
For $d_k>0$ put $v=\Pi_G k/d_k$. By \eqref{flat},
\[
 \frac{k\cdot\omega}{d_k}=f_v,\qquad f_v=v\cdot\omega,\qquad
 v\in G,\quad |v|=1 .
\]
If $G=\{0\}$, both sides of \eqref{div} vanish for every $k$. Otherwise some coordinate vector has $d_k>0$, so $\omega(x)=0$ violates \eqref{div} for the full lattice. At a point with $\omega(x)\ne0$,
\[
 \left|\frac{\omega(x)}{|\omega(x)|}\cdot\frac{\Pi_G k}{d_k}\right|
    =\frac{|k\cdot\omega(x)|}{|\omega(x)|d_k},\qquad
       |k|\le N_k\le\sqrt n\,|k|.
\]
Hence \eqref{fixedangles} is equivalent to \eqref{div} for the full lattice, allowing a change of constant and rounding $p$ up to an integer.

Fix a compact subset of $U$. At each pair $(x,v)$ in its product with the unit sphere of $G$,
\[
 D^\mu f_v(x)=0\ \text{for all }\mu
 \ \Longrightarrow\ f_v\equiv0\ \text{on }U
 \ \Longrightarrow\ v\in F\cap G=\{0\},
\]
a contradiction by analyticity and connectedness. Choose a nonzero derivative of order $l$. For $l>0$, $D^l f_v(x)[b,\ldots,b]$ is a nonzero polynomial in $b$. Choose $n$ independent axes $b_i$ near a point where this polynomial is nonzero. On a small closed box in these coordinates and a neighbourhood of $v$, continuity implies
\[
 \min_{i_1,\ldots,i_l}|D^l f_v[b_{i_1},\ldots,b_{i_l}]|\ge c>0.
\]
Take a finite cover. Boxes of order zero do not meet sufficiently small sublevels.

In each such box let $N_{n,l}(r)$ bound the number of grid cubes of side comparable to $r$ meeting any one level of $f_v$. Subdivide the box along its axes. For $n=1$, Rolle's theorem yields $N_{1,l}(r)\le2l$. In higher dimensions, levels meeting a cube face are counted on $O(r^{-1})$ grid hyperplanes. In every remaining cube that meets the level, the second coordinate attains its maximum on the level in the interior. There $\partial_1f_v=0$ by the implicit function theorem. For $l=1$ this is impossible. For $l>1$ the mixed partials of $\partial_1 f_v$ of order $l-1$ satisfy the same lower bound. Taking $N_{n,0}=0$ for the empty zero set in this step, we obtain by induction
\[
 N_{n,l}(r)\le C r^{-1}N_{n-1,l}(r)+N_{n,l-1}(r)\ls r^{1-n}.
\]

In these coordinates write $e_1$ for the first axis and $\Delta_b f(y)=f(y+b)-f(y)$. On a segment of length $la$ along $e_1$ in $\{|f_v|\le\delta\}$,
\[
 ca^l\le\left|\int_{[0,a]^l}\partial_1^l f_v
       \bigl(y+(t_1+\cdots+t_l)e_1\bigr)\dif t\right|
       =|\Delta_{ae_1}^{\,l} f_v(y)|\le 2^l\delta .
\]
Following an axis to a box face or to a level $\pm\delta$ shows that each sublevel point is within $C\delta^{1/l}$ of one of these sets. Let $l_0\ge1$ be the largest order in the cover, increased to one if needed. For $r=\delta^{1/l_0}$ the sublevel is covered by $O(r^{1-n})$ balls of radius $Cr$, uniformly in $v$.

Fix $t>n-1$ and choose an integer $p$ with $p(t-n+1)>nl_0$. For $2^j\le N_k<2^{j+1}$ and $d_k>0$, set $r_j=2^{-jp/l_0}$ and $A_k=\{x:|k\cdot\omega(x)|\le d_k N_k^{-p}\}$ on the compact set. Each $A_k$ lies in $\{|f_v|\le 2^{-jp}\}$. Writing $\mathcal H^t_\delta$ for Hausdorff content with diameters at most $\delta$, we obtain
\[
 \mathcal H^t_{Cr_J}\left(\limsup_{N_k\to\infty}A_k\right)
 \ls \sum_{j\ge J}2^{jn}r_j^{1-n}r_j^t
 =\sum_{j\ge J}2^{j(n-p(t-n+1)/l_0)}\longrightarrow0 .
\]
If $k\cdot\omega(x)=0$ and $d_k>0$, then $x\in A_{qk}$ for every positive integer $q$. Outside the limsup the finitely many remaining ratios $N_k^p |k\cdot\omega(x)|/d_k$ are therefore positive, proving \eqref{div}. The set where no $\nu,p$ work has zero $\mathcal H^t$ measure for every $t>n-1$. A countable compact exhaustion proves the assertion on $U$.
\end{proof}

\subsection{Finite averaging}

Only the component of the action shift in $G$ enters the nonlinear part of $h$. Estimating this component separately avoids a second factor $\Delta^{-1}$, where $\Delta$ is a lower bound for the distances $d_k$ up to the cutoff $M$. To retain the factor $e^{-sM}$ we use the width $u=s-1/M$. By \eqref{composition}, the perturbation after substitution and its Lipschitz constant are bounded by
\[
 C S(u)=C\left(\frac{1+e^{-1/M}}{1-e^{-1/M}}\right)^n\ls M^n .
\]

\begin{lemma}\label{finhj}
Suppose \eqref{div} holds at $x$. Let $M$ be a sufficiently large integer and $0<\Delta\le1$ satisfy $d_k\ge\Delta$ for $0<N_k\le M$ in $\Gamma$. There are $c_1,c_2,C>0$ such that, with $\rho=c_1 M^{-p-n-1}$, if
\[
        \eps M^{2p+2n+3}\le c_2\Delta,\qquad
        C\eps T M^{n+1}e^{-sM}\le\rho/8 ,
\]
then every orbit with $I(0)=x$ satisfies, for $|t|\le T$,
\begin{equation}\label{finradius}
 |I(t)-x|\le C\eps\sum_{\substack{k\in\Gamma\\0<N_k\le M}}
                 N_k^{p+1}d_k^{-1}e^{-sN_k}
             + C\eps |t|M^{n+1}e^{-sM}.
\end{equation}
The constants are uniform on compact sets with common $\nu,p$.
\end{lemma}
\begin{proof}
Use the preceding norm on $|J|<\rho$, $u=s-1/M$. For a scalar function $r$ supported in $\Gamma$, define $Y=\mathcal D_M r$ by
\[
 Y_k=-\frac{k r_k}{k\cdot\omega(x)}\quad(0<N_k\le M),\qquad
 Y_k=0\quad\text{otherwise}.
\]
This is an angle gradient since each coefficient is parallel to $k$ and $Y_0=0$. As $|\Pi_G k|=d_k$, the two multipliers satisfy
\[
 \frac{|k|}{|k\cdot\omega(x)|}\le\frac{N_k^{p+1}}{\nu\Delta},
 \qquad
 \frac{|\Pi_G k|}{|k\cdot\omega(x)|}\le\frac{N_k^{p}}{\nu}.
\]
Consequently,
\begin{equation}\label{projdiv}
 \|Y\|\ls M^{p+1}\Delta^{-1}\|r\|,\qquad
 \|\Pi_G Y\|\ls M^p\|r\| .
\end{equation}
We solve for the scalar function $r$ by
\begin{align}
 r&=\eps P(\theta,x+J+Y)+B(Y),\label{hj1}\\
 B(Y)&=h(x+J+Y)-h(x+J)-\omega(x)\cdot Y .\notag
\end{align}
The Fourier support stays in $\Gamma$ since this is an additive group. Put $W_1=\Pi_G Y$. For $v\in F$ the identity $v\cdot\nabla h=0$ extends to a complex ball about $x$. Since $Y-W_1$ belongs to the complexification of $F$,
\[
 B(Y)=B(W_1)=
   \int_0^1\bigl(\omega(x+J+t W_1)-\omega(x)\bigr)\cdot W_1\dif t .
\]
The Taylor series of $\omega$ in that ball has a summable majorant on a smaller ball. Applying the Banach algebra bound and integrating the differential of $B$ between two substitutions, we obtain
\begin{align*}
 \|B(Y)\|&\ls(\rho+\|W_1\|)\|W_1\|,\\
 \|B(Y)-B(\widetilde Y)\|&\ls
   (\rho+\|W_1\|+\|\widetilde W_1\|)\|W_1-\widetilde W_1\|,
 \qquad \widetilde W_1=\Pi_G\widetilde Y .
\end{align*}

Write $\mathcal T(r)$ for the right side of \eqref{hj1}. On $\|r\|\le C_1\eps M^n$ with $C_1$ fixed large, \eqref{projdiv} implies
\begin{align*}
 \|Y\|/\rho&\ls \eps M^{2p+2n+2}/\Delta\ls c_2/M,\\
 \|B(Y)\|&\ls \eps(\rho M^{p+n}+\eps M^{2p+2n})\ls\eps/M,\\
 \Lip(\mathcal T)&\ls
   \eps M^{n+p+1}/\Delta+\rho M^p+\eps M^{2p+n}<1/2 .
\end{align*}
Thus $\|\mathcal T(r)\|\le C\eps M^n+C\eps/M\le C_1\eps M^n$, and iteration from zero converges. By Cauchy's estimate, $\|Y_J\|\ls\|Y\|/\rho\le1/4$ on $|J|\le\rho/2$. For each coefficient we use the supremum norm on the angle strip of width $u$. Since the argument of $P$ stays in $\mathcal D$, \eqref{hj1} implies $\sup |r|\le \eps+C\eps/M$. Shifting contours and using $u\ge s/2$, we obtain
\begin{align*}
 |r_k|&\le C\eps e^{-u N_k},\\
 \sup_{\theta\in\T^n}|(r_{>M})_\theta|
 &\ls\eps\sum_{j>M}j^n e^{-uj}
   \ls\eps M^n e^{-uM}\le C\eps M^{n+1}e^{-sM},\\
 \sup_{\theta\in\T^n}|Y|
 &\ls\eps\sum_{0<N_k\le M}N_k^{p+1}d_k^{-1}e^{-sN_k}.
\end{align*}
Here $r_{>M}$ denotes the sum over $N_k>M$. We used $\#\{k:N_k=j\}\ls j^{n-1}$ for the tail and $e^{N_k/M}\le e$ in the last line. All sums with $d_k^{-1}$ run over $\Gamma$.

The equation $J(0)=-Y(\theta(0),J(0))$ is a contraction. By \eqref{hj1} the nonzero modes up to $M$ cancel. Differentiate at fixed $J$ and use $Y_\theta^\tr=Y_\theta$ to obtain
\begin{align*}
 H(\theta,x+J+Y)&=h(x+J)+r_0(J)+r_{>M}(\theta,J),\\
 \partial_\theta r_{>M}&=H_\theta+Y_\theta^\tr H_I,\\
 (\Id+Y_J)\dot J&=\dot I-Y_\theta\dot\theta
 =-H_\theta-Y_\theta H_I=-\partial_\theta r_{>M}.
\end{align*}
By the hypotheses and the preceding bounds,
\begin{align*}
 |J(0)|&\le\|Y\|\le\rho/8,\\
 |J(t)-J(0)|&\le2|t|\sup|(r_{>M})_\theta|
       \le C\eps |t| M^{n+1}e^{-sM}\le\rho/8 .
\end{align*}
These strict bounds preclude exit from $|J|<\rho/2$. Inserting them into
$|I(t)-x|\le |J(t)-J(0)|+2\sup_{\theta\in\T^n}|Y|$
proves \eqref{finradius}.
\end{proof}

\subsection{Drift on a prescribed line}

For the converse, a correction depending only on the actions makes $h$ constant along a chosen line. Projecting its direction onto $G$ lets us evaluate $h$ near $x$ while defining the correction on all of $\mathcal D$.

\begin{lemma}\label{line}
Fix $x\in U$ and $0\ne k\in\Gamma$. If $d_k/|k|>0$ is sufficiently small, there exist $C_x,l_x>0$ independent of $k$ and an admissible perturbation at $\eps_k=C_xd_k/|k|$ such that the orbit from $(0,x)$ satisfies, up to the first displacement $l_x$,
\begin{equation}\label{drift}
        I(t)=x+\tfrac14\eps_k t e^{-sN_k}k .
\end{equation}
If $d_k=0$, the same drift holds with an arbitrary $\eps$ in place of $\eps_k$.
\end{lemma}
\begin{proof}
Set $e=k/|k|$, $v=\Pi_G e$. For $I\in\mathcal D$ put $U_k(I)=h(x)-h\bigl(x+(e\cdot(I-x))v\bigr)$. Use the complex bilinear extension of the dot product. Let $R_x=\sup_{I\in\mathcal D}|I-x|$ and take a complex ball $B(x,2l_x)$ on which $h$ is holomorphic, with its real part in $U$. For $R_x |v|\le l_x$ the segment in the definition of $U_k$ stays in $B(x,l_x)$. Hence
\[
 \|U_k\|_{\mathcal D}
 \le R_x\,\sup_{B(x,l_x)}|\omega|\,|v|
 =: C'_x d_k/|k| .
\]
For $|y|\le l_x$ the identity $e-v\in F$ implies
\begin{align*}
 h(x+ye)-h(x+yv)
 &=y\int_0^1(e-v)\cdot\omega(x+yv+ty(e-v))\dif t=0,\\
 (h+U_k)(x+ye)&=h(x),\qquad
 k\cdot\nabla(h+U_k)(x+ye)=0 .
\end{align*}
Take $C_x\ge 2C'_x+1$ and $\eps_k P=U_k-\tfrac14\eps_k e^{-sN_k}\sin(k\cdot\theta)$. Then $\|P\|_\infty\le C'_x/C_x+1/4<1$. At $\theta(0)=0$ the equations on the line, with $\phi=k\cdot\theta$, read
\[
 \dot\phi=k\cdot\nabla(h+U_k)(I)=0,\qquad
 \dot I=\tfrac14\eps_k e^{-sN_k} k\cos\phi .
\]
Thus $\phi=0$ and integration proves \eqref{drift}. For $d_k=0$ set $U_k=0$ and use any $\eps$ in place of $\eps_k$.
\end{proof}

\begin{proof}[Proof of Theorem~\ref{fixed}]
Take the exceptional set of Lemma~\ref{finite} for the whole lattice $\Z^n$. If \eqref{arithmetic} holds on $\Gamma$, decrease $c_0$ to at most one and take
\[
 0<a<(2p+2n+3+B)^{-1},\qquad M=\lfloor\eps^{-a}\rfloor,\qquad
 \Delta=c_0M^{-B}.
\]
Then $d_k\ge\Delta$ for $0<N_k\le M$ in $\Gamma$. For $T=\exp(c\eps^{-a})$ with $0<c<s/2$,
\begin{align*}
 \eps M^{2p+2n+3}/\Delta&\le c_0^{-1}\eps^{1-a(2p+2n+3+B)}=o(1),\\
 T M^{n+1}e^{-sM}&\ls M^{n+1}e^{-sM/2}=o(M^{-p-n-1}).
\end{align*}
Thus Lemma~\ref{finhj} applies. The sum in \eqref{finradius} is bounded by $c_0^{-1}\sum_{k\ne0}N_k^{p+1+B}e^{-sN_k}<\infty$, proving \eqref{point}.

Conversely, fix any $x\in U$. If $d_k=0$ for some $0\ne k\in\Gamma$, the orbit in Lemma~\ref{line} travels a distance $l_x$ in time $O_x(\eps^{-1})$. Otherwise failure of \eqref{arithmetic} implies $\inf_{0\ne k\in\Gamma}d_k N_k^j=0$ for every integer $j\ge1$. Choose $k=k_j$ with $N_k\ge j$ and $d_k<N_k^{-j}$. In Lemma~\ref{line} let $L_k=\log(1/\eps_k)$ and $t_k=4l_x e^{sN_k}/(\eps_k|k|)$. Then
\begin{align*}
 L_k&=\log(1/d_k)+\log|k|+O_x(1)\ge j\log N_k-O_x(1),\\
 \log t_k&=L_k+sN_k-\log|k|+O_x(1)
           =o\bigl(\exp(aL_k)\bigr)\qquad(a>0),
\end{align*}
since $N_k\le\exp((L_k+O_x(1))/j)$. Thus $t_k<\exp(c\eps_k^{-a})$ for every fixed $a,c>0$ and all sufficiently large $j$. Passing to a subsequence with $\eps_k\downarrow0$ proves the converse.
\end{proof}

\begin{remark}\label{shorter}
For a fixed $\kappa>1$, Lemmas~\ref{finhj} and~\ref{line} yield the following equivalence at each $x\notin E$, with the same uniformity in $P$ and the initial angle as in Theorem~\ref{fixed}.
\[
 \begin{aligned}
 &d_k\ge c_0\exp(-B N_k^{1/\kappa})\quad(0\ne k\in\Gamma)
      &&\text{for some }c_0,B>0\\
 &\quad\Longleftrightarrow\quad
 |I(t)-x|\le C\eps\quad (|t|\le\eps^{-1}\exp(c|\log\eps|^\kappa))
      &&\text{for some }c,C>0 .
 \end{aligned}
\]
Set $L=\log(1/\eps)$ and choose
\[
 M=\lceil\lambda L^\kappa\rceil,\qquad B\lambda^{1/\kappa}<1,\quad
 0<c<s\lambda,\qquad \Delta=\min(1,c_0)\exp(-B M^{1/\kappa}).
\]
For any fixed $q>0$, $\eps M^q/\Delta\ls L^{q\kappa}\exp(-(1-B\lambda^{1/\kappa})L)=o(1)$. The two terms of \eqref{finradius} satisfy
\begin{align*}
 \eps\sum_{0<N_k\le M}N_k^{p+1}d_k^{-1} e^{-sN_k}
 &\ls \eps\sum_{j\ge1} j^{n+p}\exp(Bj^{1/\kappa}-sj)\ls\eps,\\
 \eps |t| M^{n+1}e^{-sM}
 &\le M^{n+1}\exp(-(s\lambda-c)L^\kappa)=o(\eps).
\end{align*}
At $\kappa=1$ the same arithmetic hypothesis is equivalent to a radius $O(\eps^b)$ up to $\eps^{-1-a}$ for some $a,b>0$. With $M=\lceil\lambda L\rceil$, $B\lambda<1$ and $0<a<s\lambda$, bound $d_k^{-1}\le c_0^{-1}e^{BM}$ in the first sum. The two terms are then bounded by
\[
 C\eps^{1-B\lambda}+C M^{n+1}\eps^{s\lambda-a}=O(\eps^b),
 \qquad 0<b<\min(1-B\lambda,s\lambda-a).
\]
Both tail estimates are $o(\rho)$ as required by Lemma~\ref{finhj}. Conversely, if the arithmetic bound fails without an exact zero, take $\log(1/d_k)/N_k^{1/\kappa}\to\infty$. By Lemma~\ref{line},
\[
 N_k=o(L_k^\kappa),\qquad
 \log t_k=L_k+sN_k-\log|k|+O_x(1)=L_k+o(L_k^\kappa),
\]
which violates the stated estimates, also when $\kappa=1$.

Finally, $F\cap\Gamma=\{0\}$ is equivalent to $o(1)$ motion on $|t|\le T/\eps$ for every fixed $T>0$. For the forward implication fix $M$ large enough that $CT M^{n+1}e^{-sM}<\rho/8$ and use $\Delta=\min(1,\min_{0<N_k\le M}d_k)>0$. Taking limits in \eqref{finradius} yields
\[
 \limsup_{\eps\to0}\ \sup_{P,\theta(0),\,|t|\le T/\eps}|I(t)-x|
       \le CT M^{n+1}e^{-sM}\longrightarrow0\quad(M\to\infty).
\]
If $d_k=0$ for some $0\ne k\in\Gamma$, \eqref{drift} reaches $l_x$ at $4l_x e^{sN_k}/(\eps |k|)$, proving necessity in all three cases.
\end{remark}

\appendix

\section{Curvature of the average}\label{app:analytic}

We prove Lemma~\ref{curv}. In \eqref{sig}, two derivatives of the average cost $u^{-2}$. We isolate the smallest divisor in a scalar equation that relates the second derivative to the third and fourth derivatives controlled by \eqref{higher}.

When $u\ge\eps^{3/8}$, the estimates
\[
 \eps^2/u^4\le\sqrt\eps,\qquad
 (\eps^2/u^4)(\eps/u)^{-2/3}=\eps^{4/3}u^{-10/3}\le\eps^{1/12}
\]
together with \eqref{sig} and \eqref{force} suffice. In fact, expanding the determinant about $H_V$ and using $|y-z|\ls R$, we obtain
\[
 |\det C_V|\ls\eps^{10}+\eps/u+\eps^2/u^4\ls(\eps/u)^{2/3},\qquad
 |e^\tr A(y)e|\ls\eps^{10}+R+\eps/u+\eps^2/u^4\ls\sqrt\eps
\]
with the last estimate for rank one. Suppose henceforth that $u<\eps^{3/8}$. Set
\[
 b=e_l,\quad w_0=e^{-s|l|/4},\quad R_0=\eps(w_0^2/u+1/v),\quad
 D(J)=b\cdot\nabla h(x+J),\quad a(J)=b^\tr h''(x+J)b .
\]
Recall that $l$ is primitive. Since $\tau\le u/w_0$ and $u\tau\ge D_0\eps$, we have $u^2\ge D_0\eps w_0$. By \eqref{uru},
\[
 v/\sqrt u\gtrsim\eps^{1/2+\eta}/u^{3/2}\ge\eps^{-1/16+\eta}
 \longrightarrow\infty .
\]
Since $v\ge u$ and $uv\gtrsim\eps^{1/2+\eta}$, we have
\begin{align}
 R_0&\ls\min(\eps/u,\sqrt\eps),&
 R_0/u&\le D_0^{-1}+O(\eps^{1/2-\eta}),&
 \eps R_0/u^2&\ls\sqrt\eps .\label{rzero}
\end{align}
Indeed $\eps w_0^2/u\le\sqrt{\eps/D_0}\,w_0^{3/2}$ and $\eps/v\le\eps/\sqrt{uv}$. For the last inequality only $u<\sqrt\eps$ needs a separate bound,
\[
 \frac{\eps^2w_0^2}{u^3}\le u/D_0^2,\qquad
 \frac{\eps^2}{u^2 v}=\frac{\eps^2v}{(uv)^2}\ls\eps^{1-2\eta}.
\]

\begin{lemma}\label{scalar}
There are holomorphic functions $\Phi,E$ of two independent variables $D,J$ such that near $J_0$,
\begin{align}
 h_1(J)&=h(x+J)+\eps P_0(x+J)+\Phi(D(J),J)+E(D(J),J),\label{split}\\
 |\Phi|&\ls R_0^2,\qquad
 |E|/u^2\ls\min(\sqrt\eps,\eps^{-2\eta}\eps/u).\label{Ebound}
\end{align}
Both estimates hold for $|D-b\cdot y|\le cu$, with $|J|\le cv$ for $E$ and $|J|\le c$ for $\Phi$. At $(D(J_0),J_0)$,
\begin{equation}\label{phidd}
 |\Phi_{DD}|\ls u|\partial_D^3\Phi|,\qquad
 |\Phi_{DD}|\ls u^2|\partial_D^4\Phi| .
\end{equation}
\end{lemma}
\begin{proof}
Move the full linear term $\nabla h(x+J)\cdot Y$ in \eqref{hj2} to the left. For the low modes replace the multipliers in that equation by
\[
 -\frac{i}{i\cdot\nabla h(x+J)}\quad(i\nparallel l),\qquad
 -\frac bD\quad(i\parallel l),
\]
and keep the other multipliers zero. Apply them to
\[
 B(Y)=\eps P(\theta,x+J+Y)+h(x+J+Y)-h(x+J)-\nabla h(x+J)\cdot Y .
\]
For $|J|\le cv$ and $|D-b\cdot y|\le cu$ the normalized divisors have moduli at least $v/2$ and $u/2$, respectively. Since $l$ is primitive, the nonconstant parallel modes at width $s/2$ satisfy
\[
 \sum_{0\ne i\parallel l} e^{s|i|_1/2}|B(0)_i|
 \le 2\eps\sum_{a\ge1} e^{-as|l|_1/2}\ls\eps w_0^2 .
\] The first iterate has norm at most $CR_0$, and the Lipschitz bound on twice this ball is $C(\eps+R_0)/u<1/2$. Thus the solution is holomorphic and, writing $Y=bq_1+Y_2$ with $q_1$ the parallel part,
\[
 \|Y\|\ls R_0,\qquad \|B(Y)\|\ls\eps,\qquad
 \|Y_2\|\ls\eps/v .
\]
On a smaller $cu$-ball put $D=D(J)$. For each low mode write $Y_i=e_i \beta_i$. Then
\[
 \mathcal F(Y)_i=B(Y)_i+
     e_i\cdot(\nabla h(x+J)-y)\beta_i,\qquad
 (e_i\cdot\nabla h(x+J))\beta_i=-B(Y)_i .
\]
These are precisely \eqref{hj2} on the retained modes. The difference $\Delta Y$ of the two solutions satisfies $\|\Delta Y\|\le C(\eps+R+R_0)u^{-1}\|\Delta Y\|$ with coefficient below one. Finally, $\av{\mathcal F(Y)}=\av{B(Y)}$ since $\av Y=0$.

On the larger, fixed $J$-ball solve the scalar equation on all parallel waves,
\begin{align}
 Dq+\tfrac12a(J)(q^2-\av{q^2})+Z&=0,\qquad
 \Phi(D,J)=\tfrac12a(J)\av{q^2},\label{qeq}\\
 Z&=\eps\sum_{0\ne i\parallel l}P_i(x+J)e^{\ii i\cdot\theta}.\nonumber
\end{align}
On the ball of radius $C\eps w_0^2/u$ the scalar fixed point map $q\mapsto-(Z+a(q^2-\av{q^2})/2)/D$ has Lipschitz constant $O(\eps w_0^2/u^2)\ls1/D_0$. Hence $\|q\|\ls\eps w_0^2/u$ and $|\Phi|\ls R_0^2$. Let $\mathcal P$ project onto multiples of $l$, including zero. Then $\mathcal P(q_1Y_2)=0$ since $i\parallel l$ and $j\nparallel l$ imply $i+j\nparallel l$. By Taylor's formula,
\begin{align*}
 \mathcal P B(Y)
 &=\eps\mathcal P P(\theta,x+J)+\tfrac12a(J)q_1^2
       +\tfrac12\mathcal P(Y_2^\tr h''(x+J)Y_2)+G,\\
 \|G\|&\ls \eps\|Y\|+\|Y\|^3 .
\end{align*}
On a slightly smaller strip the error, including frequencies beyond $L$, is bounded by
\[
 E_0=C\big(\eps^2/v^2+R_0^3+\eps R_0+\eps e^{-c'L}\big).
\]
Indeed, the tail is at most $e^{-c'L}\|B(Y)\|$. Removing the mean and subtracting \eqref{qeq} yields
\[
 u\|q_1-q\|\ls E_0+\|q_1^2-q^2\|\le E_0+C R_0\|q_1-q\| .
\]
After absorbing the last term by \eqref{rzero} and comparing the means, we obtain
\[
 \|q_1-q\|\ls E_0/u,\qquad
 |E|=|\av{B(Y)}-\eps P_0(x+J)-\Phi|\ls E_0+R_0 E_0/u .
\]
Since $R_0^2\ls\eps$, \eqref{rzero} and $uv\gtrsim\eps^{1/2+\eta}$ imply
\[
 E_0/u^2\ls\eps^{1-2\eta}+\eps R_0/u^2+\eps^{10}
          \ls\min(\sqrt\eps,\eps^{-2\eta}\eps/u).
\]

For real $J_0$ take the $L^2$ norm over the real torus at fixed complex $D$. Equation \eqref{qeq} and $\|q\|_\infty\ls R_0$ imply
\begin{align*}
 \|q+Z/D\|_2&\ls (R_0/u)\|q\|_2,\\
 \left|\Phi-\frac{a\av{Z^2}}{2D^2}\right|
       &\ls (R_0/u)\frac{|a|\av{Z^2}}{u^2}.
\end{align*}
Here $\av{Z^2}=\|Z\|_2^2$ since $Z$ is real on the real torus. As $|D(J_0)-b\cdot y|\ls R\le u/D_0$, Cauchy's formula on a disk of radius comparable to $u$ about $D_*=D(J_0)$ yields, for $j=2,3,4$,
\[
 \partial_D^j\Phi(D_*,J_0)
 =\frac{(-1)^j(j+1)!\,a(J_0)\av{Z^2}}{2D_*^{j+2}}
 +O\left(\frac{R_0}{u}\frac{|a(J_0)|\av{Z^2}}{u^{j+2}}\right).
\]
Since $|D_*|\asymp u$, \eqref{rzero} implies \eqref{phidd} for large $D_0$, including the case $a(J_0)\av{Z^2}=0$.
\end{proof}

\begin{proof}[Completion of the proof of Lemma~\ref{curv}]
By Lemma~\ref{scalar}, we may differentiate the splitting \eqref{split} near $J_0$. Write $t=\Phi_{DD}(D(J_0),J_0)$, $m=\Pi_V\nabla D(J_0)$, and order the eigenvalues $\lambda_i$ of $H_V$ by increasing modulus. For $\mathcal E(J)=E(D(J),J)$, Cauchy's formula on a $cu$-ball and \eqref{Ebound} imply
\[
 \|D^2\mathcal E\|\ls\eps^{-2\eta}\eps/u,\qquad
 \|D^3\mathcal E\|\ls\eps^{1-2\eta}/u^2\ls\eps^{-4\eta}.
\]
In the chain rule at order $j=2,3$, every term other than $\partial_D^j\Phi\,(\nabla D)^{\otimes j}$ has at most $j-1$ derivatives in $D$. The independent $J$-radius for $\Phi$ is fixed, so
\[
 \|D^j(\Phi(D(J),J))-\partial_D^j\Phi\,(\nabla D)^{\otimes j}\|
        \ls R_0^2/u^{j-1}.
\]
Using $R_0^2\ls\eps$, $|J_0|+|y-z|\ls\eps/u$ and \eqref{rzero}, we obtain
\begin{align*}
 C_V&=H_V-tmm^\tr+O(\eps^{-2\eta}\eps/u),&
 |t|&\ls\min(1,\eps^2/u^4),\\
 \det(H_V-tmm^\tr)&=\prod_i\lambda_i-t\sum_i m_i^2\prod_{j\ne i}\lambda_j .
\end{align*}
The expansion is in an eigenbasis of $H_V$, where any two columns of $mm^\tr$ are dependent. Suppose $r\ge2$. If $|\lambda_2|\le\eps^2$, every product in the expansion contains $\lambda_1$ or $\lambda_2$. Thus $|\det C_V|\ls\eps^2+\eps^{-2\eta}\eps/u$, proving \eqref{det}. Otherwise, apply \eqref{higher} in the first eigendirection. By the chain rule above and \eqref{phidd},
\begin{align*}
 |\partial_D^3\Phi|\,|m_1|^3
 &\ls 1+\eps^{-4\eta}+R_0^2/u^2\ls\eps^{-4\eta},\\
 |t|\,|m_1|^2
 &=|t|^{1/3}(|t|\,|m_1|^3)^{2/3}
 \ls(\eps^2/u^4)^{1/3}(\eps^{-4\eta}u)^{2/3}
 \ls\eps^{-3\eta}(\eps/u)^{2/3}.
\end{align*}
Every other term contains $\lambda_1$. Since the determinant on bounded matrices is Lipschitz,
\[
 |\det C_V|\ls\eps^{10}+\eps^{-2\eta}\eps/u+\eps^{-3\eta}(\eps/u)^{2/3}
       \ls\eps^{-3\eta}(\eps/u)^{2/3}.
\]

Let $r=1$, $w=|D_eD(J_0)|$, $\rho=cu/(w+\sqrt u)$. The function $E(D(J),J)$ can be differentiated along $J=J_0+ze$ on $|z|\le\rho$, since $\rho\ls\sqrt u=o(v)$ and the change in $D$ is $O(w\rho+\rho^2)$. The second derivative test \eqref{force} and \eqref{Ebound} imply
\[
 |e^\tr A(y)e|\ls R+\eps+R_0^2/u+u^2\sqrt\eps\,\rho^{-2}+w^2|t|
               \ls\sqrt\eps+w^2|t|.
\]
For $w^2\le u$ the last term is $O(R_0^2/u)$. For $w^2>u$ we use the rank-one bound in \eqref{higher}. Set $D_j=D_e^jD(J_0)$ and let $\Phi_{ij}$ denote $i$ derivatives in $D$ and $j$ derivatives in the independent $J$ direction $e$. The fourth derivative of the composition at $J_0$ is
\begin{align*}
 D_e^4(\Phi(D(J),J))
 &=\Phi_{40}D_1^4+4\Phi_{31}D_1^3+6\Phi_{30}D_1^2D_2\\
 &\quad+6\Phi_{22}D_1^2+12\Phi_{21}D_1D_2
   +\Phi_{20}(3D_2^2+4D_1D_3)\\
 &\quad+4\Phi_{13}D_1+6\Phi_{12}D_2+4\Phi_{11}D_3
            +\Phi_{10}D_4+\Phi_{04}.
\end{align*}
Here $|D_1|=w$, $|D_j|\ls1$ and $|\Phi_{ij}|\ls R_0^2u^{-i}$. Applying \eqref{higher} to \eqref{split}, then \eqref{phidd}, yields
\begin{align*}
 w^4|\partial_D^4\Phi|&\ls
    1+R_0^2w^2/u^3+R_0^2/u^2+u^2\sqrt\eps\,\rho^{-4},\\
 w^2|t|&\ls \min\{u^2/w^2+\sqrt\eps,\ R_0^2 w^2/u^2\}
          \ls \sqrt\eps+R_0 .
\end{align*}
Indeed, multiply the first line by $u^2/w^2$ and use $\rho\asymp u/w$ and $R_0^2/u\ls\sqrt\eps$. For the second line we used
\[
 \min\{u^2/w^2,R_0^2 w^2/u^2\}
 \le\bigl((u^2/w^2)(R_0^2 w^2/u^2)\bigr)^{1/2}=R_0 .
\]
This proves \eqref{onegen}.
\end{proof}

\section{Lattice points near a graph}\label{app:graph}

Counting by volume alone loses a power of the denominator. Huang \cite[Theorem~1]{Huang} estimates the number of rational points near hypersurfaces with nonvanishing Gaussian curvature. For vector-valued graphs, Srivastava \cite[Theorem~1.9]{Sri} allows unequal widths when every nontrivial linear combination of the component Hessians is nonsingular. Beresnevich and Yang \cite[Theorem~1.3]{BY} bound the count outside an exceptional set in the parameter domain and estimate its measure under a nondegeneracy hypothesis. In Appendix~\ref{app:single} we need a bound on the whole graph with possibly just one nonzero principal curvature. Each rescaling changes the lattice, so we keep track of its height.

\subsection{Lattice bases}

Following Eskin, Margulis and Mozes \cite{EMM}, we measure the height of a lattice by the reciprocal covolumes of its sublattices. Let $\mathcal A\subset\R^b$ have full rank. We call $U$ a lattice subspace if it is spanned by elements of $\mathcal A$. Put
\[
 \alpha_U(\mathcal A)=\covol(\mathcal A\cap U)^{-1},\qquad
 \alpha_j=\max_{\dim U=j}\alpha_U,\qquad
 \htg(\mathcal A)=\max_{0\le j\le b}\alpha_j,\quad \alpha_0=1 .
\]
All maxima exist by discreteness of the exterior lattices. A sublattice $\mathcal A\cap U$ is saturated, that is, $kv\in\mathcal A\cap U$, $0\ne k\in\Z$ and $v\in\mathcal A$ imply $v\in\mathcal A\cap U$. Its basis extends to a basis of $\mathcal A$. Indeed, in lattice coordinates the first column $v_1$ is primitive, so the integer Euclidean algorithm sends it to the first coordinate vector. With $\pi$ the quotient by $\Z v_1$, the implication
\[
 k\pi(v)=\pi(w),\quad w\in\mathcal A\cap U
 \quad\Longrightarrow\quad kv\in w+\Z v_1\subset\mathcal A\cap U
 \quad\Longrightarrow\quad \pi(v)\in\pi(\mathcal A\cap U)
\]
allows induction in the quotient.

\begin{lemma}\label{basis}
A lattice has a basis $a_i$ of lengths $s_1\le\cdots\le s_b$ with
\[
 \prod_i s_i\asymp\covol(\mathcal A),\qquad
 \left|\sum_i t_i a_i\right|^2\asymp\sum_i t_i^2 s_i^2 .
\]
A fixed ball contains $O(\htg(\mathcal A))$ lattice points. For $0<c\le1$ and each $j$, the number of $j$-dimensional lattice subspaces with $\alpha_U\ge c\alpha_j$ is $O_b(c^{-\binom bj})$.
\end{lemma}
\begin{proof}
Choose a shortest nonzero vector $a_1$ of length $s_1$. It is primitive, so its orthogonal projection quotient $\mathcal A'=\Pi_{a_1^\perp}\mathcal A$ is a lattice, with $\covol\mathcal A=s_1\covol\mathcal A'$. For each nonzero $a'\in\mathcal A'$ choose a lift $a=a'+t a_1$ with $|t|\le1/2$. By minimality,
\[
 s_1^2\le |a|^2\le |a'|^2+s_1^2/4,\qquad
 |a'|\ge\sqrt3\,s_1/2,\qquad |a|\le 2|a'|/\sqrt3.
\]
Lifting a basis obtained by induction and reordering it, we have
\[
 \covol\mathcal A\le\prod_{i=1}^b s_i
 \ls s_1\covol\mathcal A'=\covol\mathcal A .
\]
The matrix $T=(a_1/s_1,\ldots,a_b/s_b)$ of normalized columns satisfies
\[
 \|T\|\le\sqrt b,\quad |\det T|=\covol(\mathcal A)/\prod_i s_i\gtrsim1,
 \quad \smin(T)\ge|\det T|/\|T\|^{b-1}\gtrsim1 .
\]
Applying this to the vector $(s_i t_i)_i$ proves the second comparison.

Let $B$ be a ball of fixed radius $R$ containing a lattice point $v$. For any other point $v+\sum_i k_i a_i$ of $\mathcal A\cap B$, the integers $k_i$ satisfy $|k_i|s_i\le CR$. With $j=\#\{i:s_i\le CR\}$ and $U=\spn(a_1,\ldots,a_j)$, this implies
\[
 \#(\mathcal A\cap B)\le\prod_{i\le j}(1+2CR/s_i)
 \ls_R\prod_{i\le j}s_i^{-1}
 \le\alpha_U\le\htg(\mathcal A).
\]
Finally, let $\lambda_j$ be the shortest nonzero length in $\bigwedge^j\mathcal A$. By the inverse bound on $\bigwedge^j T$,
\[
 s_1\cdots s_j\ls\lambda_j\le\alpha_j^{-1}
       \le |a_1\wedge\cdots\wedge a_j|\le s_1\cdots s_j .
\]
For $\alpha_U\ge c\alpha_j$, a primitive exterior vector representing $U$ has length $\le c^{-1}\alpha_j^{-1}\ls c^{-1}\lambda_j$. These vectors are separated by at least $\lambda_j$. Packing balls of radius $\lambda_j/2$ in dimension $\binom bj$ bounds their number by $(1+C/c)^{\binom bj}$.
\end{proof}

For lattice subspaces $U,V$ and $S=U\cap V$ we also have
\begin{equation}\label{covprod}
  \alpha_U\alpha_V\le\alpha_S\alpha_{U+V}.
\end{equation}
Indeed, put $D_T=\covol(\mathcal A\cap T)$. Extend a basis in $S$ to lattice bases in $U$ and $V$. The extra columns projected off $S$ have respective volumes $D_U/D_S$ and $D_V/D_S$. The joined basis vectors span a sublattice of $\mathcal A\cap(U+V)$. Projecting the second group off the first can only decrease its volume, whence
\[
 D_{U+V}\le D_S\frac{D_U}{D_S}\frac{D_V}{D_S}
             =\frac{D_UD_V}{D_S}.
\]

\Needspace{13\baselineskip}
\subsection{The graph estimate}

\begin{prop}\label{graph}
Let $p\ge2$, $m=p+2$ and $r\in\{1,3\}$ with $r\le p$. On a fixed cube in $\R^p$, let $f$ be real valued with $\|f\|_{C^3}\le C$ and at least $r$ singular values of $D^2 f$ bounded below by $c_*>0$ at every point. For any full lattice $\mathcal A\subset\R^m$, the number of points
\[
 (a,b,c)\in\mathcal A,\quad |a|\asymp N,\quad b/a\in B,\quad
                |c/a-f(b/a)|\le C N^{-2},
\]
where $B$ is a fixed interior cube and $N\ge1$, is at most
\begin{equation}\label{graphbound}
 C'\htg(\mathcal A) N^p(1+\log N)^{\ind_{\{r=1\}}}.
\end{equation}
The constant depends only on the displayed bounds, the dimensions and the cubes.
\end{prop}

Define the determinant-one maps
\[
 U_x(a,b,c)=(a,b-xa,c-f(x)a-\nabla f(x)\cdot(b-xa)),\qquad
 G_Q=\diag(Q^{-1},\Id_p,Q).
\]
For $|x-b/a|\le c_1/N$, Taylor's formula implies
\[
 |b-xa|\ls1,\qquad
 |c-af(x)-\nabla f(x)\cdot(b-xa)|
  \le C|a|\,\bigl(N^{-2}+|b/a-x|^2\bigr)\ls N^{-1}.
\]
Thus $|G_NU_x(a,b,c)|\le C_2$ on a set of $x$ of volume $\gtrsim N^{-p}$ in an intermediate cube. If $\mathcal N$ is the number in Proposition~\ref{graph}, Lemma~\ref{basis} implies
\[
 N^{-p}\mathcal N\ls
 \int \#\bigl(G_NU_x\mathcal A\cap B(0,C_2)\bigr)\dif x
 \ls\int \htg(G_NU_x\mathcal A)\dif x.
\]
To obtain \eqref{graphbound}, it therefore suffices to prove
\begin{equation}\label{hmean}
 \int\htg(G_NU_x\mathcal A)\dif x
 \ls(1+\log N)^{\ind_{\{r=1\}}}\htg(\mathcal A)
\end{equation}
on this cube. An affine change $x=x_0+Lx'$ replaces $b$ by $L^{-1}(b-ax_0)$. For bounded $L,L^{-1},x_0$ the exterior norms change by bounded factors, so we may use the unit cube.

At scale $Q\ge1$, set $x'=x+t/Q$, $|t|_\infty\le1/2$, and write
\[
 F(t)=Q^2\bigl(f(x')-f(x)-\nabla f(x)\cdot t/Q\bigr),\qquad
 \rho=\nabla F,\quad D^2 F(t)=D^2f(x'),\quad
 \|D^3F\|\ls Q^{-1}.
\]
Direct multiplication yields
\begin{align}
 T_t&=G_Q U_{x'}U_x^{-1}G_Q^{-1},\nonumber\\
 T_t(a,b,c)&=(a,b-at,c-\rho\cdot b+(\rho\cdot t-F)a).\label{Tt}
\end{align}
Both $T_t$ and $T_t^{-1}$ are uniformly bounded. Write $\R^m=\R e_-\oplus E\oplus\R e_+$, where $E=\R^p$ and $e_-,e_+$ are the first and last unit vectors. Let $D$ be the orthogonal projection onto $e_-\wedge\bigwedge^{j-1}E$ in the $j$th exterior power. The map $T_t$ leaves this component unchanged. Under $G_Q$ its factor is $Q^{-1}$, while the other factors are $1$ or $Q$.

\begin{lemma}\label{singlew}
Let $W$ be a decomposable unit $j$-vector, that is, the exterior product of $j$ vectors spanning a parallelepiped of volume one. For $1\le j<m$ set $Z_K(t)=|(\bigwedge^j(G_K T_t))W|$, $K\ge1$. For $Q$ sufficiently large, $\int Z_K^{-1}\dif t\ls1$ on the unit cube. If $|DW|\ge\sigma>0$ and $Q$ is large enough in terms of $\sigma$, then
\begin{equation}\label{zmoment}
                 \int Z_K^{-a}\dif t\ls_{\sigma,a} K^{-\delta}
\end{equation}
for some $\delta>0$ in the following ranges. For $r=3$ take $a=1$ at every rank. For $r=1$ take $1<a<3/2$ at $j\le p-1$ and $0<a<1$ at $j=p,p+1$.
\end{lemma}
\begin{proof}
Let $W_t=(\bigwedge^j T_t)W$. Since $DW_t=DW$ and the inverse of $T_t$ is bounded,
\[
 Z_K(t)^2\ge K^{-2}|DW|^2+|(\Id-D)W_t|^2\ge c^2-|DW|^2 .
\]
For $|DW|\le c/2$ this proves the uniform first moment. We now assume $|DW|\ge\sigma$, decreasing $\sigma$ when needed.

After division by $|DW|$ the exterior product is, up to orientation, that of the columns
\[
 (1,t_0,a_0),\qquad (0,w_i,c_i),\quad 1\le i\le j-1,
\]
where $w_i$ form an orthonormal basis of $L\subset E$, $t_0\perp L$, and $c=\sum_i c_iw_i$. Indeed the projection onto $E$ of the kernel of the first coordinate in the plane of $W$ is injective since $DW\ne0$. Orthonormalize this image and eliminate the $L$ component in the first column. All parameters are bounded in terms of $\sigma$ by the resulting exterior coordinates.

Write $t=t_L+t_\perp$. After applying $T_t$ add $\sum_i(t\cdot w_i)T_t(0,w_i,c_i)$ to the first column. The columns become $(1,-B,P)$ and $(0,w_i,C\cdot w_i)$, with
\[
 B=t_\perp-t_0,\qquad C=c-\Pi_L\rho,\qquad P=a_0-F+\rho\cdot B+c\cdot t_L .
\]
Let $\Omega=w_1\wedge\cdots\wedge w_{j-1}$ and let $\iota_C$ denote contraction by $C$. After the diagonal map their exterior product is
\[
 (K^{-1}e_- - B+K P e_+)\wedge
               (\Omega+K e_+\wedge\iota_C\Omega).
\]
The five types of nonzero terms are orthogonal, $B\perp L$ and $|\iota_C\Omega|=|C|$. Hence
\begin{equation}\label{Znorm}
 Z_K(t)^2/|DW|^2=K^{-2}+|B|^2+|C|^2+K^2(P^2+|B|^2|C|^2).
\end{equation}
We claim that $Y=|P|+|B||C|$ satisfies
\begin{equation}\label{sublev}
              |\{t:Y\le u\}|\ls_\sigma\sqrt u\qquad(0<u<1).
\end{equation}
For $L=E$ use $P=a_0-F+c\cdot t$ along a direction of nonzero curvature at the centre. If $|f''|\ge c$ on an interval, splitting at $|f'|=\sqrt u$ bounds the length where $|f|\le u$ by $2\sqrt u/c+4\sqrt u$. For $L\ne E$ and $\|\Pi_L D^2F(0)\|$ bounded below by a small fixed constant, one component of $C$ has a directional derivative bounded away from zero throughout the cube. The inclusion $\{Y\le u\}\subset\{|B|\le\sqrt u\}\cup\{|C|\le\sqrt u\}$ then proves the claim. Otherwise the block $A_\perp=\Pi_{L^\perp}D^2F|_{L^\perp}$ has norm bounded below at the centre, since the remaining blocks are small. Direct differentiation implies
\[
 \nabla_\perp P=A_\perp B,\qquad
 \|D_\perp^2P-A_\perp(0)\|\le
 \|A_\perp-A_\perp(0)\|+\|D^3F\||B|\ls_\sigma Q^{-1}.
\]
For sufficiently large $Q$ this permits the same second derivative argument. This proves \eqref{sublev}.

By \eqref{Znorm}, $Z_K\gtrsim_\sigma\max(K^{-1},K Y)$. On $Y\le K^{-2}$ and the shells $2^{i-1}K^{-2}<Y\le2^i K^{-2}\le2$, \eqref{sublev} yields
\[
 \int Z_K^{-1}\dif t\ls_\sigma
 1+K K^{-1}+\sum_{i\ge1}K2^{-i}\,2^{i/2}/K\ls1
\]
with $\sigma=c/2$ for the uniform assertion.

For $j\le p-1$ the vector $B$ has at least two free coordinates. In the case $r=3$ we also have, for $j=p,p+1$, $|\{t:|B|+|C|\le u\}|\ls u^2$. Indeed, when $L$ has codimension one, the compression of $D^2 F(0)$ to $L$ retains at least one singular value bounded below by the codimension estimate in Section~\ref{sec:orbit}. Use one derivative of $C$ along $L$ together with the transverse coordinate of $B$. When $L=E$, take the two input and output coordinates of a nonsingular two-dimensional block in singular frames of $D^2F(0)$. On the slice the derivative differs from a fixed invertible matrix $S$ by $O(1/Q)$. Integrating along a segment, we bound the distance between the selected outputs from below by $(\smin(S)-C/Q)|t-t'|$.

For these ranks, $Z_K\gtrsim_\sigma |B|+|C|$ by \eqref{Znorm}. Hence for $0<a'<2$,
\[
 \int Z_K^{-a'}\dif t\ls_{\sigma,a'}1+\sum_{h\ge0}2^{ha'}2^{-2h}\ls_{\sigma,a'}1.
\]
For $r=1$ and $j=p,p+1$ use the first moment, $a'=1$. Choose $a'>a$ in the indicated range. With $D_1'=\{Y\le K^{-1/2}\}$, H\"older's inequality yields
\[
 \int Z_K^{-a}\dif t\le
 |D_1'|^{1-a/a'}\left(\int Z_K^{-a'}\dif t\right)^{a/a'}
       +C_\sigma K^{-a/2}
 \ls_{\sigma,a} K^{-(1-a/a')/4}+K^{-a/2}.
\]
This proves \eqref{zmoment}.
\end{proof}

\subsection{Sublattice heights}

To prove \eqref{hmean}, we must take the maximum over sublattices before integrating. We weight the ranks so that two different subspaces of the same rank cannot both be close to this maximum. Let $H_0=\htg(\mathcal A)$, choose a concave sequence with $\mu_0=\mu_m=0$ and $\mu_j>0$ for $0<j<m$, and put $p_j=1/\mu_j$ for these ranks, $p_+=\max_j p_j$. For $D_1>1$ and $\mathcal B=G_Q U_x\mathcal A$ define
\[
 \eta_j=D_1^{-j(m-j)},\quad
 g_U(\mathcal B)=(\eta_j\alpha_U(\mathcal B)/H_0)^{p_j},\quad
 \mathcal G(\mathcal B)=\max(1,\max_{0<\dim U<m}g_U(\mathcal B)).
\]
Here $j=\dim U$. At ranks $0,m$ the covolume is unchanged, so $\alpha_U/H_0\le\eta_j^{-1}\mathcal G^{\mu_j}$ at all ranks. If $g_U\ge a\mathcal G$, $0<a\le1$, then $\alpha_U\ge a^{\mu_j}\alpha_j$. Lemma~\ref{basis} bounds the number of such spaces at each rank by $Ca^{-C_1}$. If two distinct spaces $U,V$ qualify at rank $j$, put $h=j-\dim(U\cap V)$. By \eqref{covprod} and concavity,
\begin{equation}\label{candidates}
 a^{2\mu_j}
 \le\frac{\eta_j^2}{\eta_{j-h}\eta_{j+h}}
       \mathcal G^{\mu_{j-h}+\mu_{j+h}-2\mu_j}
 \le D_1^{-2h^2}.
\end{equation}
Thus at most one space qualifies at each rank if $D_1>a^{-\max_j\mu_j}$.

Fix positive integers $K\ge2$, $Q_b\ge1$ and write
\[
 Q_i=Q_bK^i,\qquad \mathcal B_i(x)=G_{Q_i}U_x\mathcal A,\qquad
 \mathcal G_i(x)=\mathcal G(\mathcal B_i(x)),\qquad J_i=\int\mathcal G_i(x)\dif x .
\]
Index spaces by their preimages in $\mathcal A$. On a cube $C_i$ of side $1/Q_i$ with centre $x_0$, put $x=x_0+t/Q_i$. By \eqref{Tt}, for $l\ge0$,
\begin{align}
 \mathcal B_{i+l}(x)&=G_{K^l}T_t\mathcal B_i(x_0),\nonumber\\
 \frac1{|C_i|}\int_{C_i}g_U(\mathcal B_{i+l}(x))\dif x
 &=g_U(\mathcal B_i(x_0))\int_{[-1/2,1/2]^p}Z_{K^l}(t)^{-p_j}\dif t .
 \label{tile}
\end{align}
The unit vector used for $Z_{K^l}$ is the normalized exterior product at the centre at scale $i$. For $l=0$ the height of every space, and hence $\mathcal G_i$, is comparable throughout the cube to its centre value, with constants independent of $D_1,K,Q_b$.

For the graph bound choose $\mu_j=1$ at the intermediate ranks if $r=3$. If $r=1$, let
\[
 \zeta=\frac1{10m},\qquad
 \mu_j=1+\zeta/4-\zeta(p-j)_+\qquad (1\le j\le p+1).
\]
These sequences are concave. In the second case $1<p_j<3/2$ for $j\le p-1$ and $0<p_j<1$ for $j=p,p+1$. Thus \eqref{zmoment} applies at every rank. We prove $\sup_i J_i\ls1$.

Fix a final index $N'\ge1$. At each $x$ with $\mathcal G_{N'}(x)>1$ choose a maximizing subspace, breaking ties by a fixed enumeration. Let $W_i$ denote the exterior product of a basis of the corresponding sublattice at scale $i$. Since $W_{i+1}=(\bigwedge^jG_K)W_i$, the $D$ component contracts by $K^{-1}$ and the other components do not decrease in norm.

Group points by the last $i<N'$ with $|DW_i|\ge|W_i|/2$. If none exists the final maximum is at most $2^{p_+}\mathcal G_0$. Otherwise put $l=N'-i$. When $l>1$ the test fails at $i+1$, so $|W_{N'}|\ge |W_{i+1}|/2\ge|W_i|/(2K)$. For $l=1$ the same bound holds directly. Consequently $g_U(\mathcal B_{N'}(x))\le(2K)^{p_+}g_U(\mathcal B_i(x))$. At the centre of the cube of scale $i$, $|DW_i|\ge\sigma|W_i|$ for a fixed $\sigma>0$, since $T_t$ preserves the $D$ component and has bounded norm on the unit cube. Fix $Q_b$ large enough for Lemma~\ref{singlew} with this $\sigma$.

Put $a_l=K^{-p_+-1-\tau l}$ with $\tau>0$. On this group a space below $a_l\mathcal G_i(x_0)$ at the centre contributes at most $CK^{p_+}a_l\mathcal G_i(x_0)$ to the maximum. For each remaining space that occurs on the group in $C_i$, the centre test permits \eqref{zmoment}. Thus
\[
 \frac1{|C_i|}\int_{C_i} g_U(\mathcal B_{N'}(x))\dif x
   \le C K^{-\delta l} g_U(\mathcal B_i(x_0))
   \le C K^{-\delta l}\mathcal G_i(x_0).
\]
Here $\delta>0$ is common to all ranks. Fix $l_0$ and take $D_1>a_{l_0}^{-\max\mu_j}$. For $l\le l_0$, \eqref{candidates} permits at most one such space per rank. For $l>l_0$, Lemma~\ref{basis} bounds their number by $Ca_l^{-C_1}$. Integrating over the cubes and summing the disjoint groups yields
\[
 J_{N'}\le C J_0+\sum_{l=1}^{N'} C
 \left(K^{p_+}a_l+K^{-\delta l}
    \begin{cases}1,&l\le l_0,\\a_l^{-C_1},&l>l_0\end{cases}\right)J_{N'-l}.
\]
Choose $\tau C_1<\delta/2$ and $l_0>2((p_++1)C_1+1)/\delta$. The sum of the recursion coefficients is at most
\[
 C\left(\frac{K^{-1-\tau}}{1-K^{-\tau}}
       +\frac{K^{-\delta}}{1-K^{-\delta}}
       +\frac{K^{(p_++1)C_1-\delta(l_0+1)/2}}{1-K^{-\delta/2}}\right)<\tfrac12
\]
for large fixed $K$, followed by the choice of $D_1$. Hence
\[
 J_{N'}\le C J_0+\tfrac12\max_{i<N'}J_i,\qquad
 \sup_i J_i\le(2C+1)J_0\ls1.
\]
The last estimate uses $\alpha_j(\mathcal B_0)\ls_{Q_b}H_0$. This proves the required first moment bound on $\alpha_j$ whenever $\mu_j\le1$, since $\alpha_j\le H_0\eta_j^{-1}\mathcal G_i$.

For $r=1$ we must still integrate $\alpha_j$ at $j=p,p+1$. At each scale choose a maximizing space $U_i$ for that rank. At a change $U_i\ne U_{i-1}$, individual heights change by a factor between $K^{-1}$ and $K$, so
\begin{align*}
 \alpha_{U_{i-1}}(\mathcal B_i)&\ge K^{-1}\alpha_j(\mathcal B_{i-1})
                              \ge K^{-2}\alpha_j(\mathcal B_i),\\
 \alpha_j(\mathcal B_i)^2 &\le K^2\alpha_{j-h}(\mathcal B_i)\alpha_{j+h}(\mathcal B_i)
 \ls H_0^2\mathcal G_i^{\mu_{j-h}+\mu_{j+h}}
 \le C H_0^2\mathcal G_i^2 .
\end{align*}
Here $h=j-\dim(U_i\cap U_{i-1})$, and we used \eqref{covprod}. Either $j+h=m$, or $j=p$, $h=1$ and $\mu_{p-1}+\mu_{p+1}=2-\zeta/2$.

Group points by the last change $i\le N'$, using $i=0$ if there is none. At $i=0$ the same upper bound holds by the bound on the initial lattice. On a cube $C_i$ meeting this group $E_i$ we have $\alpha_j(\mathcal B_i(x_0))\ls H_0\mathcal G_i(x_0)$ by comparability. Every final maximizer on $C_i\cap E_i$ already maximizes at scale $i$ there. Its height at the centre at that scale is at least a fixed fraction of the maximum of the same rank. There are only boundedly many such spaces by Lemma~\ref{basis}. Extend their integrals to the whole cube and apply the first moment in Lemma~\ref{singlew} as in \eqref{tile}, with exponent one. Then
\begin{align*}
 \int_{E_i\cap C_i}\alpha_j(\mathcal B_{N'}(x))\dif x
 &\ls |C_i|\alpha_j(\mathcal B_i(x_0))\ls H_0\int_{C_i}\mathcal G_i(x)\dif x,\\
 \int\alpha_j(\mathcal B_{N'}(x))\dif x
 &\ls H_0\sum_{i=0}^{N'}J_i\ls H_0(1+N') .
\end{align*}
Since $N'\ls1+\log Q_{N'}$ and the exterior norms of $G_t$ are bounded for $1\le t\le K$, this proves \eqref{hmean} for every $N\ge Q_b$. Bounded scales follow from the definition of height. This completes Proposition~\ref{graph}.

\section{Single resonances}\label{app:single}

To prove Lemma~\ref{singlect} we must count directions $e$ for which $|e^\tr A(y)e|\ls\sqrt\eps$. The frequency $y$ itself varies with $e$ in the integral. We choose coordinates in which some variations of $e$ leave $y$ fixed. Along these directions the expression is quadratic, so we can use the singular value bounds of Section~\ref{sec:orbit}. Throughout this appendix $\zeta$ in \eqref{chart} is fixed.

\subsection{The frequency slice}

Group the terms of \eqref{twostrips} into dyadic ranges $N\le |k|<2N$, $|t|\asymp T$ with $t=e_i\cdot y$, and $|\Pi_{e_i^\perp}e|\asymp\sigma$, where $i$ attains the maximum. For $\kappa$ parallel to $e$ with $|\kappa|\asymp1$, choose $b$ in a fixed orthonormal basis of $e_i^\perp$ with $|\kappa\cdot b|\gtrsim\sigma$. Write
\begin{equation}\label{slicey}
 y_0=Y_0+\lambda b,\quad Y_0=Y+t e_i,\quad
 Y\perp e_i,b,\qquad \lambda=-\frac{\kappa\cdot Y_0}{\kappa\cdot b},
 \qquad y=y_0+\beta b .
\end{equation}
Thus $\kappa\cdot y_0=0$, $|Y|+|\lambda|\ls1$, and
\[
       |\beta|\ls\eps e^{-c_2|i|}/T,\qquad
       |\kappa^\tr A(y)\kappa|\ls\sqrt\eps .
\]
By \eqref{comp} and \eqref{good}, there are $O(\LL)$ choices of $T$. The volume element for fixed $k$ is $\dif t\,\dif Y\,\dif\beta$, and
\[
 \int_{|Y|\le C}\int_{|t|\asymp T}
      \int_{|\beta|\le C\eps e^{-c_2|i|}/T}
              \dif\beta\dif t\dif Y\ls \eps e^{-c_2|i|}.
\]
It therefore suffices to bound the count at fixed $Y,t,\beta$ and sum over $\sigma,N$. Integration and summation in $i,T$ then cost $O(\eps\LL)$, since $e^{-c_2|i|}$ absorbs any fixed power of $|i|$.

\begin{proof}[Proof of Lemma~\ref{singlect} for $k_0=3,4$]
Take $\kappa=k/N$ and keep $r=\kappa\cdot y$ fixed in place of $\beta$. The change costs $O(\sigma^{-1})$, cancelled by the factor $\sigma$ in $|r|\ls\eps e^{-c_2|i|}\sigma/T$. For fixed $Y,t,r$ put
\[
 y(\kappa)=Y_0+b\,\frac{r-\kappa\cdot Y_0}{\kappa\cdot b},\qquad
 G(\kappa)=\kappa^\tr A(y(\kappa))\kappa .
\]
If $v\perp y(\kappa)$, then $(\kappa+hv)\cdot y(\kappa)=r$ for all small $h$. By uniqueness of the coefficient of $b$,
\[
 y(\kappa+hv)=y(\kappa),\qquad D_v^2G=2v^\tr A(y(\kappa))v,\qquad
 \|D^2G(\kappa)\|\ge2\|A(y(\kappa))[y(\kappa)^\perp]\|\gtrsim1
\]
by the codimension-one bound (using all directions if $y=0$). From a fixed finite set of primitive integer directions choose $a$ transverse to $i$ with $|D_a^2G|\gtrsim1$. Indeed a normalized symmetric form is nonzero in some rational direction in the open cone away from a prescribed axis. Compactness of the product of the two unit spheres makes the choice uniform.

Along a lattice line parallel to $a$ the candidate points lie in a segment of length $O(\sigma)$ since they are within $O(\sigma)$ of $\R i$. At each point $G$ is bounded and holomorphic on a complex disk of radius $c\sigma$, by the denominator bound and the fixed margin of the chart. A bounded number of quarter disks covers the candidates on the line. On each quarter disk Taylor expansion of $D_a^2G$, bounded by $C\sigma^{-2}$ on the half disk, through degree $C_1\log(2/\sigma)$ has error below one quarter of the derivative threshold. Indeed the Taylor remainder on the quarter disk after $j$ terms is at most $C\sigma^{-2}2^{-j}$. Cutting at the two half thresholds of the real Taylor polynomial covers the candidates by $O(\log(2/\sigma))$ intervals or points on which the second derivative has fixed sign and modulus bounded below. The condition $|G|\ls\sqrt\eps$ on such an interval leaves at most two intervals of total length $O(\eps^{1/4})$.

To count the lines, project the lattice along $a$. Before scaling, the projected lattice has fixed positive separation and the projected tube has length $O(N)$ and radius $O(N\sigma)$. Each qualifying interval contains $O(1+N\eps^{1/4})=O(1)$ grid points, since \eqref{rootM} and $q\ge2$ imply $N\le M\le\eps^{-1/4}$. As $\sigma\gtrsim1/(N|i|)$, the total count is at most
\[
 C N(1+N\sigma)^{d-2}\log(2/\sigma)
 \ls |i|^{d-2} \sigma^{d-2}\log(2/\sigma) N^{d-1}.
\]
The dyadic sum in $\sigma$ converges. Integration as in \eqref{slicey} and summation in $N$ prove the first line of \eqref{singlevol}.
\end{proof}

\subsection{Several nonzero curvatures}

For $k_0\ge5$ put $m=d-2$ and $j_0=k_0-2\ge3$. Take $k=a(1,p)$ with $a$ a component of maximum modulus, so $|a|\asymp N$ and $p$ lies in a bounded chart of dimension $m+1$. With $\kappa=(1,p)$ in \eqref{slicey} and $Y,t,\beta$ fixed, write
\begin{equation}\label{Qt}
 F(p)=\mathcal Q(p,\lambda(p)),\qquad
 \mathcal Q(p,\lambda)=\kappa^\tr A(Y_0+(\lambda+\beta)b)\kappa .
\end{equation}
In this chart $\kappa/|\kappa|$ lies within $O(\sigma)$ of $e_i$ or $-e_i$. Each choice restricts $p$ to diameter $O(\sigma)$ since the first component of $\kappa/|\kappa|$ is bounded below. We call the resulting rational points $p$ with $|F(p)|\ls\sqrt\eps$ candidates and count them with their denominators. By \eqref{rootM} and $q\ge2$, $\sqrt\eps\le N^{-2}$. For $\sigma<1/N$ each $a$ contributes $O(1)$ points and there are $O(\log(2+|i|))$ such scales. For $1/N\le\sigma\le C_1/\sqrt N$ the crude count sums to
\[
 \sum_\sigma CN^{m+2}\sigma^{m+1}\ls N^{m+2-(m+1)/2}\le N^m.
\]
We may assume $\sigma>C_1/\sqrt N$ and $N$ large.

A bar denotes deletion of the first component. Put $E_0=\overline{y_0}^{\,\perp}$, which has dimension $m$ since $t\ne0$ and $\kappa\cdot y_0=0$. For $v\in E_0$ and $p+v$ in the chart, \eqref{slicey} and \eqref{Qt} imply
\[
 (1,p+v)\cdot y_0=0,\qquad \lambda(p+v)=\lambda(p),\qquad
 F(p+v)=(1,p+v)^\tr A(y)(1,p+v).
\]
Here $(1,p+v)$ denotes a column. Thus $F$ is quadratic on $p+E_0$.

\begin{lemma}\label{smallg}
For $0<g\le1$ the candidates with $|\Pi_{E_0}\nabla F|\le Cg$ are covered by $O(g^{-(m+1-j_0)})$ balls of radius $Cg$. On any $m-1$ dimensional subspace of $E_0\cap\nabla F(p)^\perp$, the compression of $D^2F(p)$ has at least $k_0-4$ singular values bounded below.
\end{lemma}
\begin{proof}
Use $\kappa$ and an orthonormal frame of $\{0\}\times E_0$ as a basis of $y_0^\perp$. Its condition number is bounded by the first component of $\kappa$ and the bound on $|p|$. Let $U$ be the matrix of this frame with zero first coordinates and let $S=(\kappa,U)$. Then
\[
 S^\tr A(y)S=
 \begin{pmatrix}
 F & (\nabla F)^\tr\bar U/2\\
 \bar U^\tr\nabla F/2&\bar U^\tr D^2 F\,\bar U/2
 \end{pmatrix},
\]
where the bar deletes the first row. This follows by restricting the quadratic polynomial to $p+E_0$. Writing $C=\bar U^\tr D^2F\,\bar U/2$, we have
\[
 s_{j_0}(S^\tr A(y)S)\gtrsim1,\qquad
 \|S^\tr A(y)S-\diag(0,C)\|\ls N^{-2}+g ,
\]
where the singular values are in decreasing order. The first inequality follows from the codimension-one bound. For small $g$ and large $N$, $s_{j_0}(C)\gtrsim1$ by the second inequality. Since the sum of the squares of all $j_0$-minors is at least $(s_1(C)\cdots s_{j_0}(C))^2$, some such minor is bounded away from zero. On a fixed $\lambda$ plane the tangential gradient is affine. With coordinates $\xi,\xi'$ in the $j_0$ selected columns and the $m-j_0$ other columns, the selected rows take the form
\[
 |B\xi+B'\xi'+b'|\ls g,\qquad \|B^{-1}\|\ls1
 \quad\Longrightarrow\quad
 \xi=-B^{-1}(B'\xi'+b')+O(g).
\]
A mesh of size $g$ in $\xi'$ costs $O(g^{-(m-j_0)})$ balls. To make this uniform in $\lambda$, eliminate a largest coordinate of $\overline{y_0}/|y_0|$, using $|(y_0)_1|\le C|\overline{y_0}|$. The coefficients in these charts are Lipschitz in $(\lambda,y_0/|y_0|)$. The resulting curve has bounded length since $Y_0\perp b$, $t\ne0$, $|\lambda|\ls1$ and
\[
 \int_{-C}^C\left|\frac{\dd}{\dd\lambda}\frac{Y_0+\lambda b}{|Y_0+\lambda b|}\right|\dif\lambda
 =\int_{-C}^C\frac{|Y_0|}{|Y_0|^2+\lambda^2}\dif\lambda\le\pi .
\]
Partition the curve into $O(1/g)$ arcs of length at most $g$. For each minor and chart occurring on an arc, use the coefficients at one actual point. This changes the errors by $O(g)$ on the bounded box. For $g$ bounded below the cover is immediate.

For a subspace $S_1$ in the second assertion use $\kappa$ and $\{0\}\times S_1$ instead. They span a codimension-two space. The mixed row vanishes by tangency and the first entry is $O(N^{-2})$. The lower block is half the Hessian on $S_1$ and retains $k_0-4$ singular values by the codimension-two bound.
\end{proof}

\begin{lemma}\label{compressed}
At a candidate $p_0$ let $H$ multiply the $\overline{y_0(p_0)}$ direction by $\rho$ and fix its orthogonal complement. Put $\widetilde F(w)=F(p_0+Hw)$ and $G=|\nabla\widetilde F(0)|$. Use
\[
 \begin{array}{lll}
 |\nabla F(p_0)|\le1: & \rho=\sigma,& R=c_3\min(G,\sigma),\\
 g<|\nabla F(p_0)|\le2g,\quad g\ge1: & \rho=\sigma/(1+g),&R=c_3\sigma .
 \end{array}
\]
In the first case $G$ may be rounded down to a dyadic value when defining $R$. For $c_3$ small and $NR$ sufficiently large, the number of candidates in $p_0+HB(0,R)$ is
\begin{equation}\label{compcount}
 \ls N^m R^{m-1}(1+\log N)^{\ind_{\{5\le k_0\le6\}}}.
\end{equation}
\end{lemma}
\begin{proof}
In the first line put $g=0$ for the following upper estimates. With subscript zero denoting the centre, the quotient in \eqref{slicey} yields
\begin{align*}
 \lambda(p_0+Hw)-\lambda_0
   &=-\frac{\overline{y_0(p_0)}\cdot Hw}{\kappa_0\cdot b+\bar b\cdot Hw},\\
 \nabla F&=\nabla_p\mathcal Q-
        \mathcal Q_\lambda\overline{y_0}/(\kappa\cdot b),\\
 \|D_w^j\lambda\|&\ls |\overline{y_0(p_0)}|\rho/\sigma^j\quad (1\le j\le3),\\
 |\mathcal Q_\lambda|\,|\overline{y_0(p_0)}|/\sigma&\ls1+g .
\end{align*}
For the last inequality use the gradient formula at the centre. On $|w|\le5R$, $p$ and $\lambda$ change by $O(R)$, so the additional term is $O(R/\sigma)$. For $L(w)=(p_0+Hw,\lambda(p_0+Hw))$ we have $\|DL\|\ls1$ and
\begin{align*}
 \|D^2\widetilde F\|&\le\|D^2\mathcal Q\|\|DL\|^2
      +|\mathcal Q_\lambda|\|D^2_w\lambda\|
       \ls1+(1+g)\rho/\sigma\ls1,\\
 \|D^3\widetilde F\|&\ls
       1+\|D^2_w\lambda\|+|\mathcal Q_\lambda|\|D_w^3\lambda\|
       \ls1+\rho/\sigma^2+(1+g)\rho/\sigma^2\ls1/\sigma .
\end{align*}
In the second case $G\ge\rho g\ge\sigma/2$. In both cases $R/(2c_3)\le G\ls1$, where the upper bound follows from the gradient formula and the compression by $\rho$. Use $\nabla\widetilde F(0)/G$ as vertical axis and write $w=(X,z)$. For $|X|\le2R$ and $|z|\le R$,
\[
 \partial_z\widetilde F=G+O(R)\ge G/2,\qquad
 \widetilde F(X,\pm R)=\pm GR+O(R^2+N^{-2}).
\]
Taking $c_3$ small and $NR$ large ensures opposite signs. Thus $\widetilde F=0$ is a graph $z=f(X)$ and
\begin{align*}
 |z-f(X)|&\ls(G N^2)^{-1}\quad\text{at candidates},\\
 \|Df\|&\ls1,\qquad \|D^2 f\|\ls1/G,\qquad
 \|D^3 f\|\ls 1/(\sigma G)+1/G^2 .
\end{align*}
Write $\iota(X)=(X,f(X))$. From $\widetilde F\circ\iota=0$ we obtain $Df=-D_X\widetilde F/\partial_z\widetilde F$. At orders two and three, for $a=D\iota\,\xi$ and $b=D^2\iota[\xi,\xi]$,
\begin{align*}
 \partial_z\widetilde F\,D^2 f[\xi,\xi]&=-D^2\widetilde F[a,a],\\
 \partial_z\widetilde F\,D^3 f[\xi,\xi,\xi]&=-D^3\widetilde F[a,a,a]-3D^2\widetilde F[a,b] .
\end{align*}
On $E_0$ the map $H$ is the identity. By Lemma~\ref{smallg}, on a subspace of the horizontal space of dimension $m-1$, the Hessian of $\widetilde F$ at zero has at least $k_0-4$ singular values bounded below. Moreover
\[
 |f(0)|\ls (GN^2)^{-1},\qquad |Df(0)|\ls(GN)^{-2},\qquad
 \|D^2\widetilde F(0,f(0))-D^2\widetilde F(0)\|\ls(\sigma G N^2)^{-1}.
\]
Since $G,\sigma\gtrsim R$, the second derivative identity implies, with $D_X^2$ the horizontal Hessian,
\[
 \|G D^2f(0)+D_X^2\widetilde F(0)\|
 \ls (GN)^{-2}+(\sigma G N^2)^{-1}\ls(NR)^{-2}.
\]
Thus $G D^2 f(0)$ has at least $k_0-4$ singular values bounded below. The bound persists since $G\|D^2 f(X)-D^2 f(0)\|\ls R/\sigma+R/G\ls c_3$.

Shear $(a,ap)$ by subtracting $ap_0$ from its last coordinates. Apply $H^{-1}$ in these coordinates and rotate to $(a,aX,az)$. Finally use
\[
 (a,aX,az)\longmapsto
    (Ra,aX,(G/R)a(z-f(0)-Df(0)X)).
\]
Let $\widehat{\mathcal A}$ be the image of $\Z^d$ under these operations. The shears and their inverses are bounded, $H^{-1}$ expands, and $G/R\gtrsim1$. Only the factor $R$ can contract. The least expansion in every exterior degree is therefore $\gtrsim R$, whence $\htg(\widehat{\mathcal A})\ls1/R$. The normalized graph satisfies
\[
 \widehat f(X)=\frac{G}{R^2}(f(RX)-f(0)-R Df(0)X),\quad
 D^2\widehat f=G D^2 f(RX),\quad
 \|D^3\widehat f\|\ls R/\sigma+R/G\ls1 .
\]
Since $\widehat f(0)=0$ and $D\widehat f(0)=0$, its $C^3$ norm is bounded. The new denominator has modulus $|Ra|\asymp NR$, and the vertical error is at most $CG(GN^2)^{-1}/R^2=C(NR)^{-2}$. Cover the unit horizontal ball by finitely many cubes whose doubles lie in the larger graph domain. Apply Proposition~\ref{graph} with lattice $\widehat{\mathcal A}$, parameter dimension $m$, scale $NR$ and $r=1$ for $k_0=5,6$ or $r=3$ for $k_0\ge7$. The resulting count is at most
\[
 C R^{-1}(NR)^m(1+\log(NR))^{\ind_{\{5\le k_0\le6\}}}
 \ls N^mR^{m-1}(1+\log N)^{\ind_{\{5\le k_0\le6\}}},
\]
as required.
\end{proof}

\begin{proof}[Completion of the proof of Lemma~\ref{singlect}]
In the first case of Lemma~\ref{compressed}, $|\Pi_{E_0}\nabla F|\le G$ since $H$ fixes $E_0$. For $G<C_2/N$, Lemma~\ref{smallg} covers the centres by $O(N^{m+1-j_0})$ balls of radius $C/N$. There are $O(1)$ numerators per ball and denominator. Since $j_0\ge3$, the count after summing the angular scales is
\[
 O\bigl(N^{m+1-j_0}N\log(2N)\bigr)=O(N^m).
\]
For the other groups take $C_1,C_2$ large enough for Lemma~\ref{compressed}.

Within a group of fixed $\rho,R$ let $V$ denote the volume of the union of the boxes. A maximal disjoint subfamily of sufficiently reduced boxes covers the centres after enlargement to the original size. At a common point $|\lambda-\lambda_0|\ls|\overline{y_0(p_0)}|\rho R/\sigma$ by Lemma~\ref{compressed}. Thus the unit short axes $v_1,v_2$ satisfy $|v_1-v_2|\ls\rho R/\sigma\ls\rho$. For $H_j=\Id-(1-\rho)v_jv_j^\tr$,
\[
 \|H_1^{-1}H_2\|\le1+\rho^{-1}\|H_2-H_1\|
         \le1+2\rho^{-1}|v_1-v_2|\ls1 .
\]
Interchange the indices for the reverse bound. If two boxes reduced by a factor $\delta$ intersect, their centres differ by at most $(1+\|H_1^{-1}H_2\|)\delta R$ in the coordinates of the first. For small fixed $\delta$, the original boxes thus cover all centres. Each reduced box has volume $\gtrsim\rho R^{m+1}$. By \eqref{compcount}, after removing $N^m(1+\log N)^{\ind_{\{5\le k_0\le6\}}}$ we must sum at most
\begin{equation}\label{group}
                  C\,\frac{V}{\rho R^{m+1}}R^{m-1}=C\,\frac{V}{\rho R^2}.
\end{equation}

On the first line of Lemma~\ref{compressed} group all $G\ge\sigma$ together. Then $V\ls\sigma^{m+1}$, so \eqref{group} is $O(\sigma^{m-2})$. On the dyadic groups $G\asymp g<\sigma$, Lemma~\ref{smallg} also implies $V\ls g^{j_0}$ since $H$ fixes $E_0$. Splitting at $g=\sigma^{(m+1)/j_0}$ yields
\[
 \sum_{g<\sigma}\min\{\sigma^m/g^2,g^{j_0-2}/\sigma\}
 \ls \sigma^{(m+1)(1-2/j_0)-1}.
\]
The exponent is at least $j_0-2-2/j_0>0$.

In the second case $1\le g\ls1/\sigma$. Throughout a box $|F|\ls N^{-2}+GR+R^2\ls\sigma$. In the quotient formula for $\nabla F$, the numerator changes by $O(c_3\sigma)$ and the denominator by a relative $O(c_3)$. Hence $|\nabla F-\nabla F(p_0)|\ls c_3(1+g)$, so $|\nabla F|\gtrsim g$. In a small $c\sigma$-neighbourhood the quotient rule yields $\|D^2F\|\ls\sigma^{-2}$. Subdivide the $O(\sigma)$ region into cubes of side $h=c_4 g\sigma^2$. On each cube meeting the group, one partial derivative has fixed sign and modulus at least $cg$. The length along that axis is bounded by $C\min(h,\sigma/g)$. Summing the slices over $O((\sigma/h)^{m+1})$ cubes, we obtain
\begin{align*}
 V&\ls(\sigma/h)^{m+1}h^m\min(h,\sigma/g)\ls\sigma^{m+1}\min\{1,1/(\sigma g^2)\},\\
  \sum_{g\ge1} V/(\rho R^2)
     &\ls\sum_{g\ge1}\sigma^{m-2}g\min\{1,1/(\sigma g^2)\}
    \ls\sigma^{m-5/2}.
\end{align*}
Here the sum is dyadic, split at $\sigma^{-1/2}$. All powers of $\sigma$ are positive. Summation and integration in \eqref{slicey} prove the second line of \eqref{singlevol}.
\end{proof}

\section{The remaining ranks}\label{app:middle}

We prove Lemma~\ref{middle}. In this appendix $n=d$, $A(y)$ is uniformly invertible, $P_*=\eps^{1/2+\eta}$ and
\[
 M\asymp\eps^{-1/4}\LL^{-1/2}\quad(d=3),\qquad
 M\asymp\eps^{-1/6}\LL^{-2/3}\quad(d=5).
\]
We treat hyperplanes together. At the two intermediate ranks the error from replacing a discrete sum by an integral depends on which low-mode projection is small. We keep those projections as integration variables.

\subsection{Hyperplanes}

Let $r=d-1$. The normal line $Z$ has a primitive integer generator $a$ with $|a|\le H=M^r$, by taking the exterior product of short generators. Put $\nu=a/|a|$, $z=t\nu$ and $l_j=e_{i_j}$ for the modes in \eqref{wedge}. On $|t|\ge c_0>0$ it suffices to integrate the reciprocal product. On a shell $|a|\asymp H'$ each integer $m_j=i_j\cdot a$ is nonzero, and these $r$ integers and one coordinate of $a$ determine $a$. Thus, with $D=1+\sum_j|i_j|$,
\begin{align*}
 \sum_{|a|\asymp H'}\prod_{j=1}^r|l_j\cdot\nu|^{-1}
 &\ls H'\prod_{j=1}^r\left(H'|i_j|
                 \sum_{1\le m\le C H'|i_j|}m^{-1}\right)
 \ls D^C(H')^d\LL^r .
\end{align*}
Throughout, only terms with nonzero denominators are counted. The resulting volume is $O(\eps^r H^d\LL^r)=O(\sqrt\eps)$, since
\begin{equation}\label{hcost}
 \frac{\eps^{d-1}H^d}{\sqrt\eps}
 \ls\begin{cases}\LL^{-3},&d=3,\\
                 \eps^{1/6}\LL^{-40/3},&d=5.\end{cases}
\end{equation}

For $|t|<c_0$, take the frequency charts near preimages of zero. There are finitely many such points in $K$ by local invertibility and compactness, and points outside their neighbourhoods have frequency bounded away from zero. Use dyadic layers
\[
 z=\rho v,\quad |v|\asymp1,\qquad
 |l_j\cdot v|\asymp w_j,\quad w_1\le\cdots\le w_r,\qquad
 D_w=\prod_j w_j .
\]
For small $|t|$, \eqref{comp} implies $|y|\asymp|z|$ since $R\le u/D_0\le|y|/D_0$. Complete the $r$ modes to a basis by a coordinate vector. The mode attaining $u$ is independent of at least one of the first two modes. Complete that pair by $d-2$ coordinate vectors. Applying \eqref{good} to both bases yields
\begin{equation}\label{weightsZ}
 \rho^d D_w\gtrsim P_*,\qquad u\rho^{d-1}w_2\gtrsim P_*,
 \qquad \rho\gtrsim\eps^{1/(2d)+\eta/d}.
\end{equation}
Expansion in the last cofactor in a frame with last vector $v/|v|$ implies
\begin{align*}
 \det A(z)[V]&=\det A(z)\,F(v)/|v|^2,\qquad
                   F(v)=v^\tr A(\rho v)^{-1}v,\\
 |F(v)|&\ls(\eps/u)^{3/5}
 \ls\eps^{3/10-\eta}\rho^{3(d-1)/5}w_2^{3/5}=:\delta
\end{align*}
by \eqref{detband} and \eqref{weightsZ}. The implicit constant can be incorporated in $\delta$.

Thicken each $a$ on the shell $H'$ by a ball of radius $1/4$. The direction changes by $O(1/H')$. The upper widths are enlarged by a factor at most $CD$, since $w_j\gtrsim1/(|i_j|H')$. The new bound for $|F|$ is $C(\delta+1/H')$. Integration over these disjoint balls costs $C(H')^d$ by polar coordinates. Integration in the direction and in $t/\rho$ yields Lebesgue measure on a fixed annulus up to bounded factors.

For the sublevel estimate approximate $F$ in $C^2$ by a polynomial $F_0$ on a fixed box containing the annulus. Take $c_0$ small enough that $A(\rho v)^{-1}$ is analytic on the doubled complex box. Cauchy's estimates for the Taylor polynomial of degree $m=\lceil C_1\LL\rceil$ yield
\[
 \|F-F_0\|_{C^2}\ls\sum_{j>m}(j+1)^{d+2}2^{-j}\ls 2^{-m/2}\le\eps^{20},
 \qquad D^2 F_0=2A(0)^{-1}+O(\rho+\eps^{20}).
\]
Thus all singular values of $D^2 F_0$ are bounded below.

Use $a_j'=l_j\cdot v/w_j$ for $1\le j\le r$ and a complementary original coordinate. Write $v=T a'$, so $D_w\ls|\det T|\ls D^C D_w$ by a nonzero integer minor. With $S=D^2 F_0(v)$,
\begin{align*}
 \|T^\tr S T\|^d &\ge|\det(T^\tr S T)|\gtrsim D_w^2,\\
 \|T^\tr S T\|&\gtrsim w_2^2 .
\end{align*}
For the second line take a unit vector $v_0\in l_1^\perp$ with $|v_0^\tr S v_0|\gtrsim1$. Such a vector exists by the codimension-one compression bound of Section~\ref{sec:orbit}. Since $(T^{-1}v_0)_1=0$, $|T^{-1}v_0|\ls w_2^{-1}$. Evaluating the form on $T^{-1}v_0$ proves the claim.

By polarization one of the coordinate directions or the sums of two such directions detects at least a fixed fraction of the norm. On each line in that direction cut at the two signed thresholds for the second derivative and at the box boundary. There are $O(\LL)$ intervals since the derivative is polynomial. On intervals where $|f''|\ge b>0$, monotonicity of $f'$ and splitting at $|f'|=\sqrt{ab}$ yield
\[
 |\{|f|\le a,\ |f'|\le\sqrt{ab}\}|\le2\sqrt{a/b},\qquad
 |\{|f|\le a,\ |f'|>\sqrt{ab}\}|\le4\sqrt{a/b}.
\]
Here $f$ is the restriction of $F_0\circ T$ to the line. Integrating in the other coordinates and restoring the Jacobian bounds the allowed $v$-volume by
\[
 C D^C\LL D_w\sqrt{\delta+(H')^{-1}}\,
                   \min(D_w^{-1/d},w_2^{-1}).
\]
The error $\eps^{20}$ is absorbed by $(H')^{-1}$. The factor $D_w$ cancels the denominators. Summing $(H')^d$ and $(H')^{d-1/2}$ on dyadic shells, the bound per choice of $\rho,w_j$ in \eqref{wedge}, apart from $C D^C\LL$ and the exponential weight, becomes
\begin{equation}\label{hypervol}
 \eps^{d-1}H^d\,\rho^{2-d}
 \bigl(\sqrt\delta+H^{-1/2}\bigr)\min(D_w^{-1/d},w_2^{-1}).
\end{equation}
For the term containing $\sqrt\delta$ in \eqref{hypervol} use $\min(u,v)\le u^{7/10}v^{3/10}$. In both terms apply \eqref{weightsZ}, obtaining
\begin{align*}
 \rho^{2-d}\sqrt\delta\min(D_w^{-1/d},w_2^{-1})
     &\ls\eps^{3/20-7/(20d)-\eta}\rho^{(24-7d)/10},\\
 \rho^{2-d} H^{-1/2}D_w^{-1/d}
     &\ls H^{-1/2}\eps^{-1/(2d)-\eta/d}\rho^{3-d}.
\end{align*}
For $d=3$ the two right sides are $O(\eps^{1/30-\eta})$ and $O(\eps^{1/12-\eta/3}\LL^{1/2})$. For $d=5$ they are $O(\eps^{-3/100-2\eta})$ and $O(\eps^{1/30-\eta}\LL^{4/3})$. Applying \eqref{hcost} thus absorbs all $O(\LL^d)$ layers even after the extra factor $\LL$. This proves the bound for hyperplanes.

\subsection{Two counting estimates}

For the intermediate ranks we first integrate over real planes, then estimate the error in passing to integer columns.

\begin{lemma}\label{schur}
Let $1\le r<d$, $s'=d-r\ge2$, and let $A(z)$ be a measurable symmetric matrix with $\|A(z)\|+\|A(z)^{-1}\|\le C$ on a bounded Borel set $\Omega$. For $0<\kappa<\min(1,(s'-1)/2)$ and $t>0$,
\begin{equation}\label{realprob}
 \int_{\Gr(r,d)}\int_{\Omega\cap V^\perp}
      \ind_{\{|\det A(z)[V]|\le t\}}\dif z\dif V
 \ls_\kappa t^\kappa\int_\Omega |z|^{-r}\dif z .
\end{equation}
\end{lemma}
\begin{proof}
For fixed $z\ne0$ the conditional law of $V$ in \eqref{radial} is the invariant probability on $\Gr(r,z^\perp)$, by rotations fixing $z$. The compression to $z^\perp$ has at least $d-2$ singular values bounded below. Choose an orthonormal frame of $V$ successively, uniformly on the unit sphere of the remaining space. At each step write the current form $C$ in the frame beginning with the next vector $v$,
\[
 C=\begin{pmatrix}a&b^\tr\\b&D\end{pmatrix},\qquad
 a=v^\tr Cv,\qquad C'=D-bb^\tr/a .
\]
For $a\ne0$ put $Lw=w-v(v^\tr Cw)/a$ on $v^\perp$. Then
\[
 C'w=CLw\in v^\perp,\qquad |Lw|\ge|w|,\qquad
 \dim(L(v^\perp)\cap E)\ge\dim E-1
\]
for every subspace $E$ of the current space. Take $E$ to be the span of singular directions of $C$ with singular values at least a fixed $c>0$. On $L^{-1}(E)$ we have $|C'w|\ge c|Lw|\ge c|w|$. Thus each elimination loses at most one such direction. Before the last pivot at least $d-2-(r-1)=s'-1$ remain.

To bound the probability of $|a|\le u$, integrate on the annulus of radii one and two in the current space. Freeze all but one or two eigenvector coordinates. With one eigenvalue bounded away from zero the probability is at most $C\sqrt u$ by the shifted square estimate in Lemma~\ref{basic}. With two such eigenvalues $\lambda_1,\lambda_2$, rescale the two coordinates by $\sqrt{|\lambda_i|}$. For equal signs the region is an annulus of area $O(u)$. For opposite signs use the two factors of a difference of squares. With $R=C(1+\max_i|\lambda_i|)^{1/2}$ the area before dividing by $\sqrt{|\lambda_1\lambda_2|}$ is at most
\[
 C\int_0^{CR}\min(R,u/t)\dif t\ls u(1+\log(R^2/u)) .
\]
The rescaling factor absorbs $\log R$ uniformly. Thus the pivots are almost surely nonzero and, conditionally on all preceding choices, for $0<u<1/2$,
\[
 \PP(|a|\le u)\ls
 \begin{cases}
 \sqrt u,&s'=2,\\
 u(1+|\log u|),&s'\ge3 .
 \end{cases}
\]
Let $a_j$ denote pivot $j$ and condition on the preceding frame vectors. Denote this conditional law by $\PP_{j-1}$ and its expectation by $\EE_{j-1}$. Then
\begin{align*}
 \EE_{j-1}|a_j|^{-\kappa}
 &\le1+\kappa\int_0^1 u^{-1-\kappa}\PP_{j-1}(|a_j|\le u)\dif u
 \ls_\kappa1,\\
 \PP(|\det A(z)[V]|\le t)
 &=\PP\left(\prod_{j=1}^r|a_j|\le t\right)
 \le t^\kappa\EE\prod_{j=1}^r |a_j|^{-\kappa}\ls_\kappa t^\kappa.
\end{align*}
The last line uses the determinant identity for elimination followed by successive conditioning. Integrating in $z$ with \eqref{radial} proves \eqref{realprob}.
\end{proof}

\begin{lemma}\label{grid}
Let $S$ in a fixed closed box in $\R^m$ be specified by a bounded number of weak polynomial inequalities of degrees at most $D_0\ge1$. Let $\lambda_j$ be Lebesgue measure on the $j$th coordinate and let $\mu_j=h_j\sum_{k\in\Z}\delta_{kh_j}$, $0<h_j\le1$, where $\delta_t$ is point mass at $t$. Write $\pi_j$ for deletion of coordinate $j$. In any chosen coordinate order,
\begin{equation}\label{gridbound}
 \left|(\otimes_j\mu_j)(S)-|S|\right|
 \ls D_0 \sum_{j=1}^m h_j
     \bigl((\otimes_{i<j}\lambda_i)\otimes(\otimes_{i>j}\mu_i)\bigr)(\pi_j S).
\end{equation}
\end{lemma}
\begin{proof}
The set and its projections are compact. A nonempty section parallel to a coordinate axis consists of $O(D_0)$ intervals and points. Indeed each polynomial on the line is identically zero or has at most $D_0$ roots. For any interval $J$ with either choice of endpoints,
\[
 |h_j\#(h_j\Z\cap J)-|J||\le2h_j,\qquad
 \left|\int\ind_S\dif(\mu_j-\lambda_j)\right|
   \ls D_0h_j\ind_{\pi_j S}.
\]
Integrating the telescoping identity below against $\ind_S$ proves \eqref{gridbound}.
\[
 \bigotimes_{j=1}^m\mu_j-\bigotimes_{j=1}^m\lambda_j
 =\sum_{j=1}^m\left(\bigotimes_{i<j}\lambda_i\right)
 \otimes(\mu_j-\lambda_j)\otimes\left(\bigotimes_{i>j}\mu_i\right). \qedhere
\]
\end{proof}

\subsection{Rank two}

For the remaining ranks $r=2,3$ we have $d=5$. Put $\delta=C\eps^{3/10-\eta}$. By \eqref{detband} and $u\gtrsim P_*$,
\[
 |\det A(z)[V]|\ls(\eps/u)^{3/5}\ls\eps^{3/10-3\eta/5}\le\delta .
\]
Cover the compact frequency range by finitely many boxes on whose complex doubles $A$ is analytic. As for $F_0$ above, its Taylor polynomial of degree $O(\LL)$ has error at most $\eps^{20}$ on each box. With threshold $2\delta$ the polynomial determinant test includes the original set and implies $|\det A(z)[V]|\le3\delta$, since the determinant is Lipschitz on bounded matrices.

For the two-column matrices $X$ used below, put $P_X=X(X^\tr X)^{-1}X^\tr$. In an orthonormal frame adapted to $V\oplus V^\perp$, the matrix $\Id-\Pi_V+\Pi_V A\Pi_V$ has diagonal blocks $A[V]$ and $\Id$ and zero off-diagonal blocks. Hence
\begin{equation}\label{projectdet}
 \det A[V]=\det(\Id-\Pi_V+\Pi_V A\Pi_V),\qquad
 \Pi_V=\begin{cases}P_X,&V=\operatorname{im}X,\\
                      \Id-P_X,&V^\perp=\operatorname{im}X .
        \end{cases}
\end{equation}
The Gram determinant is bounded below since $\det(X^\tr X)\ge\smin(X)^4$. Conversely, an upper bound on $\|X\|$ and a positive lower bound on $\det(X^\tr X)$ bound $\smin(X)$ from below. Thus we may use closed polynomial inequalities for both constraints. Clearing denominators in \eqref{projectdet}, squaring them when necessary to preserve signs, leaves degree $O(\LL)$. We use closed boxes and closed dyadic layers throughout, enlarging them by fixed factors as needed.

First take $r=2$. Fix $i,j$ and $D,\Delta_V$ as in Lemma~\ref{pairbound}. For $\Delta_V=0$ the second term of \eqref{pairs}, divided by $\sqrt\eps$, is $O(\LL^C\eps^{1/12-\eta/2})$. For $0<\Delta_V<M^{-1}$, we have $0<|w(k_1)\wedge w(k_2)|\le CD^6 M$ by \eqref{projectpair}. By \eqref{invarea},
\begin{equation}\label{smallDelta}
 \sum_{0<\Delta_V<M^{-1}}\Delta_V^{-1}
 \ls D^6 M^6 (H^3\log(2H)+H^2 D^6 M)
 \ls D^C M^9\LL,\qquad H=CD^2M .
\end{equation}
In \eqref{invarea} the cutoff can always be reduced to $H^2$. Integration in the two projected forms costs a further factor $O(\LL^2)$.

On the remaining layers write $\Delta_V\asymp\Delta\ge c/M$, $r_i(z)\asymp w_1$ and $r_j(z)\asymp w_2$. As in \eqref{smearshell}, each plane has generators whose matrix divided by $M$ has bounded norm and least singular value bounded below. Denote it by $X$, with grid spacing $1/M$ in all ten entries. In $Z$ take coordinates $t_1=e_i\cdot z, t_2=e_j\cdot z, t_3=z_a$, choosing $a$ to maximize the absolute Jacobian. This Jacobian is comparable to $\Delta$ since the unit vector in $Z$ orthogonal to both projected modes has some coordinate of size at least $1/\sqrt5$. The solution of $X^\tr z=0$ with these three coordinates is rational in $X,t$. We may sum over the five choices of $a$ subject to the stated lower bound on the Jacobian.

For each fixed $t=(t_1,t_2,t_3)$ bound the inverse Jacobian by $C/\Delta$ before applying \eqref{gridbound}. This changes the Lebesgue term by a bounded factor when we undo the substitution. As in \eqref{smearshell}, Lebesgue measure on the bounded matrix box is dominated by a constant times Gaussian measure. Now $s'=5-2=3$, so $\kappa=3/4<1$ in Lemma~\ref{schur}. Since $A$ and its inverse are uniformly bounded, \eqref{realprob} yields
\begin{align*}
 \frac{C}{w_1w_2}\int_{\Gr(2,5)}
       \int_{Z\cap\Omega}\ind_{\{|\det A(z)[V]|\le3\delta\}}\dif z\dif V
 &\ls\frac{\delta^{3/4}}{w_1w_2}\int_\Omega |z|^{-2}\dif z
 \ls D^C\delta^{3/4}.
\end{align*}
Here $\Omega$ imposes both widths and the chart. For the last inequality use the two linear coordinates and $z'\in\spn(i,j)^\perp$, with $|e_i\wedge e_j|^{-1}\le D^2$ and $\int_{|z'|\le C}|z'|^{-2}\dif z'<\infty$ in dimension three.

To estimate a projection in \eqref{gridbound}, suppose the omitted entry is in row $a'$. Choose a matrix $R$ with two orthonormal rows perpendicular to $i,j$ and the $a'$th coordinate axis. Then $RX$ is independent of that entry and
\[
 |\det(RX)|\le|\Pi_{\spn(i,j)^\perp}X_1\wedge
                    \Pi_{\spn(i,j)^\perp}X_2|
 \ls D^2\Delta ,
\]
where $X_1,X_2$ are the columns. Replacing each remaining grid coordinate by its interval of length $1/M$ changes this determinant by $O(1/M)=O(\Delta)$. In the resulting Lebesgue integral the two columns of $RX$ range in bounded discs, with bounded density by orthogonal projection. For $a,b\in\R^2$,
\[
 \int_{|a|,|b|\le C}\ind_{\{|\det(a,b)|\le C D^2\Delta\}}\dif a\dif b
 \ls D^2\Delta\int_{|a|\le C}|a|^{-1}\dif a\ls D^2\Delta .
\]
Thus every mixed projection measure is $O(D^C\Delta)$. It cancels the factor $\Delta^{-1}$ from the inverse coordinate Jacobian. Since the $t$-box has volume $O(w_1w_2)$, the error per layer after division by $M^{10}$ is at most
\[
 \frac{C\LL}{M}\frac{1}{w_1 w_2\Delta}
 \int_{\substack{|t_j|\le 2w_j\ (j=1,2)\\|t_3|\le C}} D^C\Delta\dif t
 \ls D^C\LL/M .
\]

There are $O(\LL^3)$ layers. With \eqref{smallDelta} the total volume satisfies
\begin{align*}
 \mathcal V_2
 &\ls\eps^2\bigl(P_*^{-1/2}M^7\LL^C+
     M^9\LL^3+ M^{10}\LL^3(\delta^{3/4}+\LL/M)\bigr)\\
 &\ls\sqrt\eps\bigl(\eps^{1/12-\eta/2}\LL^C+
             \LL^{-2}+\eps^{7/120-3\eta/4}\bigr)
 \ls\sqrt\eps .
\end{align*}
Here $\eps^2 M^9\LL^4\ls\sqrt\eps\,\LL^{-2}$ and the polynomial factors in the low modes are summable against the exponential weights.

\subsection{Rank three}

Here $r=3$ and $Z=V^\perp$ is a rational plane. Write $p_V,p_Z$ for the exterior products of bases of $V\cap\Z^5,Z\cap\Z^5$, respectively. Both are primitive because each basis extends to a unimodular basis. The Hodge star maps the exterior line of $V$ to that of $Z$ and permutes integer coordinates up to signs. Using three independent generators of $V$ of length at most $M$, we obtain
\begin{equation}\label{dual}
 *p_V=\pm p_Z,\qquad
 \covol(Z\cap\Z^5)=|p_Z|=|p_V|=\covol(V\cap\Z^5)\le M^3 .
\end{equation}

By \eqref{dual} and Lemma~\ref{basis}, choose a basis of $Z\cap\Z^5$ with lengths in dyadic layers $1\le A_1\le A_2$, $A_1 A_2\ls M^3$. Add an integer multiple of the shorter vector to the longer, with multiplier of modulus at most $cA_2/A_1$. The scaled matrices $X$ obtained by dividing the two columns by $A_1,A_2$ have bounded norms and
\[
 \sqrt{\det(X^\tr X)}=\frac{\covol(Z\cap\Z^5)}{A_1A_2}\asymp1 .
\]
As each lattice contributes at least $c'A_2/A_1$ bases, the two five-dimensional grids of spacings $1/A_1$ and $1/A_2$ contribute, up to a fixed factor,
\begin{equation}\label{lengths}
                      (A_1 A_2)^5 A_1/A_2 .
\end{equation}

Fix three independent low modes $i_j$, put $D=1+\sum_j|i_j|$, $l_j=e_{i_j}$ and use dyadic layers
\[
 z=\rho\nu,\quad \nu=X\lambda,\quad |\nu|\asymp|\lambda|\asymp1,
 \qquad |l_j\cdot\nu|\asymp w_j,\quad w_1\le w_2\le w_3 .
\]
Permute the modes to order the widths. Completing them by two coordinate vectors in \eqref{good} and using \eqref{comp} yields $P_*\ls\rho^5 w_1w_2w_3\ls\rho^5$. Thus by \eqref{prodcut},
\begin{equation}\label{triplewidth}
 \rho\gtrsim P_*^{1/5},\qquad
 \rho w_2\gtrsim\sqrt{b_{i_1i_2}},\qquad
 \rho w_2w_3\gtrsim P_*^{2/3}.
\end{equation}
Indeed $\rho\ls1$ and
\[
 \rho^2 w_2w_3\ge(\rho^3w_1w_2w_3)^{2/3}\gtrsim P_*^{2/3},
 \qquad (\rho w_2)^2\ge\rho^2 w_1w_2\gtrsim b_{i_1i_2}.
\]
Since $\dif z=\rho^2\sqrt{\det(X^\tr X)}\dif\lambda\asymp\rho^2\dif\lambda$, dividing by the three denominators in \eqref{wedge} leaves the factor $C/(\rho w_1w_2w_3)$.

Use $l_1,l_2,l_3$ and two coordinate forms as rows of an invertible linear map $R$ on $\R^5$. By an integer minor $\|R^{-1}\|\ls D^3$. Put $Y=RX$ and denote the rows by $Y_j$. In column $\alpha$ the first three entries of $Y$ belong to grids of spacings $1/(A_\alpha|i_j|)$ and the remaining entries to grids of spacing $1/A_\alpha$. Extending to this full rectangular grid costs a factor at most $D^C$ in \eqref{lengths}. The widths are now $|Y_j\lambda|\asymp w_j$ for $1\le j\le3$.

Group the first row by $\max_\alpha|Y_{1\alpha}|\asymp\tau$, and choose an entry attaining the maximum, say in column $\alpha$. Writing $\beta$ for the other column, change the two parameters to $t=Y_1\lambda$ and $\lambda_\beta$. Thus
\begin{equation}\label{trichange}
 \lambda_\alpha=\frac{t-Y_{1\beta}\lambda_\beta}{Y_{1\alpha}},\qquad
 \dif\lambda=|Y_{1\alpha}|^{-1}\dif t\dif\lambda_\beta,\qquad
 |t|\asymp w_1,\quad |\lambda_\beta|\ls1 .
\end{equation}
The nonzero row satisfies $\tau\gtrsim1/(D A_2)$, so there are $O(\LL)$ layers for $\tau$. Using the first width as a parameter prevents a loss of $1/w_1$ in the grid error.

We apply Lemma~\ref{grid} for each fixed $t,\lambda_\beta$, using the bound $C/\tau$ for the Jacobian. The constraints include the bounds on $X,\lambda$, the widths, the bounds on $Y_1$, the frequency box and the polynomial determinant test from the preceding subsection. By \eqref{trichange} and \eqref{projectdet} their degrees are $O(\LL)$. In the Lebesgue term restore the original variables. The Jacobian used in place of the exact one differs by a bounded factor. Lebesgue measure on the $X$-box is again dominated by a constant times Gaussian measure. Here $s'=5-3=2$, so $\kappa=2/5<1/2$ in Lemma~\ref{schur}. The form $A(\rho\nu)$ and its inverse are uniformly bounded on the part of $|\nu|\asymp1$ under consideration. Hence \eqref{realprob} yields
\[
 \frac{C D^C}{w_1w_2w_3}
 \int_{\Gr(3,5)}\int_{V^\perp\cap\Omega}
  \ind_{\{|\det A(\rho\nu)[V]|\le3\delta\}}\dif\nu\dif V
 \ls D^C\delta^{2/5}.
\]
Indeed the three independent width constraints yield $|\Omega|\ls D^C w_1w_2w_3$ on the annulus.

In \eqref{gridbound} replace rows in the order $2,3,4,5,1$, taking the first column before the second. Until we reach row one, the grid mass of that row, including the inverse Jacobian, is bounded by
\begin{equation}\label{rowmass}
 \frac{C}{\tau}(\tau+1/A_1)(\tau+1/A_2)\ls D^C ,
\end{equation}
because $A_2^{-1}\ls D\tau$ and $A_1\ge1$. Conditional on the first row, $\lambda$ is fixed and some component of $\lambda$ has modulus bounded below. A bounded row $Y_j$ with $|Y_j\lambda|\ls w_j$ therefore has grid mass $O(w_j+1/A_1)$ and area $O(w_j)$ by slicing in that component.

When deleting an entry in row two, discard the second width and use the third with grid measure. When deleting an entry in row three, use the second with Lebesgue measure. For rows four and five both widths have Lebesgue measure. Using \eqref{rowmass}, after the integral in $t$ of length $O(w_1)$ and division by $w_1w_2w_3$, the respective errors, apart from $CD^C\LL$, are
\begin{align*}
 \frac{w_3+1/A_1}{A_1w_2w_3}
 &=\frac1{A_1w_2}+\frac1{A_1^2 w_2w_3},\\
 \frac{w_2}{A_1 w_2w_3}&\le\frac1{A_1w_2},\qquad
 \frac{w_2w_3}{A_1w_2w_3}=\frac1{A_1}.
\end{align*}

Finally, deleting an entry of row one lets $\lambda_\alpha$ vary in a bounded interval. A mesh of size $c w_2$ covers the possible values with $O(1/w_2)$ nodes. At a node within $cw_2$ the norm of $\lambda$ is still bounded below, and both widths remain bounded by $Cw_2,Cw_3$. Rows two and three are now continuous, so the projection costs at most $Cw_2^{-1}w_2w_3=Cw_3$ there. The other entry in row one has mass $O(\tau+1/A_2)$ if the first column is deleted and $O(\tau)$ if the second is deleted. Hence the sum of both errors apart from $CD^C\LL$ is bounded by
\[
 \frac{w_3}{w_2w_3\tau}
 \left(\frac{\tau+1/A_2}{A_1}+\frac{\tau}{A_2}\right)
 \ls \frac{D}{A_1w_2}.
\]
Combining the integral term and the grid errors with \eqref{lengths}, the contribution of one layer, apart from $C D^C$ and the exponential weight in \eqref{wedge}, is at most
\begin{equation}\label{triplelayer}
 \frac{\eps^3}{\rho}(A_1A_2)^5\frac{A_1}{A_2}
 \left[\delta^{2/5}
   +C\LL\left(\frac1{A_1 w_2}+\frac1{A_1^2w_2w_3}\right)\right].
\end{equation}

For $j=0,1,2$, dyadic summation at fixed product $T=A_1A_2$ implies
\[
 \sum_{\substack{A_1\le A_2\\A_1 A_2=T}}
       (A_1/A_2)A_1^{-j}
 =T^{-1}\sum_{A_1\le\sqrt T}A_1^{2-j}
 \ls T^{-j/2}\LL^{\ind_{\{j=2\}}}.
\]
Sum $T^{5-j/2}$ up to $CM^3$ to obtain $O(M^{15-3j/2})$. There are $O(\LL^5)$ layers in $\tau,\rho,w_1,w_2,w_3$. The middle error in \eqref{triplelayer} uses \eqref{weighted} through
\[
 (\rho w_2)^{-1}\ls b_{i_1i_2}^{-1/2}
 =\eps^{-1/4}\LL^{1/2} e^{\chi(|i_1|+|i_2|)/2}.
\]
Since $\chi/2<c_1$, the exponential weight absorbs this factor in the modes. By \eqref{triplewidth}, the sum over all modes and layers satisfies
\begin{align*}
 \mathcal V_3
 &\ls\eps^3 M^{15}\LL^5
   \left(\delta^{2/5}P_*^{-1/5}
       +\frac{\LL^{3/2}}{M^{3/2}\eps^{1/4}}
       +\frac{\LL^2}{M^3 P_*^{2/3}}\right)\\
 &\ls\sqrt\eps\,\LL^{-5}
   \left(\eps^{1/50-3\eta/5}+\LL^{5/2}
       +\eps^{1/6-2\eta/3}\LL^4\right)
 \ls\sqrt\eps .
\end{align*}
Here $M^3\asymp\eps^{-1/2}\LL^{-2}$. Together with the bounds for rank two and for hyperplanes this proves Lemma~\ref{middle}.

\section*{Acknowledgements}
Yong Li was supported by the National Natural Science Foundation of China (grant nos.~12471183 and~12531009).

\end{document}